\documentclass[a4paper,12pt]{amsart}
\usepackage[utf8]{inputenc}
\usepackage[T1]{fontenc}
\usepackage[UKenglish]{babel}
\usepackage[a4paper,margin=28mm]{geometry}
\usepackage{verbatim}
\allowdisplaybreaks[4]
\usepackage{times}
\usepackage{dsfont,mathrsfs}
\usepackage{latexsym} 
\usepackage{mathtools}
\usepackage{amsmath,amsfonts,amssymb,amssymb,amsfonts,amsthm,color}
\usepackage{mathrsfs}
\usepackage{graphicx}
\usepackage{subcaption}  
\usepackage{tikz}  
\usepackage{url}
\usepackage{enumitem}
\usepackage{float} 
\usepackage{hyperref}   
\usepackage{booktabs}

\hypersetup{hypertex=true,colorlinks=true,linkcolor=blue,anchorcolor=blue,citecolor=blue,pdftitle={Stable Approximation $M^{B}_{\alpha}/M/M_{\alpha}^{n}+M$},pdfpagemode=}
\usepackage{xcolor}

\theoremstyle{plain}
\newtheorem{theorem}{Theorem}[section]

\newtheorem{lemma}[theorem]{Lemma}
\newtheorem{assumption}[theorem]{Assumption}

\newtheorem{proposition}[theorem]{Proposition}

\newtheorem{remark}{Remark}[section]

\theoremstyle{definition}

\numberwithin{equation}{section}
\renewcommand\labelenumi{\textup{\alph{enumi})}}
\renewcommand\theenumi\labelenumi 

\usepackage{marginnote}

\newcommand{\dd}{{\rm d}}

\begin{document}

	\newcommand{\ttl}{\large Many-server queues with heavy-tailed batch arrivals   and reneging }
	
	\title[]{\ttl}

	\date{\today}
	
	\author[X. Jin]{Xinghu Jin}
	\address{Xinghu Jin: School of Mathematics,
		Hefei University of Technology,
		Hefei, Anhui, China;} \email{xinghujin@hfut.edu.cn}
	
	\author[G.~Pang]{Guodong Pang}
	\address{Guodong Pang: Department of Computational Applied Mathematics and Operations Research, George R. Brown School of Engineering and Computing, Rice University, Houston, TX 77005.}
	\email{gdpang@rice.edu}

	\author[Q.~Pei]{Qiyang Pei}
	\address{Qiyang Pei: Department of Mathematics, Faculty of Science, University of Macau, Av. Padre Tomas Pereira, Taipa, Macau, China.} \email{yc37431@um.edu.mo; qiyangpei@gmail.com}
	
	\author[L.~Xu]{Lihu Xu}\thanks{All authors contributed equally to this work.}
	\address{Lihu Xu (Corresponding author): Department of Mathematics, Faculty of Science, University of Macau, Av. Padre Tomas Pereira, Taipa, Macau, China.} \email{lihuxu@um.edu.mo}


	\begin{abstract} 
	
	We study Markovian many-server queues with heavy-tailed batch arrivals and reneging under the first-come first-served discipline. Batches arrive at Poisson times, with the arrival rates scaling in a power law of parameter $\alpha \in (0,2)$ as batch size increases. We investigate the finite-horizon and steady-state approximations of appropriately scaled queueing processes $\widehat X_n$ in a modified Halfin--Whitt regime. The asymptotic behavior differs sharply across three regimes:  \(\alpha\in(0,1)\),  \(\alpha=1\) and  \(\alpha\in(1,2)\).  The stochastic process limit $Y$ of $\widehat X_n$ is governed by SDEs with a piecewise linear drift and driven by a stable-type L{\'e}vy process, which is a truncated \(\alpha\)--stable subordinator, a compensated L{\'e}vy process with jumps bounded by one,  and a truncated stable-type  or \(\alpha\)--stable L{\'e}vy process, respectively. 
	We further prove that the stationary distribution of the scaled queueing process converges to that of the limiting process and establish explicit Wasserstein-\(1\) convergence rates. The steady-state estimates are obtained through the Duhamel principle, generator comparison, and semigroup gradient bounds. 
    We develop a simulation scheme to compute the invariant measure of the limiting SDE and approximate various performance measures for the queueing models. Furthermore, we calibrate our model with Google cloud data, and estimate the associated performance measures.

	\end{abstract}

	\maketitle
	\pagestyle{headings}

	\section{Introduction}\label{Sec Intro}
	
Multi-server queues with batch arrivals arise whenever jobs arrive in groups  and each job requires one of several parallel servers. They arise in various important applications in healthcare, transportation, computing, service and production systems. For example, patients may arrive at 
emergency departments in batches because of traffic accidents or other mass-casualty events;  product demand may arrive in lots rather than individually  in manufacturing; users may request a batch of computational  tasks in distributed computing. 
The batch size represents a group of customers, packets, tasks, or requests generated by a common event.  Batches are often assumed to be i.i.d. with a discrete distribution over a finite support. 
In the Markovian setting, the arrivals of batches are at Poisson times. Jobs may also abandon while waiting in the queue, which is assumed to  occur individually. Such Markovian multi-server queues are denoted as  $M^{B}/M/N+M$, where  $M^{B}$ indicates the Poisson batch arrival process and $N$ represents the number of servers.  

In some applications, batches may arrive in large sizes, which can potentially result in   heavy-tailed batch sizes. For example, in distributed computing, each request can bring in a large number of parallel tasks, such as large-scale data analysis, scientific simulation, AI/ML training jobs and distributed database queries.  In Section \ref{Subsec Example}, we use Google Cloud Batch as a real-world example to illustrate how the theory developed in the paper can be applied. 
For another example, in emergency or disaster response,  natural disaster, mass-casualty event, or infectious-disease event can produce a large number of patients simultaneously. 
In such large-scale systems, one may consider the batch sizes being scaled appropriately with the arrival rate and number of servers. Therefore, we consider a sequence of such models indexed by $n\ge 2$, and aim to understand the system behavior in heavy traffic.

	We assume that the support of the batch sizes expands as the scaling parameter $n$ increases, in the order $n^\gamma$ for $\gamma>0$ and the batch size distribution over the expanding support is also scaled properly such that  the total arrival rate is asymptotically power-law heavy-tailed; see  \eqref{def g_alpha(n)} and \eqref{def lambda_n,ell}, with the heavy-tail parameter $\alpha \in (0,2)$ and the choice of $\gamma$ depending on $\alpha$; see Assumption \ref{Asp g_alp(n)}. Such heavy-tailed batch arrival processes have not been studied in the literature, to the best of our knowledge. 
	We  consider a modified Halfin--Whitt regime where both the arrival rate and the number of servers grow to infinity in an appropriate manner taking into account the heavy-tailed arrivals while the service and patience rates are of constant order  (see Assumptions \ref{Asp Conv} and \ref{Asp HT (1,2)}). For that purpose, the number of servers will be indexed by $n$ and also depend on the heavy-tail parameter  $\alpha$, therefore denoted as $N_{\alpha}^{n}$ (see its scaling definition in \eqref{def f_alpha(n)}).  The traffic intensity $\rho_n$ then also varies with $\alpha$; see its definition in \eqref{def rho_n} for this model.  	The sequence of models we consider will be denoted as $M^{B}_{\alpha}/M/N_{\alpha}^{n}+M$.

		The queueing process $X_n$ (total number of customers both in queue and in service) in this model is a continuous-time Markov chain (CTMC), which can be regarded as a Markov process with 
	state-dependent jump intensities as in Ethier and Kurtz \cite{EK09}.  Note that it can be equivalently understood that the arrival process is composed of point processes with jump sizes taking values in the finite support driven by independent Poisson processes. 
	We define the scaled process:
		\[
\widehat X_n(t)=n^{-1/\alpha}\bigl(X_n(t)-N^n_\alpha\bigr).
\]
	The goals of this paper are to understand the approximations of the scaled queueing processes $\widehat X_n$ both in finite-time horizon and in steady-state.

	The main feature of the model is that the scaling and limiting behaviors of the batch arrival differ sharply in the following three regimes.

\begin{enumerate}[label=\textnormal{(\roman*)},leftmargin=2.5em,itemsep=0.75em]
\item \textbf{The regime $\alpha\in(0,1)$.}
The mean batch size is of order $n^{(1-\alpha)/\alpha}$, so the effective customer-arrival rate is of order $n^{1/\alpha}$. Accordingly, $N^n_\alpha$ is of order $n^{1/\alpha}$. After scaling by $n^{-1/\alpha}$, it converges to a truncated $\alpha$--stable subordinator whose jumps lie in $(0,1]$. The limiting queue-length process therefore has state space $[-1,\infty)$.

\item \textbf{The regime $\alpha=1$.}
The mean batch size is of order $\log n$, the effective customer-arrival rate is of order $n\log n$, and $N^n_1$ is of the same order. Centering is now necessary. The centered arrival process, divided by $n$, converges to a compensated L\'evy process with L\'evy measure proportional to $z^{-2}1_{(0,1]}(z)\dd z$. The logarithmic factor in the staffing scale and in the steady-state error bound is specific to this boundary case.

\item \textbf{The regime $\alpha\in(1,2)$.}
The mean batch size remains bounded, so the effective customer-arrival rate and the number of servers are both of order $n$. The centered arrival process is scaled by $n^{-1/\alpha}$. When $\gamma=1/\alpha$, the rescaled maximal batch size remains of order one and the limiting L\'{e}vy measure is supported on $(0,1]$. When $\gamma>1/\alpha$, the rescaled cutoff diverges and the limiting noise is an $\alpha$--stable L\'{e}vy process with jumps on $(0,\infty)$.
\end{enumerate}

The centering term $N^n_\alpha$ in the scaled queueing process $\widehat X_n$ comes from the fluid-scale analysis. It is shown that  the fluid-scaled queueing processes $\overline{X}_{n}\coloneqq X_{n}/N_{\alpha}^{n}$ for $\alpha\in[1,2)$ converge to a deterministic limit $\overline{X}$, governed by an ordinary differential equation (ODE) \eqref{def ODE of X_infty}; see Theorem \ref{Thm Flulim}. In the critically loaded regime, the fluid limit $\overline{X}$ has a unique equilibrium point at 1.  
	We then prove, in all three regimes, that $\widehat X_n$ converges in $D([0,T],J_1)$ to a Markov process $Y$ governed by a stochastic differential equation (SDE) driven by $\alpha$--stable type noise. Thus service controls the drift below the staffing level, abandonment controls the drift above it, and the power-law batch mechanism determines the jump noise. The distinction among the three regimes comes from whether the arrival process can be centered and whether the rescaled batch cutoff stays finite.

		We next investigate the steady-state approximations of the queueing processes $\widehat{X}_{n}$ by the stationary distribution of the limiting SDE $Y$. Denote by $\widehat{\nu}_{n}$ the steady-state distribution of $\widehat{X}_{n}$ and by $\pi$ the stationary distribution of $Y$. 
	 Both exist by ergodicity theory of Markov processes; see Lemmas \ref{Lem Ergod Y Y_epsilon} and \ref{Lem Ergod hat X_n}. For $\alpha\in(0,2)$, under the heavy-traffic condition, we obtain the exact rate in Wasserstein--1 ($\mathbf{W}_{1}$) distance for steady-state approximations in Theorem \ref{Thm Rate}. Namely, we derive the non-asymptotic quantitative bounds of $\mathbf{W}_{1}(\widehat{\nu}_{n},\pi)$. We note that these bounds differ drastically in different ranges of $\alpha$;  see Theorem \ref{Thm Rate} for details. 
 
 For the $M^{B}_{\alpha}/M/N_{\alpha}^{n}+M$ queueing model, although the performance measures such as expected queue length, waiting time, delay and abandonment probabilities can be computed from the stationary distribution of the Markov process for each $n$, it is expected that the explicit formulas appear to be very complicated. Given the steady-state approximation results, we can use the  stationary distribution of the limiting SDE  $Y$ to approximate the performance measures. In Section \ref{Subsec Sim}, we employ the Euler–Maruyama (EM) scheme to simulate the limiting L\'{e}vy-driven SDE and the Unadjusted Langevin algorithm (ULA) to sample from its invariant measure, and then use that to approximate the performance measures.  We illustrate how the heavy-tail parameter $\alpha \in (0,2)$ affects the various performance measures. We also calibrate our model with the Google Cloud Batch system, using their real data, and provide the approximate performance measures using our limiting SDE (see Section \ref{Subsec Example}).

 To derive the fluid limit and stochastic process limits, we use the continuous mapping approach by showing the continuity of integral representations of the queueing dynamics, and establish the convergence of the driving stochastic components (also called noise part) and characterize their limits. Here the driving stochastic components consist of the arrival, service and reneging processes as in standard Markovian many-server queues with reneging. The treatment of the service and reneging components remains the same (see \cite{PTW07}); we formulate it in Lemma \ref{Lem SPLimit D}. However, the heavy-tailed Poisson batch arrival process $A_{n}$ brings new challenges, because of the different asymptotic behavior in the three regimes discussed earlier; see Proposition \ref{Prop SPLimit A}. 
	To characterize the limiting driving process, we prove the convergence of its finite-dimensional distribution and show its tightness. The former is obtained by calculating characteristic functions, while the tightness is obtained by Aldous' criterion  \cite[Theorem \uppercase\expandafter{\romannumeral 6}.4.5]{JS03}. On the other hand, the usual continuous mapping approach uses a  classical result such as \cite[Theorem 4.1]{PTW07} that requires showing that the dynamic of the scaled process $\widehat{X}_{n}$ defines a continuous mapping  $\mathcal{X}$ satisfying $\mathcal{X}(x_{n})\to \mathcal{X}(x)$ when $x_{n}\to x$, and then  the  continuous mapping theorem can be used after determining the limits of the driving stochastic processes. It is inconsistent in our setting because the dynamics now depend on $n$ and define mappings $\mathcal{X}_{n}$ that vary with $n$. To overcome this, we instead apply the extended continuous mapping theorem \cite[Theorem 1.11.1]{VW23} by showing Lemma \ref{Lem Continuity} as the counterpart of \cite[Theorem 4.1]{PTW07}, which says that  the mappings $\mathcal{X}_{n}$ formed by dynamics satisfy $\mathcal{X}_{n}(x_{n})\to \mathcal{X}(x)$ when $x_{n}\to x$. Then the fluid limit and stochastic process limits are obtained after characterizing the limiting noise of dynamics in Proposition \ref{Prop SPLimit A} and Lemma \ref{Lem SPLimit D}.
	
	To establish the steady-state approximation, we adopt an approach based on the Duhamel principle rather than Stein's method. The classical approach in \cite{Gur14} relies on Stein's method, which typically requires establishing sufficient regularity for the solution of the associated Stein's equation, a problem that is well studied within the framework of PDE theory. Stein's method can be employed to establish an interchange of limits result for our heavy-tailed queueing system, but it gives only comparisons between stationary distributions.  In contrast, our framework via the Duhamel principle provides a more direct approach, which avoids discussion of Stein's equation and regularity of its solution. Moreover, it allows us to obtain quantitative approximation results at any fixed finite time horizon; we formulate it as Proposition \ref{Prop Fix-time bound}. Such finite-time approximation results are not readily accessible through the conventional Stein's equation approach. Thus, our method not only recovers the steady-state approximation but also captures   behavior of the heavy-tailed queueing system at any  finite time horizon. The Duhamel principle requires the second derivative of the semigroup of limiting SDE $Y$. Since both the piecewise linear drift in SDE \eqref{def SDE} and the Lipschitz test function are non-differentiable, we need  mollifications. More precisely, we introduce the process $Y_{\epsilon}$ solving the mollified SDE \eqref{def SDE mollified} with semigroup $\{Q_{t}^{\epsilon}\}_{t\ge0}$. Then comparison of generators and gradient estimates of $\{Q_{t}^{\epsilon}\}_{t\ge0}$ requires bounds of $h^{\prime\prime}$, where $h$ is the Lipschitz test function for realizing $\mathbf{W}_{1}$--distance. It yields another mollification $h_{\varepsilon}$ for $h$.  Estimating second-order derivatives by mollification yields a loss of rate, but one can see in the proof that the two mollifications do not affect the rate simultaneously. The $\mathbf{W}_{1}$--distance bound then follows from generator comparison, the Duhamel principle and gradient estimates.

	\subsection{Related literature}\label{Subsec Liter}
	This work is related to several streams of literature in queueing systems and applied probability.
	
	First, there have been a few studies on multi-server queues with batch arrivals. Multi-server queues with general renewal arrivals of batches and i.i.d. exponential service times (denoted as $GI^X/M/c$ queues) are studied in \cite{BN81,Neu78} using  matrix-geometric approaches.   
	In \cite{Zha94}, the generating function and an
	equation satisfied by the steady-state probabilities are derived for  $GI^X/M/c$ queues. 
	In \cite{CK16}, efficient algorithms are provided to  
	compute the waiting-time distributions of both first and arbitrary customers of an incoming batch for  $GI^X/M/c$ queues.  In \cite{Yao84,Yao85}, bounds are derived for the performance measures such as mean queue length and waiting time, and the delay probabilities in $M^X/M/c$ and $GI^X/G/c$ queues.
	In \cite{PW12}, infinite-server queues with batch arrivals that have a general arrival process of batches and general batch distributions as well as correlated service times within batches are studied, and the steady-state and transient approximations of the queueing processes are obtained from the fluid and diffusion limits in heavy-traffic. In \cite{DSB17}, the authors show how a shot-noise fluid queue arises as the limiting case of a sequence of infinite-server queues with batch arrivals. 	
	In \cite{DP19}, an exact analysis of the steady-state and transient performance of  infinite-server queues with batch arrivals with Poisson arrival process of batches is conducted. 
	In \cite{DHP25}, staffing decisions are studied for many-server queues with batch arrivals where different conditions on batch sizes (in comparison with their arrival rate) leading to different heavy-traffic limits are explored.  
	However, in all these works, the batch arrivals are light-tailed, despite both bounded and unbounded batch sizes being studied, and there is no customer abandonment.  Moreover, none of these works studies the rate of convergence of steady-state approximations by the associated diffusion approximations.

	Second, there exist limited works on many-server heavy-tailed queues in heavy traffic.
	In \cite{PW10}, as an illustrating example for the continuous mapping approach for integral mapping in the Skorokhod $M_{1}$ topology,  many-server queues $G/M/N(+M)$ with heavy-tailed arrivals in the Halfin--Whitt regime are studied, where the arrival process is usually a renewal process with regularly varying interarrival times. The FCLT limit in the Halfin--Whitt regime is given by an SDE with piecewise linear drift driven by $\alpha$--stable processes.  The ergodicity and rate of convergence properties of this type of SDEs are studied in \cite{AHPS19,APS19} (also including the corresponding multidimensional SDEs arising from multiclass $G/M/N(+M)$ queues with heavy-tailed arrivals). However, the steady-state approximations for the queueing processes via those of the limiting L\'{e}vy-driven SDEs have not been studied for such models. In fact, this turns out to be a very difficult task since the queueing processes are not Markovian with the (heavy-tailed)
	renewal arrivals. In the model with heavy-tailed batch arrivals, the queueing processes remain Markovian, which facilitates the analysis of steady-state approximations using the limiting 
	L\'{e}vy-driven SDEs.  Concerning heavy-tailed many-server queues in the Halfin--Whitt regime, it is worth mentioning	\cite{GL17}, which shows the stationary queueing distribution under proper scaling is tight when either the service times have finite $(1+\epsilon)$ moment for some $\epsilon>0$ and interarrival times have finite second moment, and also studies the large deviation behavior of the limiting process when either the service  or interarrival times have  an asymptotically Pareto tail with index $\alpha \in (1,2)$. In \cite{HR16},  as an application to a general result for the all-time maximum of $\alpha$--stable random walks, the authors considered the $GI/D/n$ queues  with interarrival times having Pareto tail with index $\alpha \in (0,1)$, and deterministic service times, and show that the steady-state waiting times can be approximated by the distribution of the supremum of  a so-called $\alpha$--stable random walk with negative drift; however, the rate of convergence for this model is not established. Recently, \cite{PY26} establishes exponential ergodicity of a two-dimensional degenerate SDE  with oblique reflection and spectrally positive strictly stable noise of index in $(1,2)$, which arises from the join-the-shortest-queue systems with heavy-tailed renewal arrivals in the Halfin--Whitt regime. 
	
	Third, in stochastic networks and queueing theory, steady-state distributions are key to understand system performance, however since they are often difficult to derive directly, one often exploits  (jump) diffusion approximations in heavy traffic. 	This involves the so-called 'interchange of limits' argument, validating the  steady-state approximation by the stationary distribution of the limiting (jump) diffusions, see for example \cite{AHP1,BL09,DDG1,GZ06,GS12,G14,YY16,YY18,HAP22,Sto15}.
	For $GI/M/N$ queues with light-tailed renewal arrivals in the Halfin--Whitt regime, this was already established in the very original paper \cite{HW81} via bounding arguments in comparison with the associated single-server queues.  Recently, there has been some significant development of using Stein's method to obtain 
	steady-state approximations of Markovian queueing systems directly from their diffusion approximations, and also established the rate of convergence in the $\mathbf{W}_{1}$-- distance; see  \cite{Bra22,BD17,BDF24,Gur14} for $M/M/N(+M)$ and $M/Ph/n+M$ queues. This was further developed to study $G/Ph/n+ GI$ queues in \cite{JPXX25}, and non-Markovian models  ($G/G/1$ and $G/M/\infty$ queues) in \cite{BS24D,BS24S,BS25,Whi02}. In this paper, we use a different approach via the Duhamel principle to the Markovian many-server queues with heavy-tailed batch arrivals, whose queueing process is approximated by a L\'{e}vy-driven SDE. This is distinct from the existing literature that only studies the ergodicity properties of diffusion approximations.

	Fourth,  the formulation using compound Poisson process with heavy-tailed rates  is related to  approximations of stable laws and stable processes. Xu \cite{Xu19} proved the CLT for using heavy-tailed random walks to approximate symmetric stable laws and its $\mathbf{W}_{1}$--distance convergence rate. Then the CLT for asymmetric stable law was considered in Jin et al. \cite{JLL20}. Chen et al. \cite{CX19} developed a smooth Wasserstein distance approximation to one-dimensional (possibly) asymmetric $\alpha$--stable distributions with $\alpha \in (0,2)$  by the Lindeberg principle. These works inspire us to consider the model with heavy-tailed arrival batch size $\lambda_{n,\ell}$ in \eqref{def lambda_n,ell}, and to approximate them by stable-like processes, and to obtain the expressions of infinitesimal generators for the limit processes. 
	
    For the scaled arrival process, we determine its limiting noise by computing the characteristic functions and using Aldous' criterion (see Section \ref{Sec Proof SPLim-1}).

	\subsection{Organization of the paper}\label{Subsec Organization}
	In Section \ref{Sec model and results}, we describe the model in detail and present the main results: Theorems \ref{Thm Flulim}, \ref{Thm FCLT}, and \ref{Thm Rate}.  We prove  Theorems \ref{Thm Flulim} and \ref{Thm FCLT} in Section \ref{Sec Proof SPLim} by a continuous mapping argument, which requires us to find the limiting process for the noise part of queueing dynamics. The limiting arrival process is identified in Proposition \ref{Prop SPLimit A}, which is proved in the same section.  The continuity of the associated integral mapping is proved in  Appendix \ref{Sec Proof Lem Cont}.
	We prove Theorem \ref{Thm Rate} in Section \ref{Sec Prof Thmrate} via the framework based on the Duhamel principle, which requires us to derive comparison of generators. Besides,  ergodicity, moment estimates, and gradient estimates are needed. Those intermediate results are formulated and proved in Section \ref{Sec Prof Thmrate}, with some auxiliary Lemmas  proved in Appendix \ref{Sec Proof Lem GradEstim}. As a by-product, we state and prove the $\mathbf{W}_{1}$--distance bound at finite time horizon as Proposition \ref{Prop Fix-time bound}. Since the comparison of generators is complicated, we formulate it as Proposition \ref{Prop CompGenerator} and prove it in the following Section \ref{Sec Proof CompGenerator}. Some auxiliary numerical bounds are listed there and are proved in Appendix \ref{Sec Proof NumLem}.

    \subsection{Notation}\label{Subsec Notation}
	We summarize the commonly used notation throughout the paper.

	The letters $c$ and $C$ with possible subscript always stand for universal positive constants, which may change from line to line. For reals $x,y\in\mathbb{R}$, $x^{+}\coloneqq x\lor 0$ and $x^{-}\coloneqq(-x)^{+}$, so that $(x\land y)=y-(x-y)^{-}$. For non-negative $x\in\mathbb{R}$, denote $\lfloor x\rfloor\coloneqq \sup\{k\in  \mathbb{Z}_{\ge0}:0\le k\le x\}$.   $\gamma_{\rm E}\coloneqq
	\lim_{n\to\infty} (\sum_{j=1}^{n} j^{-1}-\log n)$ stands for the Euler constant, while $\zeta(\cdot)$ referring to the Riemann zeta function, defined via $\zeta(s)=\sum_{\ell=1}^{\infty} \ell^{-s}, \forall s> 1$.   For a function $f:\mathbb{R}\to\mathbb{R}$, the uniform norm reads as $\Vert f\Vert_{\infty}\coloneqq \sup_{x\in\mathbb{R}}\vert f(x)\vert$, while the $L^{1}$ norm is given by $\Vert f\Vert_{L^{1}}\coloneqq\int_{\mathbb{R}}\vert f(x)\vert \dd x$. For $U\subset\mathbb{R}$, denote $L^{1}(U)\coloneqq\{f:U\to\mathbb{R}:\int_{U}f(x)\dd x<\infty\}$. Let $\mathcal{C}_{b}$  be the collection of bounded continuous functions. Let $\mathcal{C}^{2}$ be the collection of twice continuously differentiable functions, denote\begin{align*}
		\mathcal{C}^{2}_{\ast}\coloneqq\left\{f\in\mathcal{C}^{2}:\Vert f^{\prime}\Vert_{\infty}+\Vert f^{\prime\prime}\Vert_{\infty}<\infty\right\}.
	\end{align*}   We use the notation $f(n)\asymp g(n)$, $f(n)\approx g(n)$, $f(n)=o(g(n))$ to represent $f(n)/g(n)\to C$, $f(n)/g(n)\to 1$, $f(n)/g(n)\to 0$, for some $0<C<\infty$,  as $n\to\infty$,  respectively.  We write $f(n)\lesssim g(n)$ to represent  $f(n)\le Cg(n)$  for finite constant $C$ independent of $n,\epsilon, \varepsilon ,t$.

    For a Markov process $X=\{X(t)\}_{t\ge0}$ on a state space $S$, its semigroup $\{P_{t}\}_{t\ge0}$ is defined as \begin{align*}
        P_{t}f(x)=\mathbb{E}[f(X(t))\vert X_{0}=x],\quad x\in S.
    \end{align*}
	The infinitesimal generator $\mathcal{L}$ of $X$ is defined by \begin{align}\label{def generator}
	     \mathcal{L}\phi(x)=\lim_{t\downarrow0}\frac{1}{t}[P_{t}\phi(x)-\phi(x)],\quad \phi\in\mathcal{D}(\mathcal{L}),
	\end{align}
    where $\mathcal{D}(\mathcal{L})$ stands for the domain of the operator $\mathcal{L}$. Whenever we write $\mathcal{L}\phi(x)$ without further explanation, we implicitly require $\phi\in\mathcal{D}(\mathcal{L})$.  We use the notation $\{X^{x}(t)\}_{t\ge 0}$ to indicate its initial value $X(0)=x$, only when necessary. Let $\mathbb{D}[0,T]$ be the Skorohod $\mathbb{D}$--space i.e. the space of c\`{a}dl\`{a}g functions on $[0,T]$.
	
	Denote by $X\sim \nu$ or $\mathrm{Law}(X)=\nu$ for random variable $X$ with law $\nu$. For random variables $X\sim\nu_{1}$, $Y\sim\nu_{2}$, the $\mathbf{W}_{1}$--distance between $\nu_{1}$ and $\nu
	_{2}$ is defined as
	\begin{align}
		\label{def W1}\mathbf{W}_{1}(\nu_{1},\nu_{2})\coloneqq\sup_{h\in {\rm Lip}_{1}} [\mathbb{E}h(X)-\mathbb{E}h(Y)] ,
	\end{align}
	where ${\rm Lip}_{1} \coloneqq\{h:\mathbb{R}\to\mathbb{R}: \vert h(x)-h(y)\vert \le \vert x-y\vert \}$ stands for $1$-Lipschitz functions. Denote by $\mathcal{P}_{1}$ the space of probability measures on $\mathbb{R}$ with finite first moment, then $(\mathcal{P}_{1},\mathbf{W}_{1})$ forms a complete metric space; see \cite[Theorem 6.18]{Vil09}.  
	\section{Model and Main Results}	\label{Sec model and results}
	\subsection{Model}\label{Subsec Model}
	We first describe the heavy-tailed  $M^{B}_{\alpha}/M/N_{\alpha}^{n}+M$ queue system for any given integer $n\ge2$. Assume that the arrival, service and reneging processes are mutually independent. There are  
	\begin{align}
		\label{def f_alpha(n)}
		N_{\alpha}^{n}\coloneqq \left\{\begin{array}{ll}
			\lfloor n^{1/\alpha}\rfloor, &\alpha\in(0,1),\\
			\lfloor n\log n\rfloor,&\alpha=1,\\
			n,&\alpha\in(1,2),
		\end{array}\right.
	\end{align}	
	parallel servers, depending on the value of $\alpha$. The service times are i.i.d. with exponential distributions of rates $\mu_{n}$, and the patience times are i.i.d. with exponential distributions of rates $\theta_{n}$. The service discipline is first-come first-served (FCFS), and non-idling, that is, no server is idling while there are customers waiting in the queue. 
	
	Customers enter the system in batches, arriving according to a Poisson process of rate $n$, and at each Poisson event time, the number of customers arriving is a random variable $K_{i}^{n}$ taking values in $\mathbb{S}_{\alpha,n}^{+}\coloneqq\{1,2,\cdots,g_{\alpha}(n)\}$, where the maximal arrival batch size $g_{\alpha}(n)$ satisfies the following assumption.
	\begin{assumption}\label{Asp g_alp(n)}For $n\ge 2$,  $g_{\alpha}(n)$ takes the form
		\begin{align}	\label{def g_alpha(n)}
			g_{\alpha}(n)=\lfloor n^{\gamma}\rfloor,
		\end{align}
		where $\gamma=1/\alpha$ for $\alpha\in(0,1]$ and $\gamma\ge1/\alpha$ for $\alpha\in(1,2)$.
	\end{assumption}
 	The arrival batch sizes  $K_{i}^{n}$ are i.i.d.  having a distribution $\{\lambda_{n,\ell}\}_{\ell \in \mathbb{S}_{\alpha,n}^{+}}$ given by
	\begin{align}\label{def lambda_n,ell}
	 \mathbb{P}(K_{i}^{n} = \ell) = 
		\lambda_{n,\ell}  \propto \frac{1}{\ell^{1+\alpha}},  
\quad\quad\ell\in\mathbb{S}_{\alpha,n}^{+}.
	\end{align} 
 It is easy to check that
	\begin{align*}
		\mathbb{E}[K^{n}_{i}] \asymp \left\{\begin{array}{ll}
			n^{(1-\alpha)/\alpha}, & \alpha\in(0,1), \\
			\log n,    & \alpha =1, \\
			1,   & \alpha\in(1,2).
		\end{array}\right. 
	\end{align*}
    
	The form of $\lambda_{n,\ell}$ in \eqref{def lambda_n,ell} is inspired by works on stable  approximations; see \cite{CX19,JLL20,Xu19} for example. Denote  the normalization constant of distribution $\{\lambda_{n,\ell}\}_{\ell \in \mathbb{S}_{\alpha,n}^{+}}$ by $C_{n,\alpha}$, so that $\sum_{\ell\in\mathbb{S}_{\alpha,n}^{+}}\lambda_{n,\ell}=1$; set $C_{\infty,\alpha}\coloneqq \lim_{n\to\infty} C_{n,\alpha}$, that is,
	 \begin{align}
		\label{def C_n,alp}C_{n,\alpha}=\left(\sum_{\ell=1}^{g_{\alpha}(n)}\frac{1}{\ell^{1+\alpha}}\right)^{-1},\quad C_{\infty,\alpha}=\left(\sum_{\ell=1}^{\infty}\frac{1}{\ell^{1+\alpha}}\right)^{-1}<\infty,\quad \alpha\in(0,2),
	\end{align}
	where $g_{\alpha}(n)$ is defined as in Assumption \ref{Asp g_alp(n)}.

	The arrival process $A_{n}\coloneqq\{A_{n}(t)\}_{t\ge0}$ can be written as 
	\begin{align*}
		A_{n}(t) \coloneqq \sum_{i=1}^{\mathcal{N}(nt)} K^{n}_{i}, \quad t\ge 0,
	\end{align*}
	where $\mathcal{N}$ is a unit-rate Poisson process. Equivalently, $A_{n}$ can be described by 
	\begin{align}
		\label{def A_n} A_{n}(t)=\sum_{\ell\in\mathbb{S}_{\alpha,n}^{+}}\ell \mathcal{N}_{\ell}\left( n\lambda_{n,\ell} t \right), \quad t\ge 0, 
	\end{align}
	where $\mathcal{N}_{\ell}$'s are mutually independent unit-rate Poisson processes. In this formulation, for each $\ell\in\mathbb{S}_{\alpha,n}^{+}$, one considers a jump of size $\ell$ for the associated Poisson process with rate $n\lambda_{n,\ell}$, that is, $\mathcal{N}_{\ell}( n\lambda_{n,\ell} t )$. Then  the arrival rate to the system is given by \begin{align*}
		\Lambda_{n} \coloneqq \sum_{\ell\in\mathbb{S}_{\alpha,n}^{+}}n   \ell \lambda_{n,\ell}
\propto n \sum_{\ell=1}^{g_\alpha(n)}
		\frac{1}{\ell^\alpha}.	
		\end{align*} 
	It is easy to check that
     \begin{align}\label{eqn-Lambda_n/N^n-conv}
		\lim_{n\to\infty} 
		\frac{n}{N_{\alpha}^{n}}
		\sum_{\ell=1}^{g_\alpha(n)}
		\frac{1}{\ell^\alpha}
		=\left\{\begin{array}{ll}
			1/(1-\alpha),&0<\alpha<1,\\
			1,&\alpha=1,\\
			\zeta(\alpha),&1<\alpha<2,
		\end{array}\right.
	\end{align}
	where $\zeta(\alpha)=\sum_{\ell=1}^{\infty}\ell^{-\alpha}$ stands for the zeta function, which is finite for $\alpha>1$.  
		\begin{assumption}\label{Asp Conv}
		The service and reneging rates satisfy $\mu_{n}\to \mu$ and $\theta_{n}\to \theta$ as $n\to\infty$ for some $\mu,\theta>0$.  
	\end{assumption}  
 	\begin{remark} 
    Note that the fluid and SDE approximations hold for the case without abandonment $\theta=0$. However, the proof of the steady-state approximation requires $\theta>0$ using the techniques in the present paper. In particular,
 	the exponential contraction of  Jacobi flows  Lemma \ref{Lem DetermEstim} requires $\sup_{x\in\mathbb{R}} \{ F_{\epsilon}^{\prime}(x) \}<0$, which forces $\theta>0$. The contraction implies the semigroup gradient estimates  Lemma \ref{Lem GradEstim}, which are essential to our proof of the steady-state approximation. The case of $\theta=0$ is left as future work. 
 	\end{remark}

        The  traffic intensity of the system is defined by
	\begin{equation} \label{def rho_n}
		\rho_{n} \coloneqq \frac{\Lambda_{n}}{ \mu_{n} N_{\alpha}^{n}}.
	\end{equation}
	The system is said to operate in the underloaded, critically loaded or overloaded regimes if $\rho_{n}<1$, $\rho_{n} =1$ or $\rho_{n} >1$, respectively.
    
    Under Assumptions \ref{Asp g_alp(n)} and \ref{Asp Conv}, the convergence results in \eqref{def C_n,alp} and \eqref{eqn-Lambda_n/N^n-conv}  imply that \begin{align*}
		\rho=\lim_{n\to\infty}\rho_{n}=\left\{\begin{array}{ll}
			C_{\infty,\alpha}/[\mu(1-\alpha)],&0<\alpha<1,\\
			C_{\infty,1}/\mu,&\alpha=1,\\
			C_{\infty,\alpha}\zeta(\alpha)/\mu,&1<\alpha<2.
		\end{array}\right.
	\end{align*}
    	The limiting traffic intensity value $\rho$ satisfies $\rho<1$, $\rho =1$ or $\rho >1$, in the underloaded, critically loaded or overloaded regimes, respectively. 
	In the critically loaded regime $\rho=1$, the value of $\mu$ is determined as \begin{align*}
		\mu=\left\{\begin{array}{ll}
			C_{\infty,\alpha}/(1-\alpha),&\alpha\in(0,1),\\
			C_{\infty,1},&\alpha=1,\\
			C_{\infty,\alpha}\zeta(\alpha),&\alpha\in(1,2).
		\end{array}\right.
	\end{align*}

	The queueing process $X_{n}$ can be written as
		\begin{align}\label{def X_n}
		X_{n}(t) = X_{n}(0) + A_{n}(t)-D_{n}(t),\quad t\ge0, 
	\end{align}
    where  
    \begin{align*}
    	A_{n}(t)=\sum_{\ell\in\mathbb{S}_{\alpha,n}^{+}}\ell \mathcal{N}_{\ell}\left( n\lambda_{n,\ell} t \right),\quad D_{n}(t)\coloneqq\mathcal{N}_{-1}\left(\int_{0}^{t}\beta_{n}(X_{n}(s))\dd s\right)
    \end{align*}
     describe the arrivals and the departures,  respectively. Here $\mathcal{N}_{\ell}$'s are independent unit-rate Poisson processes,   $\ell\in\mathbb{S}_{\alpha,n}\coloneqq \{-1\}\cup\mathbb{S}_{\alpha,n}^{+}$, and the rates $\beta_{n}(x)$ are defined as 
	\begin{align} 
		\label{def beta}
		\beta_{n}(x)\coloneqq \mu_{n}(x\land N_{\alpha}^{n})+\theta_{n}(x-N_{\alpha}^{n})^{+}.
	\end{align}
     Note that the two terms on the right-hand side of \eqref{def beta} represent service completion and abandonment, respectively.

    The expression in \eqref{def X_n} falls into the general construction of CTMCs with state-dependent jump intensities in Ethier and Kurtz \cite{EK09}. Denote by $E\coloneqq \mathbb{Z}_{\ge0}$ its state space.
	 
 We shall show in  Lemma \ref{Lem Ergod hat X_n} that $X_{n}$ is well-defined and ergodic.
 
	\subsection{Deterministic fluid limit}\label{SubsecFlulim}
    When $\alpha \in (0,1)$, there does not exist a deterministic fluid limit; see the discussions in the next section. 

    We shall concentrate on the case $\alpha \in [1,2)$. 
	Write $\widetilde{\mathcal N}_{\ell}(t)\coloneqq{\mathcal N}_{\ell}(t)-t$, $\ell\in\mathbb{S}_{\alpha,n}$, define
	\begin{align}\label{def tilde A tilde D}
		\widetilde{A}_{n}(t) \coloneqq\sum_{\ell\in\mathbb{S}_{\alpha,n}^{+}}\ell\widetilde{\mathcal N}_{\ell}(n\lambda_{n,\ell}t),\qquad 
		\widetilde{D}_{n}(t) \coloneqq\widetilde{\mathcal N}_{-1}\left(\int_{0}^{t}\beta_{n}(X_{n}(s))\dd s\right).
	\end{align}
	 Both $\widetilde{A}_{n}\coloneqq\{ \widetilde{A}_{n}(t) \}_{t\ge0}$ and $\widetilde{D}_{n}\coloneqq\{ \widetilde{D}_{n}(t) \}_{t\ge0}$ are  martingales; cf. \cite[Theorem 6.4.1]{EK09}. 
	
	The process $X_{n}$ in \eqref{def X_n}  can be rewritten as 
		\begin{align*}
			X_{n}(t) = X_{n}(0) 
			+\sum_{\ell\in\mathbb{S}_{\alpha,n}^{+}}  n\ell \lambda_{n,\ell} t
			-\int_{0}^{t}\beta_{n}(X_{n}(s))\dd s
			+\widetilde{A}_n(t)-\widetilde{D}_n(t),\ t\ge0.
		\end{align*}
	Define the fluid-scaled process
	\begin{align*}
		\overline{X}_{n}\coloneqq \frac{X_{n}}{N_{\alpha}^{n}},
	\end{align*}
	which can be represented as
	\begin{align*}
		\overline{X}_{n}(t)=\overline{X}_{n}(0)+\int_{0}^{t}b_{n}(\overline{X}_{n}(s)-1)\dd s+\mu_{n}(\rho_{n}-1)t+\frac{1}{N_{\alpha}^{n}} \left[ \widetilde{A}_{n}(t)-\widetilde{D}_{n}(t)\right],\quad t\ge0,
	\end{align*}
	where  
			\begin{align}
			b_{n}(x)  \coloneqq \mu_{n} x^{-}-\theta_{n} x^{+}.  \label{def b_n}
		\end{align}

	\begin{theorem}\label{Thm Flulim}
		Under Assumptions \ref{Asp g_alp(n)} and \ref{Asp Conv}, for $\alpha\in[1,2)$, if $\overline{X}_{n}(0)\Rightarrow \overline{X}(0)$ for some constant $\overline{X}(0) \geq 0$, then as $n\to\infty$, 
		\begin{align*}
			\overline{X}_{n}\Rightarrow
			\overline{X} \quad \text{ in }\quad (\mathbb{D}[0,T],J_{1}),
		\end{align*}
		where $\overline{X}$ solves the following ODE:
         \begin{align}\label{def ODE of X_infty}
			\overline{X}(t)=\overline{X}(0)  +\mu(\rho-1)t+\int_{0}^{t}b(\overline{X}(s)-1) \dd s,
		\end{align}
		with  
				\begin{align}
			 b(x)  \coloneqq \mu x^{-}-\theta x^{+}. \label{def b}
		\end{align} 
	\end{theorem}
	It is clear that in the critically loaded regime,  one has $\lim_{t\to\infty}\overline{X}(t)=1$, that is, the equilibrium for the fluid limit is $1$.

	\subsection{Stochastic-process limit}
	For $\alpha \in (0,2)$ and $N_{\alpha}^{n}$ in \eqref{def f_alpha(n)}, we consider the scaled process 
	\begin{align}
	\label{def hat X_n}
    \widehat{X}_{n}\coloneqq n^{-1/\alpha} \left(X_{n}-N_{\alpha}^{n}\right) .
	\end{align}
	It is easy to see that $\widehat{X}_{n}=n^{-1/\alpha}N_{\alpha}^{n}  \left(\overline{X}_{n}-1\right) $ for $\alpha\in[1,2)$. 
Denote by 
	\begin{align*}
		\widehat{E}_{n}\coloneqq n^{-1/\alpha} \left(E-N_{\alpha}^{n} \right)
	\end{align*}
	the state space of $\widehat{X}_{n}$.

    We shall concentrate on the critically loaded case, i.e.,  \begin{align*}
    	\rho=1,
    \end{align*}
and further assume the following modified Halfin--Whitt regime. 
    \begin{assumption}[Heavy-traffic condition] \label{Asp HT (1,2)}
		For $\alpha\in[1,2)$, the traffic intensity $\rho_{n}$ satisfies
		\begin{align*} 
	\lim_{n\rightarrow \infty} n^{-1/\alpha}N_{\alpha}^{n} (\rho_{n}-1)=\mathcal{R}_{\alpha} \in \mathbb{R}, 
		\end{align*}
		with \begin{align*}
			\mathcal{R}_{\alpha}=\left\{\begin{array}{ll}
				\gamma_{\rm E},&\alpha=1,\\
				-\mathbf{1}_{\{\gamma=1/\alpha\}}/\zeta(\alpha)(\alpha-1),&\alpha\in(1,2),
			\end{array}\right.
		\end{align*}
		where $\gamma_{\rm E}$ stands for the Euler constant.
	\end{assumption}
	For consistency of notations, we additionally define $\mathcal{R}_{\alpha}=-1$ for $\alpha\in(0,1)$.

	\subsubsection{The case $\alpha \in (0,1)$}We compensate $D_{n}$ only to get the following representation of $\widehat{X}_{n}$:
	\begin{align}\label{def hat X_n dyn (0,1)} 
		\widehat{X}_{n}(t)=\widehat{X}_{n}(0)+\int_{0}^{t}\widehat{F}_{n}(\widehat{X}_{n}(s))\dd s+n^{-1/\alpha}[A_{n}(t)-\widetilde{D}_{n}(t)],\quad t\ge0,
	\end{align}
	with
	\begin{align*}
		\widehat{F}_{n}(x)=-n^{-1/\alpha}\beta_{n}(N_{\alpha}^{n}+n^{1/\alpha}x)=-n^{-1/\alpha}N_{\alpha}^{n} \mu_{n}+b_{n}(x),
	\end{align*}
	where $b_{n}(x)$ is defined in \eqref{def b_n}. In this case, the number of servers $N_{\alpha}^{n}=\lfloor n^{1/\alpha}\rfloor$.  
	
    Under Assumption \ref{Asp Conv}, it is easy to see that \begin{align}\label{def F alp(0,1)}
		\widehat{F}_{n}(x)\to \mathcal{R}_{\alpha}\mu+b(x)\eqqcolon F(x)\quad \text{ as }n\to\infty,
	\end{align}
	where   $b(x)$ is defined in \eqref{def b}.  
	
	We use $Z$ to represent the  limiting noise of $\widehat{X}_{n}$. As $n\to\infty$, we shall prove in Proposition \ref{Prop SPLimit A} and Lemma \ref{Lem SPLimit D} that   \begin{align*}
		n^{-1/\alpha}[A_{n} -\widetilde{D}_{n} ]\Rightarrow Z\quad\text{ in } \quad (\mathbb{D}[0,T],J_{1}),
	\end{align*}
	where $Z$ is a truncated $\alpha$--stable subordinator (cf. \cite[Theorem 1.3.15]{App09}) admitting infinitesimal generator  \begin{align}\label{def generator Z (0,1)} 
    \mathcal{L}^{\alpha}\phi(x)=C_{\infty,\alpha}\int_{0}^{1}\Phi_{x}^{\alpha}(z)\dd z, 
	\end{align}
	with \begin{align}
		\label{def Phi_x}\Phi_{x}^{\alpha}(z)\coloneqq [\phi(x+z)-\phi(x)]z^{-(1+\alpha)}.
	\end{align} 
\subsubsection{The case $\alpha=1$} Different from the case $\alpha\in(0,1)$, we compensate both $A_{n}$ and $D_{n}$ as in \eqref{def tilde A tilde D}, yielding the following representation of $\widehat{X}_{n}$:
\begin{align*}
	 \widehat{X}_{n}(t)=\widehat{X}_{n}(0)+\int_{0}^{t}\widehat{F}_{n}(\widehat{X}_{n}(s))\dd s+ \frac{\widetilde{A}_{n}(t)-\widetilde{D}_{n}(t)}{n} ,\quad t\ge0,
\end{align*}
    	where  
    \begin{align*}
    	\widehat{F}_{n}(x)=
    	n^{-1} N_{1}^{n}(\rho_{n}-1)\mu_{n}
    	+b_{n}(x).
    \end{align*} 
    Under   Assumption \ref{Asp HT (1,2)}, one has  \begin{align}\label{def F alp=1}
    		\widehat{F}_{n}(x)\to \mathcal{R}_{1}\mu+b(x)\eqqcolon F(x)\quad \text{ as }n\to\infty.
    	\end{align} 
    Meanwhile, as $n\to\infty$, we shall prove in Proposition \ref{Prop SPLimit A} and Lemma \ref{Lem SPLimit D} that    \begin{align*} 
    	n^{-1/\alpha}[\widetilde{A}_{n}-\widetilde{D}_{n}]\Rightarrow Z\quad\text{ in} \quad(D[0,T],J_{1}),
    \end{align*}
    where the L\'{e}vy process $Z$ has generator \begin{align}\label{def generator Z alp=1}
    	\mathcal{L}^{1}\phi(x)=C_{\infty,1}\int_{0}^{1}\Psi_{x}^{1}(z)\dd z, 
    \end{align}
    with \begin{align}
    	\label{def Psi, psi}\Psi_{x}^{\alpha}(z)\coloneqq\psi_{x}(z)z^{-(1+\alpha)},\ \alpha\in[1,2), \qquad\psi_{x}(z)\coloneqq \phi(x+z)-\phi(x)-z\phi^{\prime}(x).
    \end{align}
    	
	\subsubsection{The case $\alpha \in (1,2)$, $\gamma=1/\alpha$} We also use compensated processes $\widetilde{A}_{n}$ and $\widetilde{D}_{n}$ in \eqref{def tilde A tilde D}, so that $\widehat{X}_{n}$ admits the following representation:\begin{align}
		\label{def hat X_n dyn (1,2)}  \widehat{X}_{n}(t)=\widehat{X}_{n}(0)+\int_{0}^{t}\widehat{F}_{n}(\widehat{X}_{n}(s))\dd s+n^{-1/\alpha}[\widetilde{A}_{n}(t)-\widetilde{D}_{n}(t)],\quad t\ge0,
	\end{align}
	where 
	\begin{align}
		\label{def hat F_n  alp (1,2)} 
		\widehat{F}_{n}(x)=
		 n^{-1/\alpha} N_{\alpha}^{n}(\rho_{n}-1)\mu_{n}
		+b_{n}(x).
	\end{align}
	  By Assumption \ref{Asp g_alp(n)}, the maximal arrival batch size $g_{\alpha}(n)=\lfloor n^{1/\alpha}\rfloor$. Under  Assumption \ref{Asp HT (1,2)}, one has  \begin{align}\label{def F alp(1,2)}
		\widehat{F}_{n}(x)\to \mathcal{R}_{\alpha}\mu+b(x)\eqqcolon F(x)\quad \text{ as }n\to\infty.
	\end{align} 
	Meanwhile, as $n\to\infty$, we shall prove in Proposition \ref{Prop SPLimit A} and Lemma \ref{Lem SPLimit D} that   \begin{align}\label{lim n^-1/alp (til A_n-til D_n)}
		n^{-1/\alpha}[\widetilde{A}_{n}-\widetilde{D}_{n}]\Rightarrow Z\quad\text{ in }\quad (D[0,T],J_{1}),
	\end{align}
	where the L\'{e}vy process $Z$ has generator \begin{align}\label{def generator Z alp in(1,2) gamma=1/alp}
		\mathcal{L}^{\alpha}\phi(x)=C_{\infty,\alpha}\int_{0}^{1}\Psi_{x}^{\alpha}(z)\dd z, 
	\end{align}
	with $\Psi_{x}^{\alpha}(z)$ defined  in \eqref{def Psi, psi}.

	\subsubsection{The case $\alpha\in(1,2)$, $\gamma>1/\alpha$} In this case, by compensations \eqref{def tilde A tilde D}, $\widehat{X}_{n}$ still admits dynamic \eqref{def hat X_n dyn (1,2)} with drift \eqref{def hat F_n  alp (1,2)}. Under   Assumption \ref{Asp HT (1,2)}, the limiting drift $F(x)$ is still given by \eqref{def F alp(1,2)}. 
	
	Different from the previous case $\alpha\in(1,2)$, $\gamma=1/\alpha$, according to Assumption \ref{Asp g_alp(n)} the maximal arrival batch size now is $g_{\alpha}(n)=\lfloor n^{\gamma}\rfloor$. This different batch size yields a different limiting noise. Although the limiting noise $Z$ is still characterized by the limit \eqref{lim n^-1/alp (til A_n-til D_n)}, its generator becomes 
	\begin{align}
		\label{def generator Z alp(1,2) gamma>1/alp}\mathcal{L}^{\alpha}\phi(x)=C_{\infty,\alpha}\int_{0}^{\infty}\Psi_{x}^{\alpha}(z)\dd z, 
	\end{align}
	where  $\Psi_{x}^{\alpha}(z)$ is defined in \eqref{def Psi, psi}. 
	\subsubsection{Theorem of stochastic process limit}
	We summarize discussions on stochastic processes limits for $\alpha \in (0,2)$ as the following. 
	\begin{theorem}\label{Thm FCLT}
		Under Assumptions \ref{Asp g_alp(n)}, \ref{Asp Conv} and \ref{Asp HT (1,2)}, 
		if there exists a real-valued random variable $Y(0)$ independent of  the arrival process and the service and patience times, such that $\widehat{X}_{n}(0)\Rightarrow Y(0)$, then as $n\to\infty$, \begin{align*}
			\widehat{X}_{n} \Rightarrow Y\quad \text{ in }\quad (\mathbb{D}[0,T],J_{1}).
		\end{align*}  
        Here $Y=\{Y(t)\}_{t\ge0}$ is a stochastic process with state space $\mathcal{S}_{\alpha}$, governed by the following SDE:
		\begin{align}  \label{def SDE}
			\dd Y(t)=F(Y(t))\dd t+\dd Z(t),\quad Y(0)=y,  
		\end{align}
		where:
		\begin{itemize}
			\item as $\alpha \in (0,1)$: $y\in[-1,\infty)$, $\mathcal{S}_{\alpha}=[-1,\infty)$, $F(x)$ is determined by \eqref{def F alp(0,1)}, $Z$ is a truncated $\alpha$--stable subordinator whose jumps are constrained in $(0,1]$ with generator  \eqref{def generator Z (0,1)};
			\item  as $\alpha=1$: $\mathcal{S}_{1}=\mathbb{R}$, $F(x)$ is determined by \eqref{def F alp=1},  $Z$ is a L\'{e}vy process with generator \eqref{def generator Z alp=1};
			\item as $\alpha\in (1,2)$ with $\gamma=1/\alpha$: $\mathcal{S}_{\alpha}=\mathbb{R}$, $F(x)$ is determined by \eqref{def F alp(1,2)}, $Z$ is a L\'{e}vy process with generator \eqref{def generator Z alp in(1,2) gamma=1/alp};
			\item  as $\alpha\in(1,2)$ with $\gamma>1/\alpha$: $\mathcal{S}_{\alpha}=\mathbb{R}$, $F(x)$ is determined by \eqref{def F alp(1,2)},  $Z$ is an   $\alpha$--stable process with generator \eqref{def generator Z alp(1,2) gamma>1/alp}.
		\end{itemize}
	\end{theorem}
	\begin{remark}
		We give some explanations for the limiting process:
		\begin{itemize}[leftmargin=*]
			\item For the case $\alpha\in(0,1)$, the state space $\widehat{E}_{n}$ of $\widehat{X}_{n}$  admits a lower bound $-n^{-1/\alpha}N_{\alpha}^{n}\to -1$ as $n\to\infty$. Since $\widehat{X}_{n}(0)\Rightarrow Y(0)$, one must set $Y(0)\in[-1,\infty)$. Note that $F(x)>0$ for all $x<-1$ and $F(-1)=0$. $Z$ is a subordinator. According to the dynamical behavior of \eqref{def SDE}, $[-1,\infty)$ is also the state space of $Y$.  
			\item For the case  $\alpha\in[1,2)$, the L\'{e}vy measure of $Z$ is supported on $(0,\infty)$. The compensation makes its first moment meaningful, and we  see from L\'{e}vy--It\^{o} decomposition that $\mathbb{E}Z(t)=0$ for all $t\ge0$, so that  the state space of $Y$ is $\mathbb{R}$; cf. \cite[Theorem 24.10, p. 152]{Sat99}. This also matches the setting of $\widehat{E}_{n}$.
			\item For the case $\alpha\in(1,2)$, $\gamma>1/\alpha$, one can write $\mathcal{L}^{\alpha}\phi(x)=\widetilde{\mathcal{L}}^{\alpha}\phi(x)-[C_{\infty,\alpha}/(\alpha-1)]\phi^{\prime}(x)$, where \begin{align*}
				\widetilde{\mathcal{L}}^{\alpha}\phi(x)=\int_{0}^{\infty}[\phi(x+z)-\phi(x)-z\phi^{\prime}(x)\mathbf{1}_{\{\vert z\vert\le 1\}}]\frac{C_{\infty,\alpha}}{z^{1+\alpha}}\dd z 
			\end{align*}
			denotes the  $\alpha$--stable generator.
			\item  Theorem \ref{Thm FCLT} itself does not require the concrete form of $\mathcal{R}_{\alpha}$, only convergence in  Assumption \ref{Asp HT (1,2)} is needed.  The specification of $\mathcal{R}_{\alpha}$ is only used in  deriving quantitative results; see Lemma \ref{Lem R_n,aph-R_alp}.
		\end{itemize}
	\end{remark}

	\subsection{Steady-state approximations}\label{Subsec W1Rate}

	Let $\widehat{\nu}_{n}$ be the stationary distribution of   $\widehat{X}_{n}$ and let $\pi$ be that of $Y$; see Lemmas \ref{Lem Ergod hat X_n} and \ref{Lem Ergod Y Y_epsilon} respectively for their existence.  We will derive the rate of convergence of $\widehat{\nu}_{n}$ to $\pi$ in $\mathbf{W}_{1}$--distance.
	 
	\begin{theorem}\label{Thm Rate} 
		Under Assumptions \ref{Asp g_alp(n)}, \ref{Asp Conv} and \ref{Asp HT (1,2)}, the following hold. 
        
        \noindent 
		{\rm (i)} For $\alpha\in(0,1)$,
		\begin{align*}
			\mathbf{W}_{1}(\widehat{\nu}_{n},\pi)\lesssim \max\left\{n^{-1},n^{1-1/\alpha}\right\}+\vert \theta_{n}-\theta\vert+\vert\mu_{n}-\mu\vert.
		\end{align*}
		{\rm (ii)} For $\alpha=1$, 
		\begin{align*}
			\mathbf{W}_{1}(\widehat{\nu}_{n},\pi)\lesssim  (n^{-1}\log n)^{1/2}+\vert \theta_{n}-\theta\vert+ \vert\mu_{n}-\mu\vert \log n.
		\end{align*}
		{\rm (iii)} For $\alpha\in(1,2),\gamma=1/\alpha$,
		\begin{align*}
			\mathbf{W}_{1}(\widehat{\nu}_{n},\pi)\lesssim n^{ 1/2-1/\alpha}+\vert \theta_{n}-\theta\vert+\vert\mu_{n}-\mu\vert n^{1-1/\alpha} .
		\end{align*}   
        {\rm (iv)} For $\alpha\in(1,2),\gamma>1/\alpha$,
        \begin{align*}
        	\mathbf{W}_{1}(\widehat{\nu}_{n},\pi)\lesssim \max\left\{n^{1/2-1/\alpha},n^{1-1/\alpha+\gamma(1-\alpha)}\right\} +\vert \theta_{n}-\theta\vert+ \vert\mu_{n}-\mu\vert n^{1-1/\alpha} .
        \end{align*}   
	\end{theorem}

	\begin{remark} Let us comment on the above quantitative results. 
    \begin{itemize}[leftmargin=*]
    \item Suppose the errors about $\vert \theta_{n}-\theta\vert$ and $ \vert\mu_{n}-\mu\vert$ vanish rapidly. Then the distance $\mathbf{W}_{1}(\widehat{\nu}_{n},\pi)$  achieves the following rate bounds: 
\begin{itemize}
    \item \textbf{$\alpha \in (0,1)$}:  $\mathbf{W}_{1}(\widehat{\nu}_{n},\pi)\lesssim \max\{n^{-1},n^{1-1/\alpha}\}$.
    \item \textbf{$\alpha=1$}:  $\mathbf{W}_{1}(\widehat{\nu}_{n},\pi)\lesssim (n^{-1}\log n)^{1/2}$.
    \item \textbf{$\alpha\in(1,2)$, $\gamma=1/\alpha$}: $\mathbf{W}_{1}(\widehat{\nu}_{n},\pi)\lesssim n^{ 1/2-1/\alpha}$.
    \item \textbf{$\alpha \in (1,2)$, $\gamma>1/\alpha$}:  $\mathbf{W}_{1}(\widehat{\nu}_{n},\pi)\lesssim \max\{n^{1/2-1/\alpha},n^{1-1/\alpha+\gamma(1-\alpha)}\}$.
\end{itemize} 
        \item As $\alpha \uparrow 1$, the upper bounds of $\mathbf{W}_{1}(\widehat{\nu}_{n},\pi)$ show a discontinuity. This phenomenon occurs in many results on heavy-tailed CLTs. For example, the $\mathbf{W}_{\beta}$--distance convergence rate of non-integrable stable approximation  is $n^{-1}+n^{1-1/\alpha}$ for $\alpha\in(0,1)$, which jumps to $n^{-1}(\log n)^{2}$ at $\alpha=1$; see \cite[Theorem 1.6]{CNXYZ22}. See the same phenomenon in the quantitative stable CLT in total variation distance \cite[Theorem 1.1]{LXY25}.
        \end{itemize}
	\end{remark}
  \section{Simulation and example}\label{Sec Sim}
    \subsection{Performance measure approximations}\label{Subsec Sim}We employ simulations to improve understanding of the  queueing system and the stationary distribution $\pi$ of the Markov process $Y$. Let $Y(\infty)$ be a realization of $\pi$, i.e. $Y(\infty)\sim\pi$.
    \subsubsection{Simulation scheme}~{}We briefly introduce the simulation approaches and objects.

    To sample from the stationary distribution $\pi$, we use the Unadjusted Langevin algorithm (ULA), applying the Euler--Maruyama (EM) scheme to SDE \eqref{def SDE}.    The EM scheme associated to SDE \eqref{def SDE} with step size $\eta>0$ reads as \begin{align}\label{def EM}
    	Y^{\rm EM}_{k+1}= Y^{\rm EM}_{k} + \eta F(Y^{\rm EM}_{k})+[Z((k+1)\eta)-Z(k\eta)],\quad Y_{0}=y, \quad k\in\mathbb{Z}_{\ge0}.
    \end{align}
    For fixed $\eta>0$,  $\mathrm{Law}(Y^{\rm EM}_{k})$ converges to $\pi$ as $k\to\infty$. We denote  $\Delta Z_{k+1}\coloneqq Z((k+1)\eta)-Z(k\eta)$, $k\in\mathbb{Z}_{\ge0}$, and for given $\delta>0$, it can be written as a sum of small jumps, large jumps and compensation: \begin{align*}
    	\Delta Z_{k+1}=Z_{k+1}^{\le\delta}+Z_{k+1}^{>\delta}-Z_{k+1}^{c}1_{\{\alpha\in[1,2)\}}.
    \end{align*}
    We then introduce the simulations for these three parts respectively.
    
    \underline{Small jumps $Z_{k+1}^{\le\delta}$.} There are infinitely many small jumps, which is hard to simulate in computer. We instead simulate its mean as an approximation of cumulative small jumps. In words,  for $\alpha\in(0,1)$, we use
    \begin{align*}
    	Z_{k+1}^{\le\delta}\approx \eta\int_{0}^{\delta} C_{\infty,\alpha}z^{- \alpha}\dd z=  \frac{C_{\infty,\alpha}\eta\delta^{1-\alpha}}{(1-\alpha)}.
    \end{align*}
    For $\alpha\in[1,2)$, we also need to consider the small jumps, but their mean will be canceled by compensation; see the part introducing compensation later.
    
    \underline{Large jumps $Z_{k+1}^{\ge\delta}$.} Once $\delta>0$ is given, there are finite-many jumps larger than $\delta$. We simulate them by 
    \begin{align*}
    	Z_{k+1}^{>\delta}\approx\sum_{j=1}^{\mathcal{N}^{(k+1)}}\mathcal{H}^{(k+1)}_{j}.
    \end{align*}
    Here, $\mathcal{N}^{(k+1)}$'s are independent $\text{Poisson}(\eta C_{\infty,\alpha}/C_{\delta})$ random variables counting jumps during the $(k+1)$-th step. The corresponding jump sizes  $\mathcal{H}^{(k+1)}_{1},\cdots,\mathcal{H}^{(k+1)}_{\mathcal{N}^{(k+1)}}$ are i.i.d. random variables sharing the common density \begin{align*}
    	p_{\delta}(z)=\frac{C_{\infty,\alpha}z^{-(1+\alpha)}}{\int_{\delta}^{B}C_{\infty,\alpha}z^{-(1+\alpha)}\dd z}=C_{\delta}z^{-(1+\alpha)},\quad \delta\le z\le B,
    \end{align*}
    where $C_{\delta}\coloneqq \alpha/(\delta^{-\alpha}-B^{-\alpha})$,  $B=1$ for $\gamma=1/\alpha$ and $B=\infty$ for $\gamma>1/\alpha$. It is actually a truncated Pareto distribution with normalization constant $C_{\delta}$.
    
    \underline{Compensation $Z_{k+1}^{c}$ for $\alpha\in[1,2)$.} For $\alpha\in[1,2)$, the compensation  is given by the mean over $(0,B]$. Note that our approximation of small jumps, namely the mean over $(0,\delta)$, is canceled with the compensation over $(0,\delta)$, so one has
      \begin{align*}	Z_{k+1}^{c}=\int_{\delta}^{B}C_{\infty,\alpha}z^{-\alpha}\dd z=\left\{\begin{array}{ll}
    		C_{\infty,1}\log \delta^{-1},&\alpha=1,\\
    		C_{\infty,\alpha}(\delta^{1-\alpha}-B^{1-\alpha})/(\alpha-1),&\alpha\in(1,2).
    	\end{array}\right.
    \end{align*}
    Therefore, we approximate $\Delta Z_{k+1}$ by
    \begin{align*}
    	\Delta Z_{k+1}\approx \sum_{j=1}^{\mathcal{N}^{(k+1)}}\mathcal{H}^{(k+1)}_{j}+\eta m_{\delta},
    \end{align*}
    where \begin{align*}
    	m_{\delta}\coloneqq \left\{\begin{array}{ll}
    	  C_{\infty,\alpha}\delta^{1-\alpha}/(1-\alpha),&\alpha\in(0,1),\\
    		-C_{\infty,1}\log \delta^{-1},&\alpha=1,\\
    	- C_{\infty,\alpha}(\delta^{1-\alpha}-1)/(\alpha-1),&\alpha\in(1,2),\gamma=1/\alpha,\\
    	- C_{\infty,\alpha}\delta^{1-\alpha}/(\alpha-1),&\alpha\in(1,2),\gamma>1/\alpha.
    	\end{array}\right.
    \end{align*}
    We run the EM scheme \eqref{def EM} with $\eta=10^{-4}$ and $10^{6}$ iterations for each path, and run EM paths independently, using frequency to approximate probability distribution.

     For the queueing system and stationary distribution $\pi$ of its limiting SDE, we explore the following via simulation:
    \begin{itemize}
    	\item Shape of density of stationary distribution;
    	
    	\item Expected waiting time;
    	
    	\item Expectation and variance ($\gamma=1/\alpha$ only) for $Y(\infty)^{+}$;
    	
    	\item Positive (delay) probability $\mathbb{P}(Y(\infty)>0)$;
    	
    	\item Abandonment probability.
    \end{itemize}
    We independently run $5000$ EM paths for each $\alpha$ for densities plots, and run $50000$ EM paths for each $\alpha$  for calculating other quantities.
    
    \subsubsection{The stationary distribution $\pi$ for different $\alpha,\gamma$}
\begin{figure}[tbh]
    	\centering
    	
    	\includegraphics[width=0.8\linewidth]{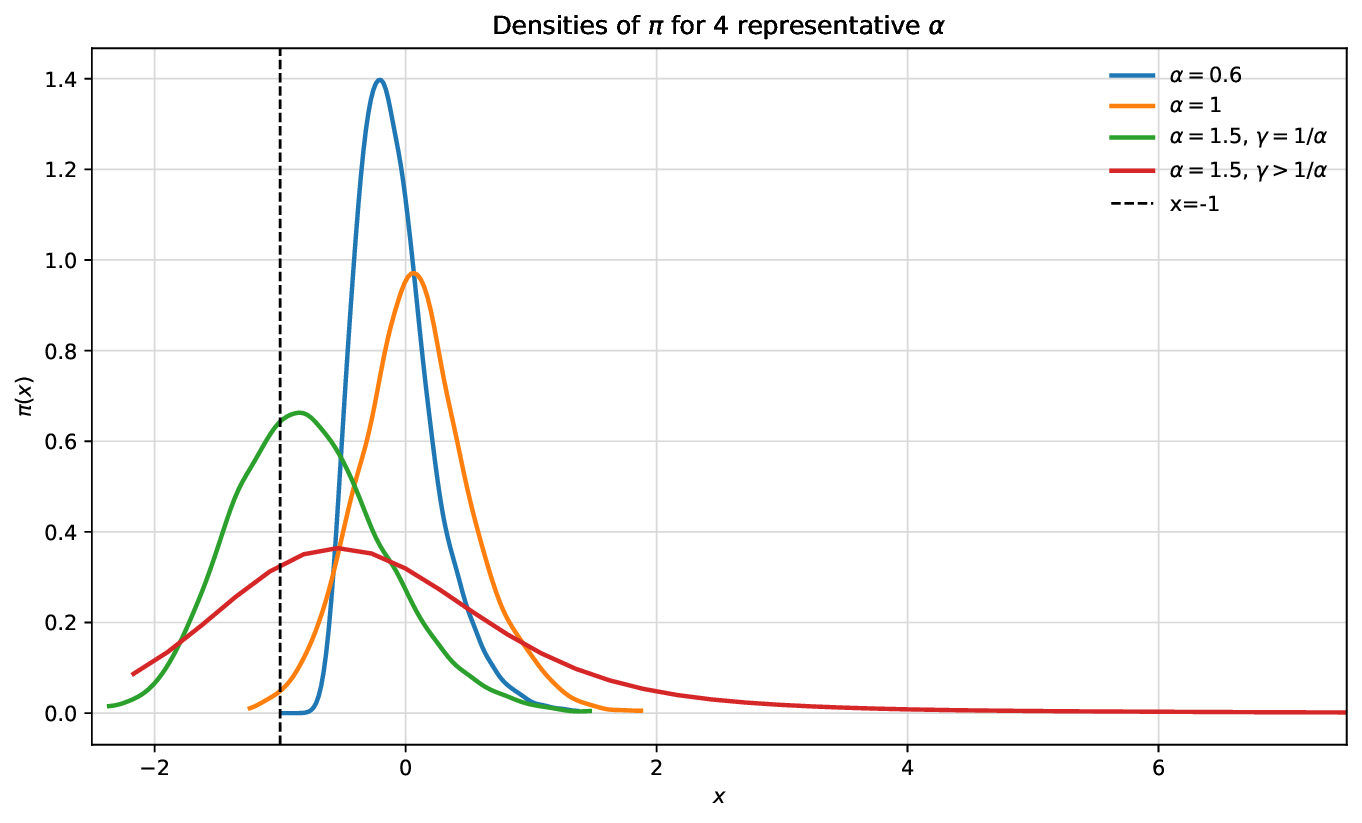}
    	
    	\caption{Comparison of 4 representative densities}
    	\label{Fig 4 plots in 1}
    \end{figure}

    We plot densities for 4 representative $(\alpha,\gamma)$ pairs: $\alpha=0.6,1,1.5$ for $\gamma=1/\alpha$ and $\alpha=1.5$, $\gamma=1/\alpha+1.5$ in Figure \ref{Fig 4 plots in 1}.

    \subsubsection{Mean and variance of queue size}
    We consider the mean and variance of limiting queue size $Y(\infty)^{+}$, i.e., the steady-state of the scaling limit of the queue length process $\mathcal{Q}_{n}(t)=(X_{n}(t)-N_{\alpha}^{n})^{+}$.
     
    In particular, we simulate \begin{itemize}
    	\item $\mathbb{E}[Y(\infty)^{+}]$ for\begin{itemize}
    		\item $40$ different $\alpha\in(0,2)$ with $\gamma=1/\alpha$, including $\alpha=1$;
    		\item  $15$ different $\alpha\in(1,2)$ with $\gamma>1/\alpha$;
    	\end{itemize}
    	\item $\mathrm{Var}[Y(\infty)^{+}]$ for above $40$ different  $\alpha\in(0,2)$ with $\gamma=1/\alpha$.
    \end{itemize}

\begin{figure}[tbh]
       	\centering 
       	\begin{subfigure}[t]{0.33\linewidth}
       		\centering
       		\includegraphics[width=\linewidth]{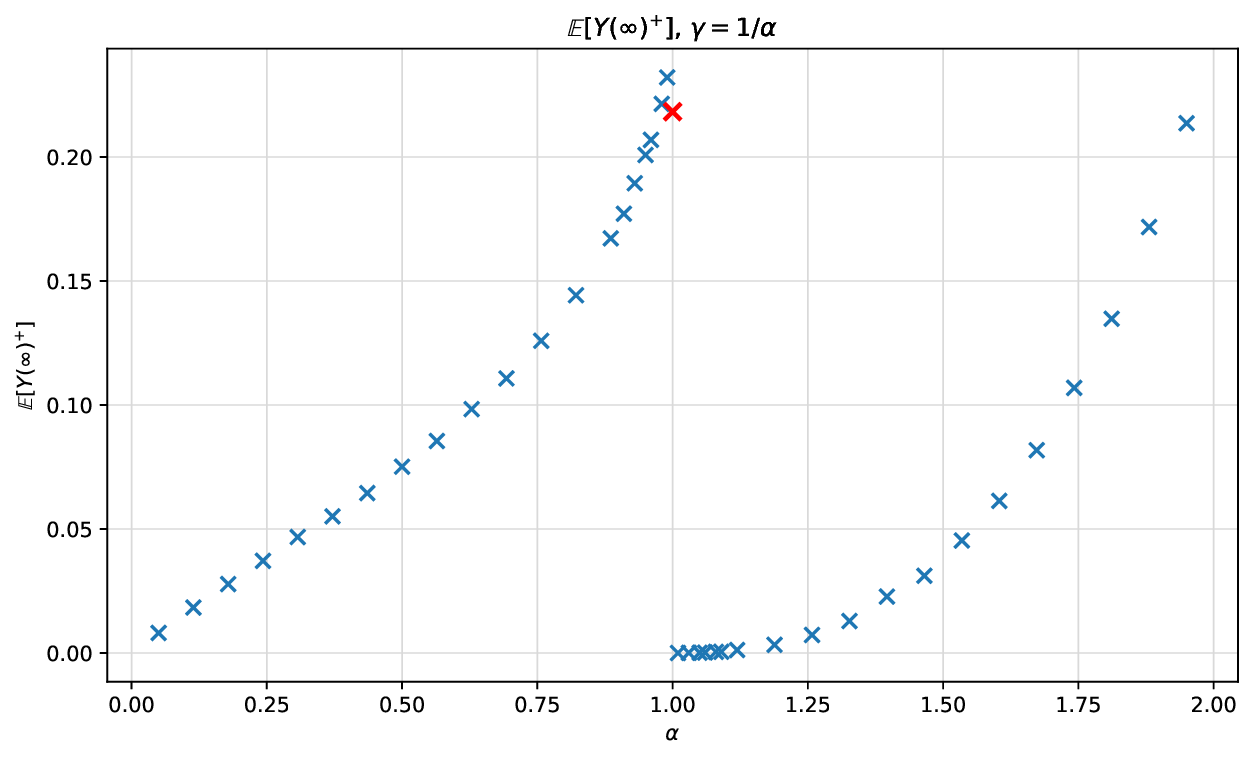}
       		\caption{$\mathbb{E}[Y(\infty)^{+}]$, $\gamma=1/\alpha$}
       	\end{subfigure}%
       	\hfill
       	\begin{subfigure}[t]{0.33\linewidth}
       		\centering
       		\includegraphics[width=\linewidth]{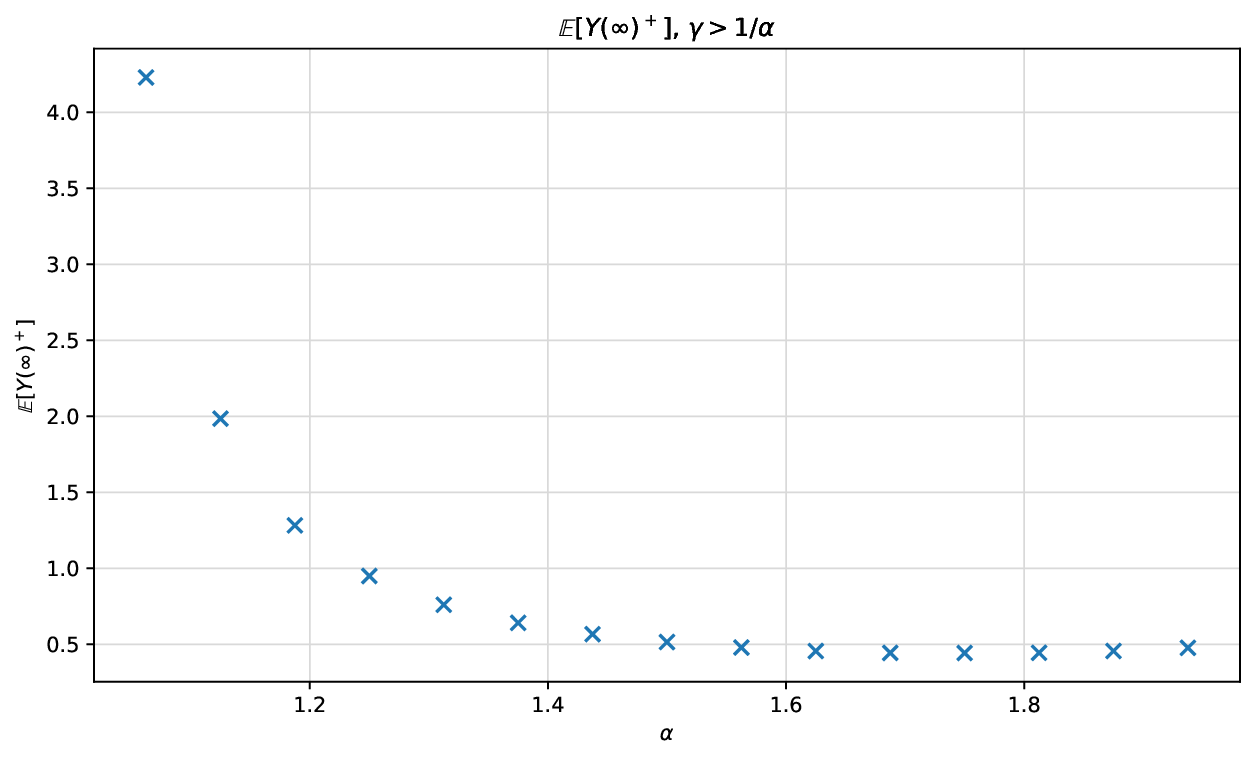}
       		\caption{$\mathbb{E}[Y(\infty)^{+}]$, $\gamma>1/\alpha$}
       	\end{subfigure}%
       	\hfill
       	\begin{subfigure}[t]{0.33\linewidth}
       		\centering
       		\includegraphics[width=\linewidth]{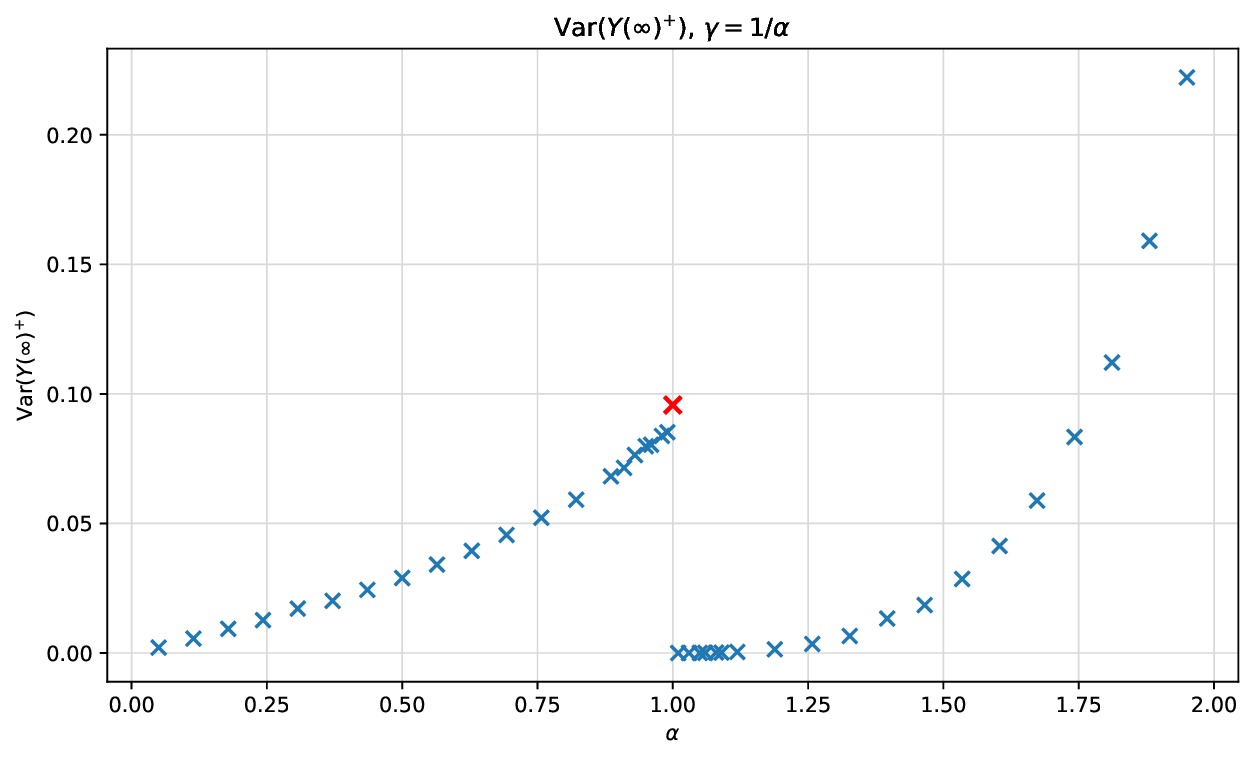}
       		\caption{$\mathrm{Var}[Y(\infty)^{+}]$, $\gamma=1/\alpha$}
       	\end{subfigure}%
       	\caption{$\mathbb{E}[Y(\infty)^{+}]$ and $\mathrm{Var}[Y(\infty)^{+}]$ for different $(\alpha,\gamma)$}
       	\label{Fig mean and variance}
       \end{figure}

    We see from Figure \ref{Fig mean and variance} that  $\mathbb{E}[Y(\infty)^{+}]\downarrow 0$ as $\alpha\downarrow1$, let us intuitively explain this phenomenon by the case $\alpha\in(1,2)$ with $\gamma=1/\alpha$. Consider the $\alpha$--dependent operator $ \mu^{-1}\mathcal{A}$, where $\mathcal{A}$ is the generator of $Y$. Then $\mu^{-1}\mathcal{A}$ is $\pi$--invariant, and $\mu^{-1}\mathcal{A}$ generates $Y(t/\mu)$. For a test function $\phi$ with sufficient regularity, one has\begin{align*}
    (\mu^{-1}\mathcal{A})\phi(x)=\left[-\frac{1}{(\alpha-1)\zeta(\alpha)}+x^{-}-\frac{\theta}{\mu} x^{+}\right]\phi^{\prime}(x)+\frac{1}{\mu}\mathcal{L}^{\alpha}\phi(x).
    \end{align*}
    As $\alpha\downarrow 1$, we have $\zeta(\alpha)(\alpha-1)\to 1$ and $\mu\to \infty$. Thus, 
    \begin{align*}
\lim_{\alpha\downarrow1}(\mu^{-1}\mathcal{A})\phi(x)=(x^{-}-1)\phi^{\prime}(x).
    \end{align*}
    The right-hand side generates an ODE attracted by $\{-1\}$. In other words, $\pi$ weakly converges to $\delta_{-1}$ as $\alpha\downarrow 1$, hence $\mathbb{E}[Y(\infty)^{+}]\downarrow 0$. 
    
    We see also from Figure \ref{Fig mean and variance} that  $\mathbb{E}[Y(\infty)^{+}]\uparrow \infty$ as $\alpha\uparrow 1$. Note that the queueing process is scaled by $n^{-1/\alpha}$ for $\alpha\in(0,1)$ and is scaled by $n\log n$ for $\alpha=1$; hence, the pre-limit process for $\alpha\in(0,1)$ satisfies  \begin{align*}
    	n^{-1/\alpha}[X_{n}-\lfloor n^{1/\alpha}\rfloor]=n^{-1/\alpha}[X_{n}-\lfloor n\log n\rfloor]+n^{-1/\alpha}[\lfloor n^{1/\alpha}\rfloor-\lfloor n\log n\rfloor].
    \end{align*}
     By Theorem \ref{Thm FCLT}, as $\alpha=1$, $n^{-1}[X_{n}-\lfloor n\log n\rfloor]\Rightarrow Z$ as $n\to\infty$, so as $\alpha\uparrow 1$,
     \begin{align*}
     		n^{-1/\alpha}[X_{n}-\lfloor n^{1/\alpha}\rfloor]\asymp\log n,
     \end{align*}
     which yields the explosion.

     \subsubsection{Expected waiting time $\mathcal{W}_{n}$}  
\begin{figure}[tbh]
    	\centering 
    	\begin{subfigure}[t]{0.49\linewidth}
    		\centering
    		\includegraphics[width=\linewidth]{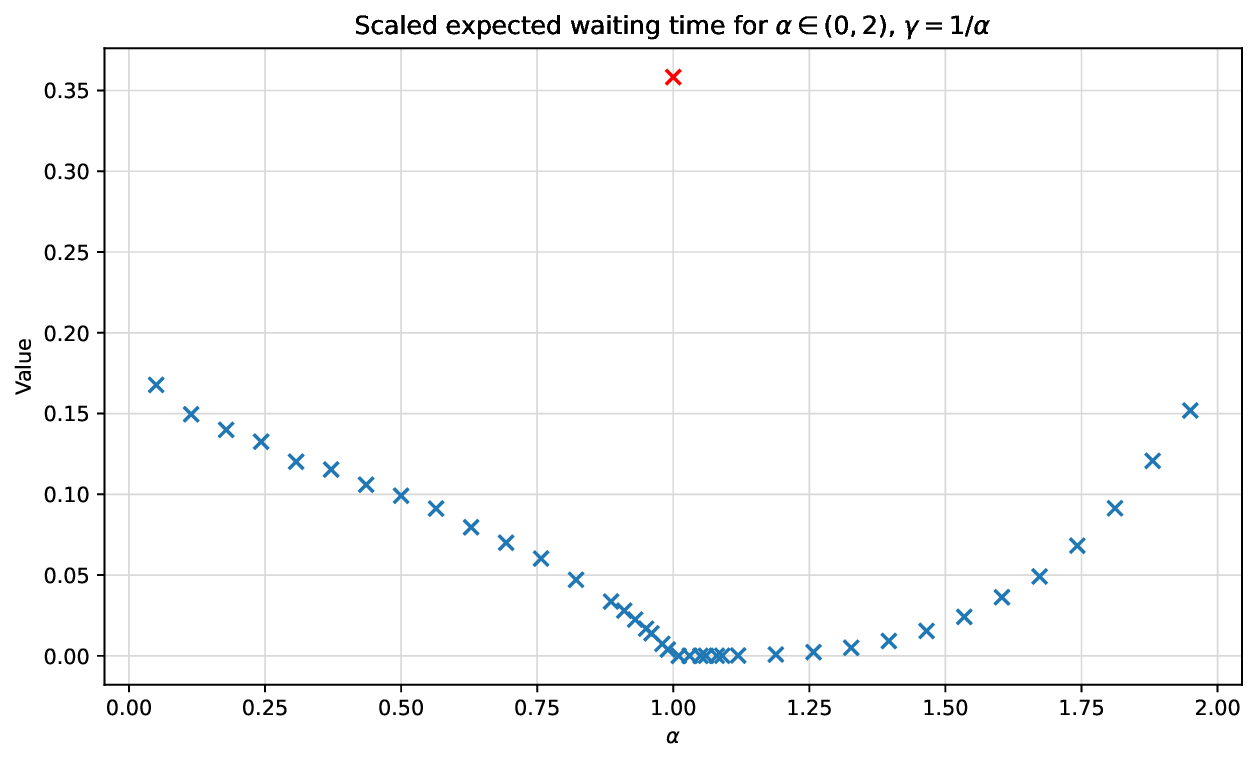}
    		\caption{$\alpha\in(0,2)$, $\gamma=1/\alpha$}
    	\end{subfigure}%
    	\hfill
    	\begin{subfigure}[t]{0.49\linewidth}
    		\centering
    		\includegraphics[width=\linewidth]{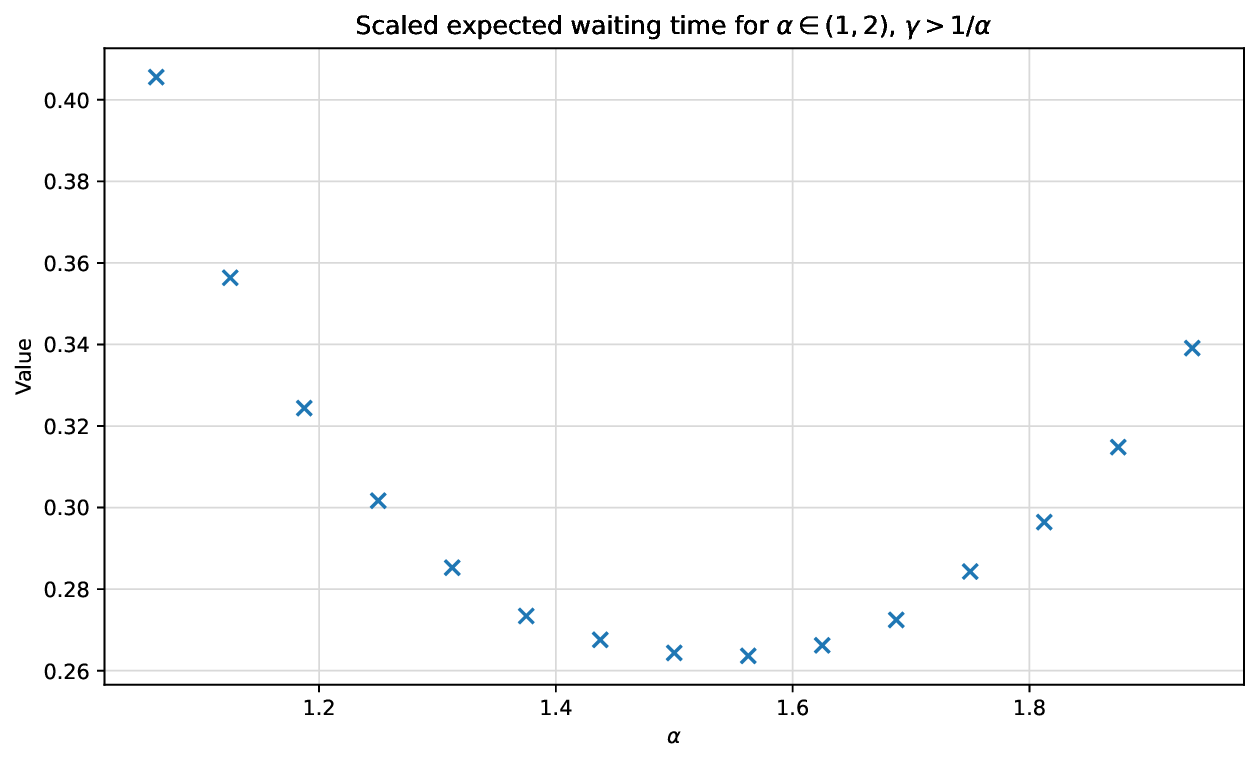}
    		\caption{$\alpha\in(1,2)$, $\gamma>1/\alpha$}
    	\end{subfigure}%
    	\caption{Scaled expected waiting  time $\mu^{-1}\mathbb{E}[Y(\infty)^{+}]$ for different $(\alpha,\gamma)$ }
    	\label{Fig EWT}
    \end{figure}

By Little's law \cite{Lit61},  one knows that 
    \begin{align*}
    	\mathbb{E}[\mathcal{Q}_{n}] = \mathbb{E} [(X_{n} - N_{\alpha}^{n})^{+}] = \Lambda_{n} \mathbb{E} [\mathcal{W}_{n}].
    \end{align*} 
    By \eqref{def hat X_n}, it gives that
    \begin{align*}
  \mathbb{E}\left[ n^{-1/\alpha} \mathcal{Q}_{n} \right]=\mathbb{E}[\widehat{X}_{n}^{+}]=n^{-1/\alpha}N_{\alpha}^{n}\mathbb{E}[(\overline{X}_{n}-1)^{+}]=(\Lambda_{n}/N_{\alpha}^{n})n^{-1/\alpha}N_{\alpha}^{n}\mathbb{E}[\mathcal{W}_{n}].
    \end{align*}
    By convergence and the definition \eqref{def rho_n}, in the critically loaded regime, one has 
    \begin{align*}
    	\mathbb{E}[\mathcal{Q}_{n}] \asymp n^{1/\alpha}, 
    	\quad
    	\mathbb{E}[\mathcal{W}_{n}] \asymp n^{1/\alpha}/N_{\alpha}^{n},\quad (\Lambda_{n}/N_{\alpha}^{n})\asymp \mu_{n},
    \end{align*}
  	implying
    \begin{align}\label{lim ExpWaiT}
    	\lim_{n\to\infty}\mathbb{E}\left[ n^{-1/\alpha}\mathcal{Q}_{n} \right]=\mu \lim_{n\to \infty}\mathbb{E}\left[n^{-1/\alpha}N_{\alpha}^{n}\mathcal{W}_{n}\right].
    \end{align} 
   	According to \eqref{lim ExpWaiT}, we use $\mu^{-1}\mathbb{E}[Y(\infty)^{+}]$ to approximate the scaled expected waiting times $\mathbb{E}\left[n^{-1/\alpha}N_{\alpha}^{n}\mathcal{W}_{n}\right]$. We  again simulate for $40$ aforementioned different $\alpha\in(0,2)$ with $\gamma=1/\alpha$ and $15$ different $\alpha\in(1,2)$ with $\gamma>1/\alpha$. See the results in Figure \ref{Fig EWT}.

	\subsubsection{Delay probability}
\begin{figure}[tbh]
	\centering 
	\begin{subfigure}[t]{0.49\linewidth}
		\centering
		\includegraphics[width=\linewidth]{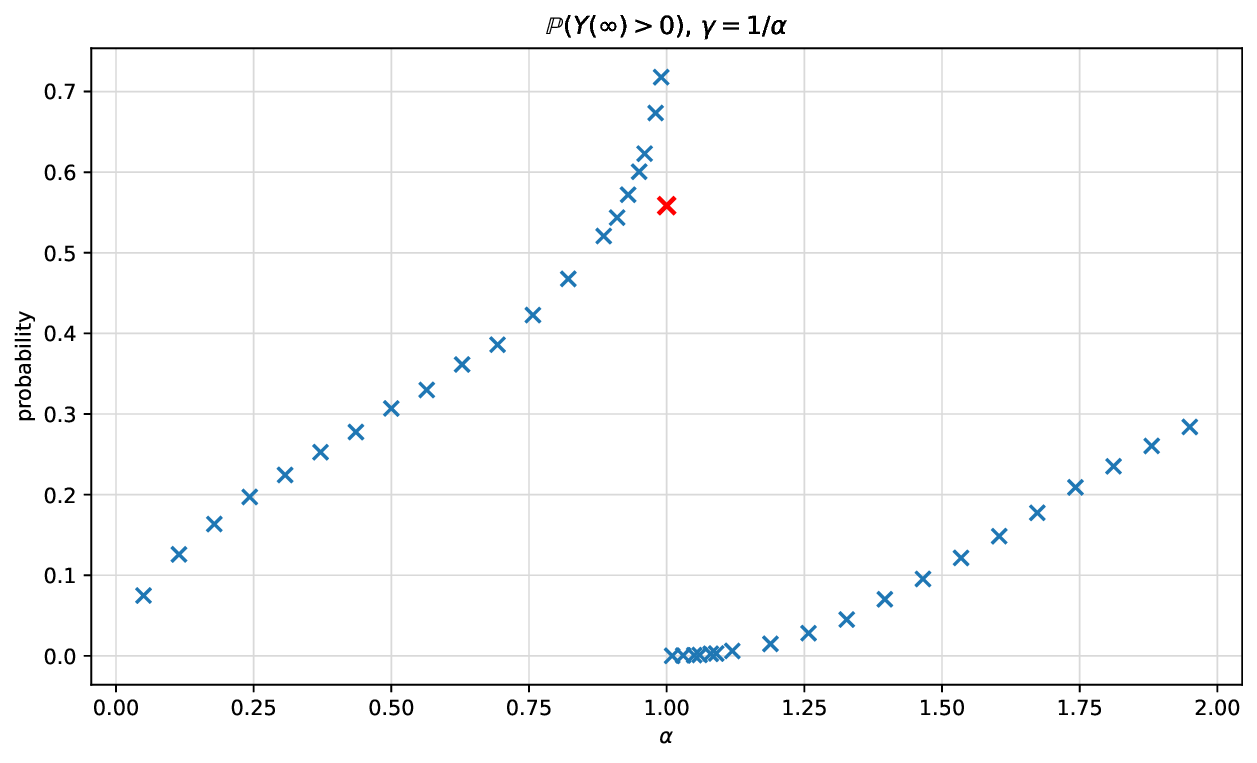}
		\caption{$\alpha\in(0,2)$, $\gamma=1/\alpha$}
	\end{subfigure}%
	\hfill
	\begin{subfigure}[t]{0.49\linewidth}
		\centering
		\includegraphics[width=\linewidth]{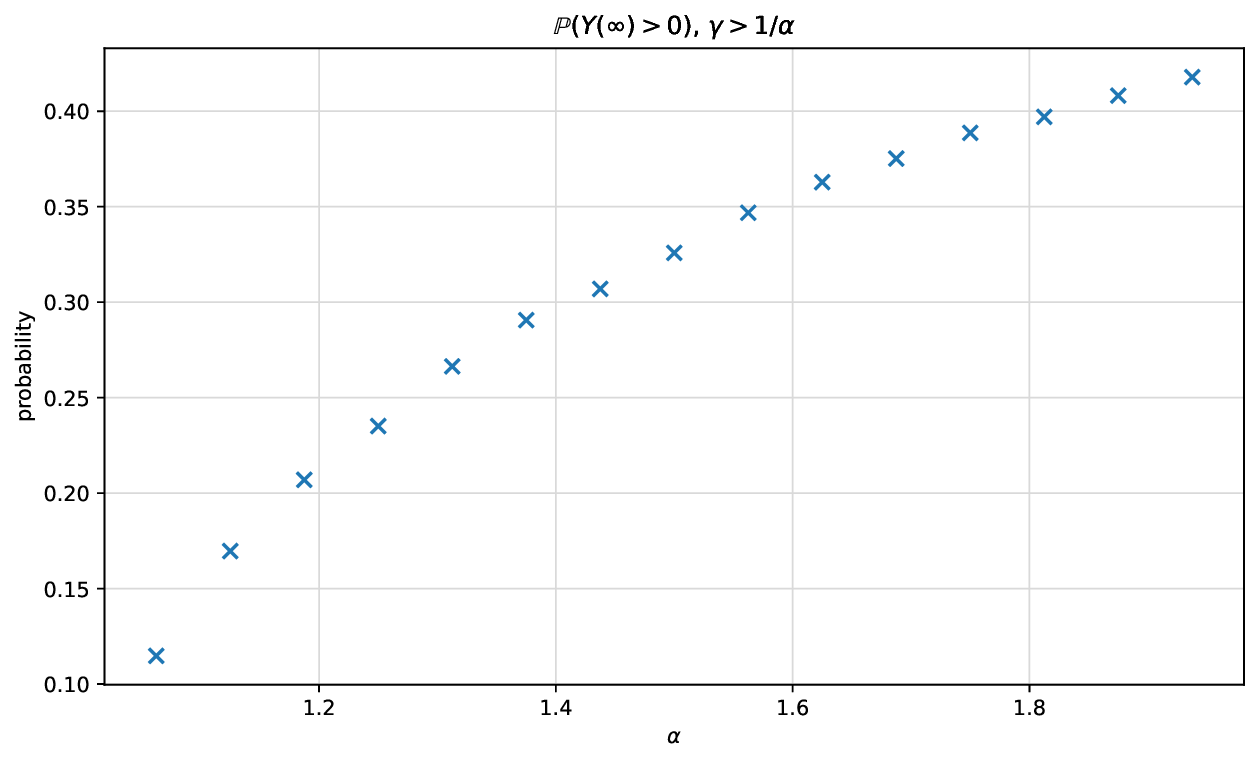}
		\caption{$\alpha\in(1,2)$, $\gamma>1/\alpha$}
	\end{subfigure}%
	\caption{Delay probability $\mathbb{P}(Y(\infty)>0)$ for different $(\alpha,\gamma)$}
	\label{Fig P(Y>0)}
\end{figure}

	For the delay probability $\mathbb{P}(Y(\infty)>0)$, we again simulate for aforementioned  $40$ different $\alpha\in(0,2)$ with $\gamma=1/\alpha$ and  $15$ different $\alpha$ with $\gamma=1/\alpha+1.5$. See the results in Figure \ref{Fig P(Y>0)}.

	\subsubsection{Abandonment probability}
	Let $X_{n}(\infty)$ be a realization of ergodic distribution of $X_{n}$ and let $\widehat{X}_{n}(\infty)$ be a realization of $\widehat{\nu}_{n}$. The abandonment probability in the $n$-server system satisfies (see \cite{GMR02}): 
   \begin{align*}
   	\mathbb{P}_{n}\left(\text{"Abandonment"}\right)\coloneqq \frac{\theta_{n}}{\Lambda_{n}}\mathbb{E} [\left(X_{n}(\infty)-N_{\alpha}^{n}\right)^{+}]=\frac{\theta_{n}n^{1/\alpha}}{\Lambda_{n}}\mathbb{E}[\widehat{X}_{n}(\infty)^{+}],
	\end{align*} 
	
 Similar to the standard M/M/$n$+M queues in the Halfin--Whitt regime, the abandonment probability in the $n$-system converges after a proper scaling: 
   \begin{align*}
\frac{N_\alpha^n }{n^{1/\alpha}} 	\mathbb{P}_{n}\left(\text{"Abandonment"}\right)=\frac{\theta_{n}N_{\alpha}^{n} }{\Lambda_{n}}\mathbb{E}[\widehat{X}_{n}(\infty)^{+}] \approx
\frac{\theta_{n} }{\mu_{n}}\mathbb{E}[\widehat{X}_{n}(\infty)^{+}]\to\frac{\theta}{\mu}\mathbb{E}\left[Y(\infty)^{+}\right].
	\end{align*}
   We therefore use $(\theta/\mu)\mathbb{E}[Y(\infty)^{+}]$ as an approximation of the scaled abandonment probability.  Here we note by \eqref{eqn-Lambda_n/N^n-conv} that in the critically loaded regime $\Lambda_{n}/N_{\alpha}^{n}\approx\mu_{n}$  and $N_{\alpha}^{n}/n^{1/\alpha}$ is of order $1, \log n$, and $n^{1-1/\alpha}$ for $\alpha\in(0,1)$, $\alpha=1$, and $\alpha\in(1,2)$, respectively. 
   
\begin{figure}[tbh]
    	\centering 
    	\begin{subfigure}[t]{0.33\linewidth}
    		\centering
    		\includegraphics[width=\linewidth]{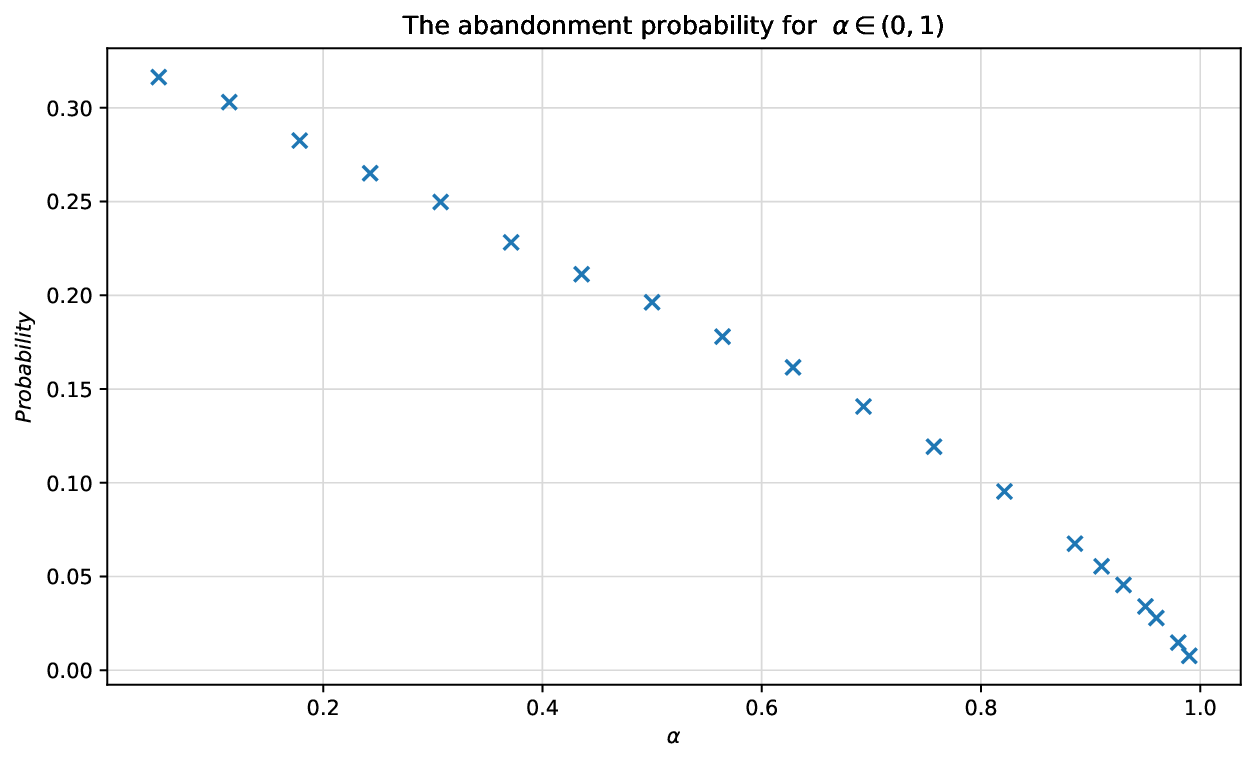}
    		\caption{$\alpha\in(0,1)$, $\gamma=1/\alpha$}
    	\end{subfigure}%
    	\hfill
    	\begin{subfigure}[t]{0.33\linewidth}
    		\centering
    		\includegraphics[width=\linewidth]{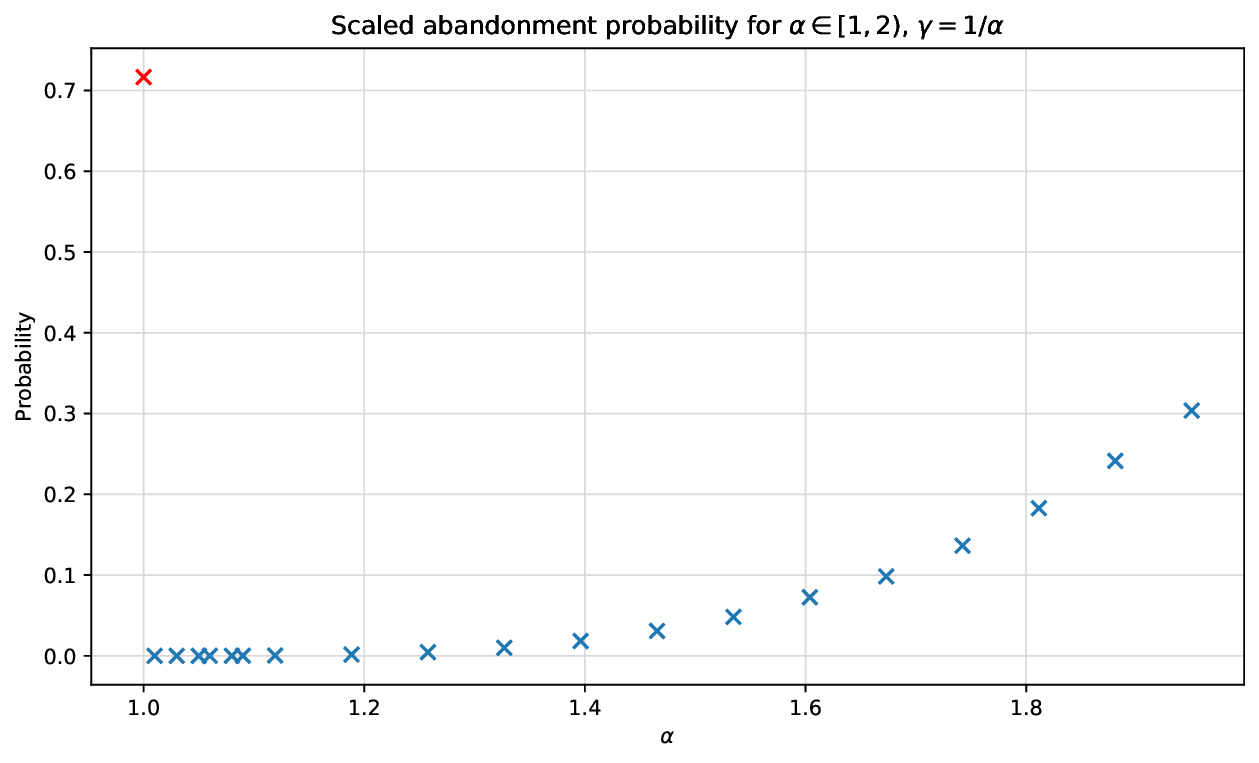}
    		\caption{$\alpha\in[1,2)$, $\gamma=1/\alpha$}
    	\end{subfigure}%
    	\hfill
    	\begin{subfigure}[t]{0.33\linewidth}
    		\centering
    		\includegraphics[width=\linewidth]{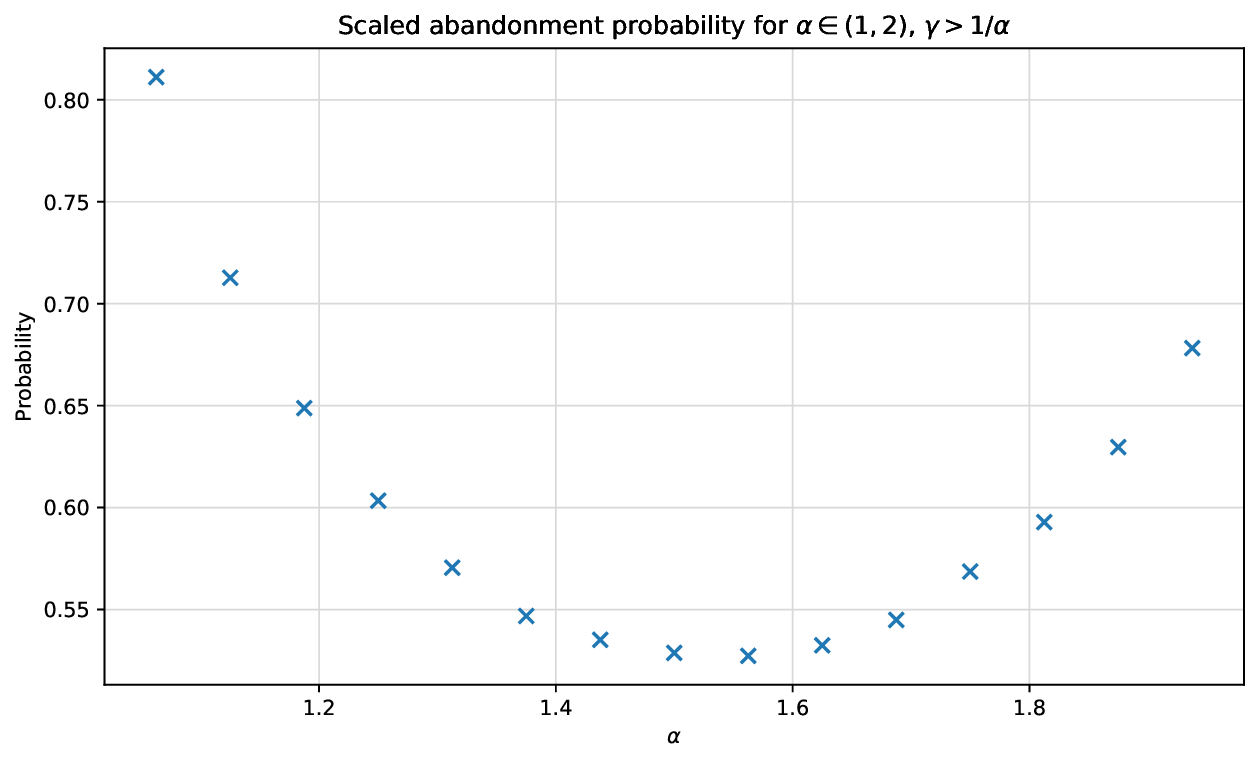}
    		\caption{$\alpha\in(1,2)$, $\gamma>1/\alpha$}
    	\end{subfigure}%
    	\captionsetup{width=1.0\textwidth}
    	\caption{Scaled abandonment probability $(\theta/\mu)\mathbb{E}\left[Y(\infty)^{+}\right]$ for different $(\alpha,\gamma)$}
    	\label{Fig PAbd}
    \end{figure}

    We simulate the approximation $(\theta/\mu)\mathbb{E}[Y(\infty)^{+}]$ of scaled abandonment probability by running EM scheme; see Figure \ref{Fig PAbd}.   We simulate for $40$ aforementioned $\alpha\in(0,1)$ with $\gamma=1/\alpha$ and   $15$ different $\alpha\in(1,2)$ with $\gamma>1/\alpha$. We plot the limiting  abandonment probability $\mathbb{P}_{n}\left(\text{"Abandonment"}\right)$ for $\alpha\in(0,1)$ and the limiting scaled abandonment probabilities $(\log n)\mathbb{P}_{n}\left(\text{"Abandonment"}\right)$ and $n^{1-1/\alpha}\mathbb{P}_{n}\left(\text{"Abandonment"}\right)$ for $\alpha \in [1,2)$. Their performance  confirmed the validity of scaling and the degeneracy of the non-scaled abandonment probabilities.  
  
   The quantity $\frac{\theta}{\mu}\mathbb{E}\left[Y(\infty)^{+}\right]$ is indeed a probability. 
   Indeed, by integrating SDE \eqref{def SDE} from $0$ to $1$ with $Y(0) \sim \pi$ and then taking expectation, one has
  \begin{align*}
  	\mathbb{E} Y(1) &= \mathbb{E} Y(0)+\int_0^1 \mathbb{E} [-\mu+b(Y(s))] \dd s + \mathbb{E} Z(1).
  \end{align*}
  By stationarity, once $Y(0) \sim \pi$, we have $Y(t) \sim \pi$ for all $t\ge0$. Together with $\mathbb{E} Z(1)=\mu$, it follows that
  \begin{align*}
  	0=-\mu+\mu\mathbb{E}[Y(\infty)^{-}]-\theta\mathbb{E}[Y(\infty)^{+}]+\mu.
  \end{align*} 
  Since the state space $\mathcal{S}_{\alpha}=[-1,\infty)$, the above  implies that \begin{align*}
  	\frac{\theta}{\mu}\mathbb{E}[Y(\infty)^{+}]=\mathbb{E}[Y(\infty)^{-}]\in[0,1].
  \end{align*}
 
	\subsection{Example: Google Cloud Batch (GCB)}\label{Subsec Example}
		We use Google Cloud Batch (GCB) as a real-world example of our model. GCB is a fully managed service for scheduling, queueing, and executing batch workloads.
		
		The GCB service accepts jobs; each job consists of a group of independent tasks. The tasks in a job become runnable once the job is submitted. The submission time can be observed.  After submission, a job is assigned a managed instance group (MIG) containing some virtual machines (VMs). Each VM provides some normalized execution slots.  Tasks can only run on slots in their job's MIG, and will wait in the queue if all slots associated with the corresponding job are occupied. If there is no free VM, the job will wait in the queue. The order of queueing jobs is decided by some external scheduler. Before entering the service, a task in the queue can exit the system by cancellation, workflow invalidation (cancellation or failure of prerequisite tasks) or two-day queueing-time limitation. A task under service has three possible outcomes: success, failure, cancellation; and a failure may yield retry.

		\subsubsection{GCB service in queueing viewpoint} 
		We then interpret the example in terms of our model.  We regard each task as a customer. A job contains $K_{i}^{n}$ tasks and corresponds to a batch of size $K_{i}^{n}$. The job submission is regarded as a batch arrival, with observed arrival time.  
		
		A slot on a VM is regarded as a server. Suppose each VM provides $r$ slots, and there are $M_{n}$ VMs in total, then we have $N_{\alpha}^{n}=rM_{n}$ virtual parallel servers. Due to the MIG mechanism, $N_{\alpha}^{n}$ for the GCB service is dynamic and those servers are not fully parallel. 
		
		We regard successfully completed tasks as served customers, and regard all pre-service removals as abandonment. The corresponding rates in our model are $\mu_{n}$ and $\theta_{n}$, respectively. We then try to fit the model to the data, after omitting some details.
		
	\subsubsection{Real data and parameter estimation}
	  We will use Google’s public dataset \textrm{ClusterData2011} v2.1 trace \cite{WR21}, which  covers 29 days in one cell of roughly 12,500 machines. It contains job and task submissions, scheduling events, terminal events, resource requests, and machine capacity. The calculation uses official task-event and job-event shards 00100 through 00117. Estimation uses the interior 00101--00116: 2011-05-07 15:35:33.896 through 2011-05-08 13:51:49.952 EDT. 
  	
  	  The duration of the estimation window $T_{h}\approx  22.27$ hours. There are  $M=6563$ observed jobs (batches),  $\sum_{i=1}^{M}K_{i}^{n}=384994$ distinct tasks (customers). So one has
  	\begin{align*}
  		\widehat{n}=\frac{M}{T_{h}}\approx 294.69,\quad\widehat{\mathbb{E}[K_{i}^{n}]}=\frac{1}{M}\sum_{i}^{M}K_{i}^{n}\approx 58.66,\quad\widehat{\Lambda}_{\widehat{n}}=\widehat{n}\widehat{\mathbb{E}[K_{i}^{n}]}\approx 17286.69.
  	\end{align*} 
  	
  	\underline{\emph{Estimate $\alpha$}.} For collected batch sizes $K_{1}^{n},\cdots,K_{M}^{n}$, choose a lower threshold $k_{\mathrm{min}}$ and upper bound $g$. Given $K_{i}^{n}\ge k_{\mathrm{min}}$, consider the truncated discrete power law \begin{align*}
  		p_{k_{\mathrm{min}}}(k)\coloneqq\mathbb{P}\left(K_{i}^{n}=k\vert K_{i}^{n}\ge k_{\mathrm{min}}\right)\propto k^{-(1+\alpha)}, \quad k_{\mathrm{min}}\le k\le g
  	\end{align*}
  	with normalization constant $H(\alpha;k_{\mathrm{min}},g)=\sum_{r=k_{\mathrm{min}}}^{g}r^{-(1+\alpha)}$. Consider the log-likelihood \begin{align*}
  		\ell(\alpha)=-m_{u}\log H(\alpha;k_{\mathrm{min}},g)-(1+\alpha)\sum_{i:K_{i}^{n}\ge k_{\mathrm{min}}}\log K_{i}^{n},
  	\end{align*}
  	where $m_{u}\coloneqq\sharp\{1\le i\le M:K_{i}^{n}\ge k_{\mathrm{min}}\}$. We use the maximum likelihood estimator  $\widehat{\alpha}=\mathrm{argmax}_{\alpha>0}\ell(\alpha)$. The results are in Table \ref{Tab alpha }, where Kolmogorov--Smirnov distance \cite{Fra51} is between the observed truncated batch-sizes and the distribution $p_{k_{\mathrm{min}}}$. 
  	
  		\begin{table}[htbp]
  		\centering
  		\caption{Estimation of $\alpha$}
  		\label{Tab alpha }
  		\small
  		\begin{tabular}{@{}ccccc@{}}
  			\toprule
  			\(k_{\min}\) & \(m_{u}\) & \(\widehat\alpha\) & standard error& Kolmogorov--Smirorv distance \\
  			\midrule
  			$5$   & $2336$ & $0.394513$ &$0.011365$& $0.208843$ \\
  			$10$  & $2134$ & $0.597074$ &$0.015184$& $0.105389$ \\
  			$20$  & $1322$ & $0.543770$ &$0.019455$& $0.168016$ \\
  			$50$  & $1001$ & $0.874848$ &$0.031037$& $0.316461$ \\
  			$100$& $523$   & $0.638894$ &$0.039563$& $0.186347$ \\
  			$200$ & $341$   & $0.757771$ &$0.057776$& $0.230403$ \\
  			\bottomrule
  		\end{tabular}
  	\end{table}
  	The estimate with $k_{\min}=10$ admits the minimal KS distance. Once $k_{\mathrm{min}}=10$ is selected, $\widehat{\alpha}=0.597074$, with   standard error  $0.015184$. All estimates support the regime $\alpha\in(0,1)$ for this dataset.
  	
  	\underline{\emph{Estimate $\mu_{n}$ and $\theta_{n}$}.} We use \begin{align*}
  		\widehat{\mu}\coloneqq\frac{S}{T_{R}}\approx\frac{325849}{242561.78}\approx1.3434, \quad\widehat{\theta}\coloneqq\frac{A}{T_{W}}\approx\frac{11}{43907.81}\approx0.00025,
  	\end{align*}
  	where $S$ stands for the number of successful tasks, $T_{R}$ is the total running time, $A$ is the number of pre-service removed tasks, $T_{W}$ is the total waiting time. The traffic intensity $\widehat{\rho}_{n}$ cannot be directly estimated, since it depends on $N_{\alpha}^{n}$, which is dynamic.

   \underline{\emph{Limiting SDE}.} From above discussions, let $\widehat{\alpha}=0.60$, $\widehat{n}=295$, $\widehat{\mu}=1.34$, $\widehat{\Lambda}_{\widehat{n}}=17286.69$, then we know $N_{\widehat{\alpha}}^{\widehat{n}}=\lfloor \widehat{n}^{1/\widehat{\alpha}}\rfloor=13073$ from \eqref{def f_alpha(n)} and $\widehat{\rho_{n}}=\frac{\widehat{\Lambda}_{\widehat{n}}}{ \widehat{\mu}_{n} N_{\widehat{\alpha}}^{\widehat{n}}}=0.98$ from \eqref{def rho_n} which is close to $1$. By Theorem \ref{Thm FCLT}, we can use the following SDE to approximate this GCB model
  	\begin{align*}
  		\dd Y(t)=[-1.34+1.34 Y(t)^{-}-0.00025 Y(t)^{+}]\dd t+\dd Z(t).
  	\end{align*} 
  	
  	\underline{\emph{Performance measure approximations}.}
  	We then use this SDE to simulate the performance measure approximations. We simulate $Y(\infty)$ by running EM scheme \eqref{def EM}, with $\varepsilon=10^{-3}$,$ \eta=10^{-4}$,  $10^{6}$ iterations for each path, and run totally $50000$ paths for following tasks:
  	\begin{itemize}
  		\item Expectation $\mathbb{E}[Y(\infty)^{+}]$ and  variance $\mathrm{Var}[Y(\infty)^{+}]$ of the queue size
  		\item Delay probability
  		\item Abandonment probability, approximated by $\mathbb{P}(\text{"Abandonment"})\approx(\theta/\mu)\mathbb{E}[Y(\infty)^{+}]$
  		\item Expected waiting time, approximated by $\mathbb{E}[\mathcal{W}]\approx \mu^{-1}\mathbb{E}[Y(\infty)^{+}]$ 
  	\end{itemize}
  	 The results are presented in Table \ref{Tab  PerfMeasApprox}. We see that the abandonment probability is very small, which matches the real data.

  	\begin{table}[htbp]
  	\centering
  	\caption{Performance measure approximation for GCB model}
  	\label{Tab  PerfMeasApprox}
  	\small
  	\begin{tabular}{@{}ccccc@{}}
  		\toprule
  		$\mathbb{E}[Y(\infty)^{+}]$ & $\mathrm{Var}[Y(\infty)^{+}]$ & $\mathbb{P}(Y(\infty)>0)$ & $\mathbb{P}(\text{"Abandonment"})$& $\mathbb{E}[\mathcal{W}]$ \\
  		\midrule
  		$4.4401$   & $14.3912$ & $0.9261$ &$8.2837\times 10^{-4}$& $3.3135$ \\ 
  		\bottomrule
  	\end{tabular}
  \end{table}

	\section{Convergence of the Scaled Processes}\label{Sec Proof SPLim}
	In this section, we prove Theorems \ref{Thm Flulim} and \ref{Thm FCLT} by a continuous mapping argument. To this end, we first establish the convergence of the scaled arrival processes:  the convergence of $n^{-1/\alpha}\widetilde{A}_{n}$ for  $\alpha\in[1,2)$,  and $n^{-1/\alpha}A_{n}$ for $\alpha\in(0,1)$; see Proposition \ref{Prop SPLimit A}. The convergence of $n^{-1/\alpha}\widetilde{D}_{n}$ for $\alpha\in(0,2)$ is straightforward; see Lemma \ref{Lem SPLimit D}. Recall that $A_{n},\widetilde{A}_{n},\widetilde{D}_{n}$ are defined in \eqref{def A_n} and \eqref{def tilde A tilde D}, respectively. We will then prove the continuity of the integral mapping in Lemma \ref{Lem Continuity}, and complete the proofs of Theorems \ref{Thm Flulim} and \ref{Thm FCLT}. 
	
	\subsection{Convergence of the scaled heavy-tailed arrival processes} \label{Sec Proof SPLim-1}
    \begin{proposition}\label{Prop SPLimit A}
    	 Let $A_{n}$ and $\widetilde{A}_{n}$ be defined as in \eqref{def A_n} and \eqref{def tilde A tilde D}, respectively. As $n\to \infty$, 
    	\begin{itemize}[leftmargin=*]
    		\item for $\alpha\in(0,1)$,
    		\begin{align*}
    			n^{-1/\alpha}A_{n}\Rightarrow Z,  \quad \text{in } \quad (D[0,T],J_{1}), 
    		\end{align*} 
    		where $Z$ admits generator \eqref{def generator Z (0,1)}.
    		\item for $\alpha\in[1,2)$,  \begin{align*}
    			n^{-1/\alpha}\widetilde{A}_{n}\Rightarrow Z\quad \text{in } \quad(D[0,T],J_{1}), 
    		\end{align*}
    		where $Z$ has generators \eqref{def generator Z alp=1}  for $\alpha=1$, \eqref{def generator Z alp in(1,2) gamma=1/alp} for  $\alpha\in(1,2)$ with $\gamma=1/\alpha$, and \eqref{def generator Z alp(1,2) gamma>1/alp} for $\alpha\in(1,2)$ with $\gamma>1/\alpha$, respectively.
    	\end{itemize}	
    \end{proposition}
	\begin{remark}The $J_1$ topology is sufficient because each macroscopic jump of the limiting stable L\'{e}vy process is generated by a single large jump in the pre-limit process. Consequently, the jumps of the pre-limit processes can be matched with those of the limiting process, which is precisely the type of jump alignment required by the $J_1$ topology; cf. Whitt's    FCLT  \cite[Theorem 7.4.2]{Whi02} for renewal-reward processes with heavy-tailed rewards.
	\end{remark}
	To prove the convergence in the Skorohod space $D[0,T]$, we need to verify convergence of finite-dimensional distributions and tightness. The former will be obtained by computing characteristic functions (ch.f.), while the latter one follows from Aldous' criterion \cite[Theorem \uppercase\expandafter{\romannumeral 6}.4.5]{JS03}.
	
	The Aldous' criterion states that, a sequence of stochastic processes $Y_{n}$ is tight in the  space $(D[0,T],J_{1})$ if one can verify the following two conditions:
	\begin{itemize}[leftmargin=*]
		 \item  For all  $\varepsilon_{1}>0$, there exist $n_{0}\in\mathbb{Z}_{+}$, $K>0$, such that
		\begin{align}\label{Condition Aldous 1}
			\tag{A1}n\ge n_{0}\Rightarrow \mathbb{P}\left(\sup_{t\in[0,T]}\left\vert Y_{n}(t)\right\vert>K\right)\le \varepsilon_{1};
		\end{align}
		\item  For all $\varepsilon_{1}>0$,
		\begin{align}\label{Condition Aldous 2}
			\tag{A2}\lim_{\delta\downarrow0}\varlimsup_{n\to\infty}\sup_{\substack{\tau_{1},\tau_{2}\in\mathcal{T}_{T}^{n},\\\tau_{1}\le \tau_{2}\le \tau_{1}+\delta}}\mathbb{P}\left(\left\vert Y_{n}(\tau_{1})-Y_{n}(\tau_{2})\right\vert\ge \varepsilon_{1}\right)=0,
		\end{align}
		where $\mathcal{T}_{T}^{n}$ denotes the collection of stopping times that are bounded by $T$. 
	\end{itemize} 
 
	We introduce the following notation before proving Proposition \ref{Prop SPLimit A}. Denote by \begin{align}\label{def u_n^alpha gamma}
		u_{n}^{\alpha}(\gamma)\coloneqq n^{-1/\alpha}\lfloor n^{\gamma}\rfloor,
	\end{align} then  $u_{n}^{\alpha}(1/\alpha)\le 1$, further,
	\begin{align}\label{bound 1-(u_n 1/alpha)^t}
		0\le 1-[u_{n}^{\alpha}(1/\alpha)]^{\iota}\le n^{-1/\alpha}(n^{1/\alpha}-\lfloor n^{1/\alpha}\rfloor)\le n^{-1/\alpha},\quad \forall  \iota\in(0,1] .
	\end{align}  
	
	\begin{proof}[Proof of Proposition \ref{Prop SPLimit A}] 
		\emph{Convergence of $n^{-1/\alpha}A_{n}$ for  $\alpha\in(0,1)$:}  
		
	\underline{Finite dimensional distribution convergence}: Consider fixed $t>0$ first. By independence of $\mathcal{N}_{\ell}$'s, $\ell\in\mathbb{S}_{\alpha,n}$, for any $u\in\mathbb{R}$, the ch.f. $\varphi_{n,t}^{(1)}$ of $n^{-1/\alpha}A_{n}(t)$ reads as\begin{align*}
			\varphi_{n,t}^{(1)}(u)=&\mathbb{E}\exp\left(iun^{-1/\alpha}A_{n}(t)\right)=\prod_{\ell\in\mathbb{S}_{\alpha,n}^{+}}\mathbb{E}\exp\left(iun^{-1/\alpha}\ell \mathcal{N}_{\ell}(n\lambda_{n,\ell}t)\right)\\
			=&\prod_{\ell\in\mathbb{S}_{\alpha,n}^{+}}\exp\left(n\lambda_{n,\ell}t[e^{iun^{-1/\alpha}\ell}-1]\right)= \exp(\eta^{(1)}_{n,t}(u)),
		\end{align*}
		where $\eta^{(1)}_{n,t}(u)\coloneqq t\sum_{\ell\in\mathbb{S}_{\alpha,n}^{+}}n\lambda_{n,\ell}[e^{iun^{-1/\alpha}\ell}-1]$. 
		Recall \eqref{def u_n^alpha gamma}. We denote  
		\begin{align*}
			f_{u}^{(1)}(z)\coloneqq&[e^{iuz}-1]z^{-1-\alpha},\\
			f_{u,n}^{(1)}(z)\coloneqq&\mathbf{1}_{  (0,u_{n}^{\alpha}(1/\alpha)] } (z) \sum_{\ell\in\mathbb{S}_{\alpha,n}^{+}}f_{u}^{(1)}(n^{-1/\alpha}\ell)\mathbf{1}_{ ((\ell-1)n^{-1/\alpha},\ell n^{-1/\alpha}]  }(z).
		\end{align*}
		Then, we have  \begin{align*}
			\eta^{(1)}_{n,t}(u)=C_{n,\alpha}t\int_{0}^{1}f_{u,n}^{(1)}(z)\dd z.
		\end{align*}
		It is easy to see that $f_{u,n}^{(1)}(z)\to f_{u}^{(1)}(z)$ pointwise on $(0,1]$; note that $\vert f_{u}^{(1)}(z)\vert \le \vert e^{iuz}-1\vert z^{-1-\alpha}\le \vert u \vert z^{-\alpha}$; for $z\in((\ell-1)n^{-1/\alpha},\ell n^{-1/\alpha}]$, $(n^{-1/\alpha}\ell)^{-\alpha}\le z^{-\alpha}$ gives $\vert f_{u,n}^{(1)}(z)\vert\le \vert u\vert z^{-\alpha}\in L^{1}(0,1]$. Since $C_{n,\alpha}\to C_{\infty,\alpha}$,  the dominated convergence theorem  gives \begin{align*}
			\lim_{n\to\infty}\eta^{(1)}_{n,t}(u)=C_{\infty,\alpha}t\int_{0}^{1}f_{u}^{(1)}(z)\dd z=\eta_{Z(t)}(u),
		\end{align*}
		i.e.,  $\lim_{n\to\infty}\varphi_{n,t}^{(1)}(u)=\varphi_{Z(t)}(u)$, where $\eta_{Z(t)}(u)$ and $\varphi_{Z(t)}(u)$ denote the L\'{e}vy symbol and ch.f. of $Z(t)$, respectively.
		
		We then pass to the convergence of finite-dimensional distribution. Let $0=t_{0}\le t_{1}<t_{2}<\cdots<t_{m}\le T$, let $u_{1},\cdots,u_{m}\in\mathbb{R}$. By construction,  $A_{n}(t_{k})-A_{n}(t_{k-1})\stackrel{d}{=}A_{n}(t_{k}-t_{k-1})$, $1\le k\le m$, hence the identity \begin{align*}
			\sum_{j=1}^{m}u_{j}A_{n}(t_{j})=\sum_{k=1}^{m}\left(\sum_{j=k}^{m}u_{j}\right)[A_{n}(t_{k})-A_{n}(t_{k-1})]\,.
		\end{align*}
		This gives that \begin{align*}
			\varphi_{n^{-1/\alpha}	\sum_{j=1}^{m}u_{j}A_{n}(t_{j})}(s)=&\prod_{k=1}^{m}\mathbb{E}\exp\left(isn^{-1/\alpha}\left(\sum_{j=k}^{m}u_{j}\right)A_{n}(t_{k}-t_{k-1})\right)\\ =&\prod_{k=1}^{m}\exp\left(\eta_{n,(t_{k}-t_{k-1})}^{(1)}\left(s\sum_{j=k}^{m}u_{j}\right)\right)\\
			\to&\prod_{k=1}^{m}\exp\left(\eta_{Z(t_{k}-t_{k-1})}\left(s\sum_{j=k}^{m}u_{j}\right)\right)=\varphi_{	\sum_{j=1}^{m}u_{j}Z(t_{j})}(s)
		\end{align*}
		as $n\to\infty$. The finite-dimensional distribution convergence follows.
		
		\underline{Tightness:} We check conditions  \eqref{Condition Aldous 1} and \eqref{Condition Aldous 2}. Since $n^{-1/\alpha}A_{n}(t)$ is non-decreasing in $t$, one has \begin{align*}
			\mathbb{P}\left(\sup_{t\le T}\vert n^{-1/\alpha}A_{n}(t)\vert>K\right)=\mathbb{P}\left(   n^{-1/\alpha}A_{n}(T) >K\right).
		\end{align*}
		The finite-dimensional distribution convergence implies $n^{-1/\alpha}A_{n}(T)\Rightarrow Z(T)$, so \eqref{Condition Aldous 1} follows immediately from tightness. For condition \eqref{Condition Aldous 2}, by construction,
		\begin{align*}
			\mathbb{P}\left(n^{-1/\alpha}\left\vert A_{n}(\tau_{2})-A_{n}(\tau_{1})\right\vert\ge\varepsilon_{1}\right) & \, \le \, \mathbb{P}\left( n^{-1/\alpha}[A_{n}(\tau_{1}+\delta)-A_{n}(\tau_{1})]\ge\varepsilon_{1}\right)\\
			& \,=\, \mathbb{P}\left(  n^{-1/\alpha}A_{n}(\delta)\ge \varepsilon_{1}\right) .
		\end{align*}
		Since $\alpha\in(0,1)$, one has \begin{align*}
			\mathbb{E}[n^{-1/\alpha}A_{n}(\delta)]=\sum_{\ell\in\mathbb{S}_{\alpha,n}^{+}}n^{-1/\alpha}\ell \mathbb{E}\mathcal{N}_{\ell}(n\lambda_{n,\ell}\delta)=\delta C_{n,\alpha}n^{1-1/\alpha}\sum_{\ell\in\mathbb{S}_{\alpha,n}^{+}}\ell^{-\alpha}\le C\delta,
		\end{align*}
		letting $\delta\to 0$, \eqref{Condition Aldous 2} follows from Markov's inequality. Tightness follows.
		
		\emph{Convergence of $n^{-1/\alpha}\widetilde{A}_{n}$ for $\alpha \in [1,2)$:} 
		
		\underline{Finite-dimensional distribution convergence:}  We follow the same argument as before. For any $u\in\mathbb{R}$, the ch.f. $\varphi_{n,t}^{(2)}(u)$ of  $n^{-1/\alpha}\widetilde{A}_{n}$ reads as\begin{align*}
			\varphi_{n,t}^{(2)}(u)=\exp\left(t\sum_{\ell\in\mathbb{S}_{\alpha,n}^{+}}n\lambda_{n,\ell}[e^{i u n^{-1/\alpha}\ell}-1-iun^{-1/\alpha}\ell]\right)=\exp\left(\eta_{n,t}^{(2)}(u)\right) ,
		\end{align*}
		where $\eta_{n,t}^{(2)}(u)\coloneqq  t\sum_{\ell\in\mathbb{S}_{\alpha,n}^{+}}n\lambda_{n,\ell}[e^{i u n^{-1/\alpha}\ell}-1-iun^{-1/\alpha}\ell]$.  Recall \eqref{def u_n^alpha gamma}, we denote   \begin{align*}
			f_{u}^{(2)}(z)\coloneqq&[e^{iuz}-1-iuz]z^{-1-\alpha},\\
			f_{u,n}^{(2)}(z)\coloneqq& 
			\mathbf{1}_{ \{ z\in (0,u_{n}^{\alpha}(\gamma)] \} }\sum_{\ell\in\mathbb{S}_{\alpha,n}^{+}}f_{u}^{(2)}(n^{-1/\alpha}\ell)\mathbf{1}_{ 
				\{z\in (n^{-1/\alpha}(\ell-1),n^{-1/\alpha}\ell] \}}.
		\end{align*}
		Then one can check that $f_{u,n}^{(2)}(z)\to f_{u}^{(2)}(z)$ pointwise, both are bounded by   $L^{1}(0,1]$ functions for $\alpha\in[1,2),\gamma=1/\alpha$ and by some $L^{1}(0,\infty)$ functions for $\alpha\in(1,2),\gamma>1/\alpha$, so the dominated convergence theorem gives that
		\begin{align*}
			\lim_{n\to\infty}\eta_{n,t}^{(2)}(u)=  tC_{\infty,\alpha}\cdot
			\left\{\begin{array}{ll}
				\int_{0}^{1}f_{u}^{(2)}(z)\dd z,& \alpha\in[1,2),\gamma=1/\alpha, \\
				\int_{0}^{\infty}f_{u}^{(2)}(z)\dd z, &\alpha\in(1,2),\gamma>1/\alpha,
			\end{array}\right.
		\end{align*}
		where the limits above are exactly the L\'{e}vy symbols $\eta_{Z(t)}$ of $Z(t)$ for $\alpha\in[1,2)$, i.e.,  \begin{align*}
			\lim_{n\to\infty}\eta_{n,t}^{(2)}(u)=  
				\eta_{Z(t)}(u).
		\end{align*}
		
		We then pass to the convergence of finite-dimensional distribution. Consider again $0=t_{0}\le t_{1}<t_{2}<\cdots<t_{m}\le T$, let $u_{1},\cdots,u_{m}\in\mathbb{R}$, since $\widetilde{A}_{n}(t_{k})-\widetilde{A}_{n}(t_{k-1})\stackrel{d}{=}\widetilde{A}_{n}(t_{k}-t_{k-1})$, $1\le k\le m$, the convergence result above gives that \begin{align*}
			\lim_{n\to\infty}\varphi_{n^{-1/\alpha}\sum_{j=1}^{m}u_{j}\widetilde{A}_{n}(t_{j})}(s)= 
				\varphi_{\sum_{j=1}^{m}u_{j}Z(t_{j})}(s),
		\end{align*}
		and the convergence of finite-dimensional distribution follows.
		
		\underline{Tightness:} We check Aldous' criterion again.  Splitting indices  by $\mathbb{S}_{\alpha,n}^{+}=\mathbb{S}_{\alpha,n}^{+}\cap([0,rn^{1/\alpha}]\cup(rn^{1/\alpha},\infty))$ for fixed $r\in(0,1)$, we write  \begin{align*}
			n^{-1/\alpha}\widetilde{A}_{n}(t)\eqqcolon\widetilde{A}_{n}^{<}(t)+\widetilde{A}_{n}^{>}(t).
		\end{align*}
		On the index set $\mathbb{S}_{\alpha,n}^{+}\cap[0,rn^{1/\alpha}]$, by Chebyshev's inequality and Doob's $L^{2}$ inequality  \cite[Theorem \uppercase\expandafter{\romannumeral 2}.(1.7)]{RY99}, one has \begin{align*}
			\mathbb{P}\left(\sup_{t\le T}\left\vert \widetilde{A}_{n}^{<}(t)\right\vert>\frac{K}{2}\right)\le 4K^{-2}\mathbb{E}\left[\sup_{t\le T}\left\vert \widetilde{A}_{n}^{<}(t)\right\vert\right]^{2}\le 16K^{-2}\mathbb{E}\left\vert \widetilde{A}_{n}^{<}(T)\right\vert^{2},
		\end{align*}
		while the optional stopping theorem \cite[Proposition \uppercase\expandafter{\romannumeral 4}. (1.4)]{RY99} gives that \begin{align*}
			\mathbb{E}\left\vert \widetilde{A}_{n}^{<}(T)\right\vert^{2}&= T\sum_{\ell\in\mathbb{S}_{\alpha,n}^{+}\cap[0,rn^{1/\alpha}]}(n^{-1/\alpha}\ell)^{2}n\lambda_{n,\ell} \leq C_{\infty,\alpha}T\int_{0}^{r}z^{1-\alpha}\dd z\le C T r^{2-\alpha}.
		\end{align*}
		On the index set $\mathbb{S}_{\alpha,n}^{+}\cap(rn^{1/\alpha},\infty)$,  noting that
		\begin{align*}
			\widetilde{A}_{n}^{>}(t)= \sum_{\ell\in\mathbb{S}_{\alpha,n}^{+}\cap(rn^{1/\alpha},\infty)} n^{-1/\alpha}\ell \mathcal{N}_{\ell}(n\lambda_{n,\ell}t)-tn^{1-1/\alpha}\sum_{\ell\in\mathbb{S}_{\alpha,n}^{+}\cap(rn^{1/\alpha},\infty)} \ell \lambda_{n,\ell},
		\end{align*}
		write $H_{\alpha}(r)=\left\{\begin{array}{ll}
			\vert\log r\vert,&\alpha=1,\\
			r^{1-\alpha},&\alpha\in(1,2),
		\end{array}\right.$ 
		, one has\begin{align}\label{bound compensated term}
			\left\vert  n^{1-1/\alpha}\sum_{\ell\in\mathbb{S}_{\alpha,n}^{+}\cap(rn^{1/\alpha},\infty)} \ell \lambda_{n,\ell}\right\vert \le  C_{\infty,\alpha}H_{\alpha}(r). 
		\end{align}
		Since another sum is non-decreasing, one has \begin{align*}
			\sup_{t\le T}\left\vert \widetilde{A}_{n}^{>}(t)\right\vert\le C_{\infty,\alpha}TH_{\alpha}(r )+\sum_{\ell\in\mathbb{S}_{\alpha,n}^{+}\cap(rn^{1/\alpha},\infty)} n^{-1/\alpha}\ell \mathcal{N}_{\ell}(n\lambda_{n,\ell}T).
		\end{align*}
		To union the bounds, note by \eqref{bound compensated term} that \begin{align*}
			\mathbb{E}\sum_{\ell\in\mathbb{S}_{\alpha,n}^{+}\cap(rn^{1/\alpha},\infty)} n^{-1/\alpha}\ell \mathcal{N}_{\ell}(n\lambda_{n,\ell}T)\le C_{\infty,\alpha}TH_{\alpha}(r),
		\end{align*}
		taking $K>4C_{\infty,\alpha}H_{\alpha}(r)T $, by Markov's inequality, \begin{align*}
			&\mathbb{P}\left(\sup_{t\le T}\left\vert \widetilde{A}_{n}^{>}(t)\right\vert>\frac{K}{2}\right)\\
			\le&\mathbb{P}\left(\sum_{\ell\in\mathbb{S}_{\alpha,n}^{+}\cap(rn^{1/\alpha},\infty)} n^{-1/\alpha}\ell \mathcal{N}_{\ell}(n\lambda_{n,\ell}T)\ge \frac{K}{2}-C_{\infty,\alpha}TH_{\alpha}(r)\right)\\
			\le&4K^{-1}C_{\infty,\alpha}TH_{\alpha}(r).
		\end{align*}
		We arrive at  \begin{align*}
			\mathbb{P}\left(\sup_{t\le T}\left\vert\widetilde{A}_{n}(t)\right\vert>K\right)\le&\mathbb{P}\left(\sup_{t\le T}\left\vert \widetilde{A}_{n}^{<}(t)\right\vert>\frac{K}{2}\right)+\mathbb{P}\left(\sup_{t\le T}\left\vert \widetilde{A}_{n}^{>}(t)\right\vert\ge\frac{K}{2}\right)\\
			\le&CK^{-2}Tr^{2-\alpha}+4K^{-1}C_{\infty,\alpha}TH_{\alpha}(r)
		\end{align*}
		for given $\varepsilon_{1}>0$, and choosing $K$ sufficiently large gives \eqref{Condition Aldous 1}.
		
		To verify \eqref{Condition Aldous 2}, fix $T$, let $\tau_{1},\tau_{2}\in\mathcal{T}_{T}^{n}$ with $\tau_{1}\le \tau_{2}\le\tau_{1}+\delta$, we turn to prove \begin{align*}
			&\mathbb{P}\left(\left\vert\widetilde{A}_{n} (\tau_{2})-\widetilde{A}_{n} (\tau_{1})\right\vert\ge\varepsilon_{1}\right)\\
			\le&\mathbb{P}\left(\left\vert\widetilde{A}_{n}^{<} (\tau_{2})-\widetilde{A}_{n}^{<} (\tau_{1})\right\vert\ge\frac{\varepsilon_{1}}{2}\right)+\mathbb{P}\left(\left\vert\widetilde{A}_{n}^{>} (\tau_{2})-\widetilde{A}_{n}^{>} (\tau_{1})\right\vert\ge\frac{\varepsilon_{1}}{2}\right).
		\end{align*}
		On the index set $\mathbb{S}_{\alpha,n}^{+}\cap[0,rn^{1/\alpha}]$, by optional stopping theorem, \begin{align*}
			\mathbb{E}\left\vert\widetilde{A}_{n}^{<} (\tau_{2})-\widetilde{A}_{n}^{<} (\tau_{1})\right\vert^{2}=\mathbb{E}\left[\left\langle\widetilde{A}_{n}^{<}\right\rangle_{\tau_{2}}-\left\langle\widetilde{A}_{n}^{<}\right\rangle_{\tau_{1}}\right]\le  C\delta r^{2-\alpha},
		\end{align*}
		so by Chebyshev's inequality, \begin{align*}
			\mathbb{P}\left(\left\vert\widetilde{A}_{n}^{<} (\tau_{2})-\widetilde{A}_{n}^{<} (\tau_{1})\right\vert\ge\frac{\varepsilon_{1}}{2}\right)\le C\delta r^{2-\alpha}\varepsilon_{1}^{-2}. 
		\end{align*}
		On the index set $\mathbb{S}_{\alpha,n}^{+}\cap(rn^{1/\alpha},\infty)$, denote \begin{align*}
			J_{n,r}\coloneqq \sum_{\ell\in\mathbb{S}_{\alpha,n}^{+}\cap(rn^{1/\alpha},\infty)}[\mathcal{N}_{\ell}(n\lambda_{n,\ell}\tau_{2})-\mathcal{N}_{\ell}(n\lambda_{n,\ell}\tau_{1})],
		\end{align*}
		then   \begin{align*}
			\mathbb{E}J_{n,r}\le  \delta \sum_{\ell\in\mathbb{S}_{\alpha,n}^{+}\cap(rn^{1/\alpha},\infty)}n\lambda_{n,\ell}\le C\delta r^{-\alpha}.
		\end{align*}
		Note that on $\{J_{n,r}=0\}$, \begin{align*}
			\left\vert\widetilde{A}_{n}^{>} (\tau_{2})-\widetilde{A}_{n}^{>} (\tau_{1})\right\vert=\left\vert n^{1-1/\alpha}(\tau_{2}-\tau_{1})\sum_{\ell\in\mathbb{S}_{\alpha,n}^{+}\cap(rn^{1/\alpha},\infty)}\ell\lambda_{n,\ell}\right\vert\le C\delta H_{\alpha}(r),
		\end{align*}
		choose $\delta$ small enough such that the bound above is controlled by $\varepsilon_{1}/2$, then \begin{align*}
			\mathbb{P}\left(\left\vert\widetilde{A}_{n}^{>} (\tau_{2})-\widetilde{A}_{n}^{>} (\tau_{1})\right\vert\ge\frac{\varepsilon_{1}}{2}\right)\le\mathbb{P}(J_{n,r}\ge 1)\le C\delta r^{-\alpha}.
		\end{align*}
		Combining the bounds above, one has \begin{align*}
			\mathbb{P}\left(\left\vert\widetilde{A}_{n} (\tau_{2})-\widetilde{A}_{n} (\tau_{1})\right\vert\ge\varepsilon_{1}\right)\le  C \delta r^{2-\alpha}\varepsilon_{1}^{-2}+C\delta r^{-\alpha}.
		\end{align*}
		Letting $\delta\to 0$, \eqref{Condition Aldous 2} follows. 
	\end{proof}

\subsection{Convergence of the scaled service and reneging processes} 
		\begin{lemma}\label{Lem SPLimit D}
		Let Assumption \ref{Asp Conv} hold. For $\alpha\in(0,2)$, as $n\to \infty$, 
		\begin{align*}
			\sup_{t\in[0,T]}\vert n^{-1/\alpha}\widetilde{D}_{n}(t)\vert\to 0\quad \text{ in probability}.
		\end{align*}
	\end{lemma}
	
	\begin{proof}
	By Chebyshev's  and Doob's $L^{2}$ inequalities, one has \begin{align*}
			\mathbb{P}\left(\sup_{t\le T}\left\vert n^{-1/\alpha}\widetilde{D}_{n}(t)\right\vert\ge\varepsilon_{1}\right)\le \varepsilon_{1}^{-2}\mathbb{E}\left[\sup_{t\le T}\left\vert n^{-1/\alpha}\widetilde{D}_{n}(t)\right\vert^{2}\right]\le 4\varepsilon_{1}^{-2}\mathbb{E} \left\vert n^{-1/\alpha}\widetilde{D}_{n}(T)\right\vert^{2}.
		\end{align*}
		The optional stopping gives \begin{align*}
			\mathbb{E} \left\vert n^{-1/\alpha}\widetilde{D}_{n}(T)\right\vert^{2}=\mathbb{E}\langle  n^{-1/\alpha}\widetilde{D}_{n}\rangle_{T}=n^{-2/\alpha}\mathbb{E}\int_{0}^{T}\beta_{n}(X_{n}(s))\dd s.
		\end{align*}
		Since $\vert \beta_{n}(x)\vert \le C(1+\vert x\vert)$ for some $C$ independent of $n$, $X_{n}=n^{1/\alpha}\widehat{X}_{n}+N_{\alpha}^{n}$, $n^{-2/\alpha}N_{\alpha}^{n}\to 0$,  by moment estimate in Lemma \ref{Lem Ergod hat X_n}, one has
		 \begin{align*}
			\mathbb{E} \left\vert n^{-1/\alpha}\widetilde{D}_{n}(T)\right\vert^{2}\le CT\left[n^{-2/\alpha}\left(1+N_{\alpha}^{n}\right)+n^{-1/\alpha}\sup_{n\ge2}\sup_{s\ge0}\mathbb{E}\vert\widehat{X}_{n}(s)\vert\right]\to 0.
		\end{align*} 
		The convergence in probability follows. 
	\end{proof}
	
	\subsection{Continuity of the integral mappings}\label{Subsec Continuity}

		The following lemma justifies the continuity of the integral mappings arising from the queueing dynamics, which allows us to apply extended continuous mapping theorem \cite[Theorem 1.11.1]{VW23} to establish the convergence of the scaled queueing process and derive the stochastic process limit.
		 It can be viewed as counterpart of \cite[Theorem 4.1]{PTW07}, which cannot be directly used due to the dependence on $n$ of the drift part in the dynamics.
		
		According to the forms of queueing dynamics, we introduce the following unified notation of $\widehat{F}_{n}(x)$:
		\begin{align} \label{def hat F_n} \widehat{F}_{n}(x)\coloneqq \mathbf{1}_{\{\alpha\in[1,2)\}} n^{1-1/\alpha}\sum_{\ell\in\mathbb{S}_{\alpha,n}^{+}}   \frac{C_{n,\alpha}}{\ell^{\alpha}}-n^{-1/\alpha}\beta_{n}(N_{\alpha}^{n}+n^{1/\alpha}x),
		\end{align}
		where $\beta_{n}(x)$ is defined as in \eqref{def beta}. Denote \begin{align}\label{def R_n,alp}
			\mathcal{R}_{n,\alpha}\coloneqq\left\{\begin{array}{ll}
				-n^{-1/\alpha}N_{\alpha}^{n},&\alpha\in(0,1),\\
				n^{-1/\alpha}N_{\alpha}^{n}(\rho_{n}-1),&\alpha\in[1,2).
			\end{array}\right.
		\end{align}
		
		Using traffic intensity notation \eqref{def rho_n}, it is easy to see that \begin{align*}
			\widehat{F}_{n}(x)=\mathcal{R}_{n,\alpha}\mu_{n}+b_{n}(x),
		\end{align*}
		with $b_{n}(x)$ in \eqref{def b_n}. 
		By \eqref{def F alp(0,1)} for $\alpha\in(0,1)$ and by Assumption \ref{Asp HT (1,2)} for $\alpha\in[1,2)$, respectively, one has
		\begin{align}\label{lim R_n,alp to R_alp}
			\lim_{n\to\infty} \mathcal{R}_{n,\alpha}=\mathcal{R}_{\alpha},\quad\alpha\in(0,2),
		\end{align} 
        which specifies   the definition of drift $F(x)$ of SDE \eqref{def SDE}: \begin{align}
            \label{def F(x)}F(x)=\mathcal{R}_{\alpha}\mu+b(x).
        \end{align}

		For $\{(\xi_{n},w_{n})\}_{n\ge 2}\subset \mathbb{R}\times D$, since $\widehat{F}_{n}$ is Lipschitz with a Lipschitz constant independent of $n$, for each $n$,  the equation 
		\begin{align}
			\label{def IntEquPrelim}
			x_{n}(t)=\xi_n+w_n(t)+\int_{0}^{t}\widehat{F}_{n}(x_{n}(s))\dd s,\quad t\ge0
		\end{align}
		admits a unique solution $x_{n}$, and for each $n$ it constitutes a function $\mathcal{X}_{n}:\mathbb{R}\times D\to D$ such that $\mathcal{X}_{n}(\xi_{n},w_{n})=x_{n}$. 
		Since $F$ is Lipschitz, the equation \begin{align}
			\label{def IntEqu}
			x(t)=\xi+w(t)+\int_{0}^{t} F(x(s))\dd s,\quad t\ge0
		\end{align}
		admits a unique solution $x$, and it also constitutes a function $\mathcal{X}:\mathbb{R}\times D\to D$ such that $\mathcal{X}(\xi,w)=x$. 
		
		Similarly, for $\{(\xi_{n},w_{n})\}_{n\ge 2}\subset \mathbb{R}\times D$, note that $b_{n}(x)$ is Lipschitz, under Assumption \ref{Asp Conv}, with the Lipschitz constant independent of $n$, for each $n$ the equation 
		\begin{align}
			\label{def IntEquPrelim F}
			y_{n}(t)=\xi_n+w_n(t)+\int_{0}^{t}b_{n}(y_{n}(s)-1)\dd s,\quad t\ge0
		\end{align}
		admits a unique solution $y_{n}$, and for each $n$ it constitutes a function $\mathcal{Y}_{n}:  \mathbb{R}\times D\to D$ such that $\mathcal{Y}_{n}(\xi_{n},w_{n})=y_{n}$; since $b$ is Lipschitz, the equation \begin{align}
			\label{def IntEqu F}
			y(t)=\xi+w(t)+\int_{0}^{t}b(y(s)-1)\dd s,\quad t\ge0
		\end{align}
		admits a unique solution $y$, and it also constitutes a function $\mathcal{Y}:\mathbb{R}\times D\to D$ such that $\mathcal{Y}(\xi,w)=y$.
		
		The proof of the following lemma is given in Appendix \ref{Sec Proof Lem Cont}. 
		\begin{lemma}\label{Lem Continuity}
			Suppose $\xi_{n}\to\xi$ in $\mathbb{R}$, $w_{n}\to w$ in $(D[0,T],J_{1})$ as $n\to\infty$. Let $x_{n}=\mathcal{X}_{n}(\xi_{n},w_{n})$, $x=\mathcal{X}(\xi,w)$, $y_{n}=\mathcal{Y}_{n}(\xi_{n},w_{n})$, $y=\mathcal{Y}(\xi,w)$, where $\mathcal{X}_{n}$, $\mathcal{X}$, $\mathcal{Y}_{n}$ and $\mathcal{Y}$ are given by \eqref{def IntEquPrelim}, \eqref{def IntEqu}, \eqref{def IntEquPrelim F}, and \eqref{def IntEqu F} respectively. Then, under Assumptions \ref{Asp Conv} and \ref{Asp HT (1,2)},  as $n\to\infty$,  
			\begin{align*}
				x_{n}\to& x,  
				\quad 
				y_{n}\to  y\quad \text{ in }\quad (D[0,T],J_{1}).
			\end{align*}
		\end{lemma}

	\subsection{Proof of Theorem \ref{Thm Flulim}}\label{Subsec ProofFL}
	\begin{proof}[Proof of Theorem \ref{Thm Flulim}]
		Denote $\overline{W}_{n}\coloneqq \{\overline{W}_{n}(t)\}_{t\ge0}$ with \begin{align*}
			\overline{W}_{n}(t) \coloneqq\frac{\widetilde{A}_{n}(t)-\widetilde{D}_{n}(t)}{N_{\alpha}^{n}} ,\quad t\ge0.
		\end{align*}
		Note that $ n^{1/\alpha}/N^{n}_{\alpha}\to 0$ for $\alpha\in[1,2)$, by Proposition \ref{Prop SPLimit A} and Lemma \ref{Lem SPLimit D}, as $n\to\infty$,  \begin{align*}
			\overline{W}_{n}=\frac{n^{1/\alpha}}{ N_{\alpha}^{n} }\cdot\frac{ \widetilde{A}_{n}-\widetilde{D}_{n}}{n^{1/\alpha}}\Rightarrow0 .\end{align*} Since $\mathcal{N}_{\ell}$'s are independent of $\overline{X}_{n}(0)$, $\overline{X}_{n}(0)\Rightarrow\overline{X}(0)$,  one has  $(\overline{X}_{n}(0),\overline{W}_{n})\Rightarrow (\overline{X}(0),0)$ in $\mathbb{R}\times (D[0,T],J_{1})$.  Then by Lemma \ref{Lem Continuity} and the extended continuous mapping theorem \cite[Theorem 1.11.1]{VW23},  \begin{align*}
			\overline{X}_{n} \Rightarrow \overline{X} \quad\text{ in }\quad(D[0,T],J_{1}).
		\end{align*} 
	\end{proof}
	\subsection{Proof of Theorem \ref{Thm FCLT}}\label{Subsec ProofFCLT}
	\begin{proof}[Proof of Theorem \ref{Thm FCLT}]
		Since $\mathcal{N}_{\ell}$'s are independent of $\widehat{X}_{n}(0)$, $Z$ is independent of $Y(0)$, by Proposition \ref{Prop SPLimit A} and Lemma  \ref{Lem SPLimit D}  one has $(\widehat{X}_{n}(0),\widehat{W}_{n})\Rightarrow (Y(0),Z)$ in $\mathbb{R}\times (D[0,T],J_{1})$, where \begin{align*}
			\widehat{W}_{n} \coloneqq\left\{\begin{array}{ll}
				n^{-1/\alpha}[A_{n}-\widetilde{D}_{n}],&\alpha\in(0,1),\\
				n^{-1/\alpha}[\widetilde{A}_{n}-\widetilde{D}_{n}],&\alpha\in[1,2).
			\end{array}\right.
		\end{align*}
		Since the continuity of dynamics \eqref{def hat X_n dyn (0,1)} and \eqref{def hat X_n dyn (1,2)} is  established in  Lemma \ref{Lem Continuity}, the extended continuous mapping theorem \cite[Theorem 1.11.1]{VW23} then gives \begin{align*}
			\widehat{X}_{n} \Rightarrow Y \quad\text{ in }\quad(D[0,T],J_{1}).
		\end{align*}	
	\end{proof}

	\section{Wasserstein--1 Convergence Rate of the Steady-State Distributions}\label{Sec Prof Thmrate}
	In this section, we prove Theorem \ref{Thm Rate} via the framework based on the Duhamel principle. Recall the dual representation \eqref{def W1} of $\mathbf{W}_{1}$--distance. To bound $\mathbf{W}_{1}(\widehat{\nu}_{n},\pi)$, one may find realizations of $\widehat{\nu}_{n}$ and $\pi$ and turn to bound difference of expectations. The Duhamel principle then applies. 
	\subsection{Overview of the approach} 
	Let $\{P^{(1)}_{t}\}_{t\ge0}$, $\{P^{(2)}_{t}\}_{t\ge0}$ be Markov semigroups,  then the Duhamel principle follows from Kolmogorov  equation:\begin{align*} 
			P^{(1)}_{t}f(x)-P^{(2)}_{t}f(x)=&-\int_{0}^{t}\frac{\dd}{\dd s}(P^{(1)}_{t-s}P^{(2)}_{s}f)(x)\dd s\\
			=&\int_{0}^{t}{P}^{(1)}_{t-s}(\mathcal{A}^{(1)}-\mathcal{A}^{(2)})P^{(2)}_{s}f(x)\dd s ,
	\end{align*}
		where $\mathcal{A}^{(1)}$ and $\mathcal{A}^{(2)}$ are infinitesimal generators of $\{P^{(1)}_{t}\}_{t\ge0}$ and $\{P^{(2)}_{t}\}_{t\ge0}$ respectively and $f$ has sufficient regularity; see \cite[Theorem 1.9.2]{Kol11} for example.
	
	Denote the triples
	\begin{center}
		(infinitesimal generator, semigroup operator, stationary distribution)
	\end{center}
	of Markov processes $\widehat{X}_{n},Y$ and $Y_{\epsilon}$ by $(\mathcal{A}_{n},P^{n}_{t},\widehat{\nu}_{n})$,   $(\mathcal{A},Q_{t},\pi)$ and $(\mathcal{A}_{\epsilon},Q^{\epsilon}_{t},\pi_{\epsilon})$, respectively, where $Y_{\epsilon}\coloneqq\{Y_{\epsilon}(t)\}_{t\ge0}$ is the process obtained from mollifying the drift of $Y$(see the definition in \eqref{def SDE mollified}--\eqref{def b_epsilon}) below.  Here $\mathcal{A}_{n} \phi(x)$ is defined for $x\in \widehat{E}_{n}$, and we can consider its natural extensions for $x\in\mathbb{R}$. Let $\{(Q_{t}^{\epsilon})^{\ast}\}_{t\ge0}$ be the dual of $\{Q_{t}^{\epsilon}\}_{t\ge0}$.

	We then apply the Duhamel principle to obtain the $\mathbf{W}_{1}$--distance convergence rate.  Let $\widehat{X}_{n}(0)\sim\widehat{\nu}_{n}$,  then stationarity gives $\widehat{X}_{n}(t)\sim\widehat{\nu}_{n}$, while by ergodicity $\mathrm{Law}(Y(t))\to \pi$ exponentially fast; see Lemmas \ref{Lem Ergod Y Y_epsilon} and \ref{Lem Ergod hat X_n}  for ergodicity. To compare $\widehat{\nu}_{n}$ and $\pi$, by stationary initialization, $\widehat{X}_{n}^{\widehat{\nu}_{n}}(t)\sim\widehat{\nu}_{n}$ for all $t\ge0$, thus   we   bound the $\mathbf{W}_{1}$--distance at fixed time $t\ge0$, i.e., bound $\mathbf{W}_{1}(\mathrm{Law}(\widehat{X}_{n}^{x}(t)),\mathrm{Law}(Y^{x}(t)))$ for each $t$ at first,  and then let $t\to\infty$. 
	
	By the Duhamel principle, one has
	\begin{align*}
		\mathbb{E}h(\widehat{X}_{n}^{x}(t))-\mathbb{E}h(Y^{x}(t)) = \int_{0}^{t} P^{n}_{t-s}(\mathcal{A}_{n}-\mathcal{A})Q_{s}h(x) \dd s,
	\end{align*}
	which motivates comparison of generators $\mathcal{A}_{n}$ and $\mathcal{A}$ of $\widehat{X}_{n}$ and $Y$. The generator comparison (Lemma \ref{Lem CompGen}) requires the second-order gradient estimate of semigroup $\{Q_{t}\}_{t\ge0}$, which (see Lemma \ref{Lem GradEstim} below) forces us to mollify both the drift $F$ of SDE \eqref{def SDE} and the Lipschitz test function $h$ to overcome singularity. 
	
	\subsection{Mollification and gradient estimates}\label{Subsec Mollif}
	Let us introduce the mollification. For each $\epsilon\in (0,1)$, we consider  process $Y_{\epsilon}$ governed by the following mollified SDE:
	\begin{align}\label{def SDE mollified}
		\dd Y_{\epsilon}(t)=F_{\epsilon}(Y_{\epsilon}(t))\dd t+\dd Z(t), \quad Y_{\epsilon}(0)=y
	\end{align}
	with state space $ \mathcal{S}^{\epsilon}_{\alpha}$, where the mollified drift $F_{\epsilon}:\mathcal{S}^{\epsilon}_{\alpha}\to\mathbb{R}$ is defined via replacing $x^{+},x^{-}$ in \eqref{def F(x)} by $\kappa_{\epsilon}(x)$ and $\kappa_{\epsilon}(-x)$, respectively. That is,  \begin{align}
		\label{def F_epsilon}
		F_{\epsilon}(x)=\mathcal{R}_{\alpha}\mu+b_{\epsilon}(x),
	\end{align} 
	where  
    \begin{align}\label{def b_epsilon}
		b_{\epsilon}(x)\coloneqq \mu\kappa_{\epsilon}(-x)-\theta\kappa_{\epsilon}(x).
	\end{align}
	Here $\kappa_{\epsilon}:\mathbb{R}\to[0,\infty)$, $\epsilon\in(0,1)$ stands for $\mathcal{C}^{2}$ mollification of $x^{+}$ satisfying for some constant $c_{0}$ that
	\begin{align}
		\begin{split}
		    &\kappa_{\epsilon}^{\prime}(x)\ge0,\quad\kappa_{\epsilon}^{\prime}(x)+\kappa_{\epsilon}^{\prime}(-x)\ge c_{0}>0,\quad\forall x\in\mathbb{R},\\
        &\sup_{x\in\mathbb{R}}\vert\kappa_{\epsilon}(x)-x^{+}\vert\lesssim\epsilon,\quad  \sup_{x\in\mathbb{R}}\vert \kappa_{\epsilon}^{\prime\prime}(x)\vert\lesssim\epsilon^{-1}.
		\end{split}\label{conditions kappa_eps}
	\end{align}
	Let $\kappa_{0}(x)\coloneqq\lim_{\epsilon\downarrow0}\kappa_{\epsilon}(x)=x^{+}$. Then for $\epsilon=0$, $Y_{\epsilon}$ satisfies \eqref{def SDE}.  We give a concrete polynomial $\kappa_{\epsilon}(x)$ in Appendix \ref{SubsecMollif}.
	\begin{lemma}\label{Lem F_epsilon}
			The mollified drift $F_{\epsilon}(x)$ in \eqref{def F_epsilon} satisfies the following:\\
		{\rm (i)} For $\epsilon\in(0,1)$, one has $F_{\epsilon}(x)\in \mathcal{C}^{2}(\mathbb{R})$. Further, there exists some $K_{0}>0$, such that\begin{align}\label{bound |F_eps-F|,F',|F''|}
			\sup_{x\in\mathbb{R}}\vert F_{\epsilon}(x)-F(x) \vert\lesssim\epsilon ,  \quad \sup_{x\in\mathbb{R}}F_{\epsilon}^{\prime}(x)\le  -K_{0},\quad \sup_{x\in\mathbb{R}}\vert F_{\epsilon}^{\prime\prime}(x)\vert\lesssim\epsilon^{-1}.
		\end{align} 
		{\rm (ii)} For arbitrary $x,y\in\mathbb{R}$, $\epsilon\in[0,1)$,  \begin{align}\label{disp F_eps}
			(x-y)(F_{\epsilon}(x)-F_{\epsilon}(y))\le -K_{0}\vert x-y\vert^{2};
		\end{align}
		{\rm (iii)} For any $\epsilon\in[0,1)$, there exist some  constants $K_{1}>0$, $K_{2}\ge0$, both independent of $\epsilon$, such that for all $x\in\mathbb{R}$,
		\begin{align}\label{disp F_eps one side}
			xF_{\epsilon}(x)\le -K_{1}\vert x\vert^{2}+K_{2}.
		\end{align} 
	\end{lemma}
	\begin{proof}
		{\rm (i)} Smoothness follows from that of $\kappa_{\epsilon}$. By \eqref{conditions kappa_eps}, one has\begin{align*}
			\vert F_{\epsilon}(x)-F(x)\vert=&\vert b_{\epsilon}(x)-b(x)\vert\le (\mu+\theta)\sup_{x\in\mathbb{R}}\vert \kappa_{\epsilon}(x)-x^{+}\vert\lesssim\epsilon,\\
			F_{\epsilon}^{\prime}(x)=&-\mu\kappa_{\epsilon}^{\prime}(-x)-\theta\kappa_{\epsilon}^{\prime}(x)\le-K_{0},\\
			\vert F_{\epsilon}^{\prime\prime}(x)\vert =&\vert \mu\kappa_{\epsilon}^{\prime\prime}(-x)-\theta\kappa_{\epsilon}^{\prime\prime}(x)\vert\le (\mu+\theta) \sup_{x\in\mathbb{R}}\vert\kappa_{\epsilon}^{\prime\prime}(x)\vert\lesssim\epsilon^{-1},
		\end{align*}
        where $ K_{0}\coloneqq c_{0}\min\{\mu,\theta\}$.\\
		{\rm (ii)} For $\epsilon=0$, discuss the signs of $x,y$; for  $\epsilon\in(0,1)$, combine the mean value theorem and \eqref{bound |F_eps-F|,F',|F''|}.\\		
		{\rm (iii)} \eqref{disp F_eps} gives $x(F_{\epsilon}(x)-F_{\epsilon}(0))\le -K_{0}\vert x\vert^{2}$. By \eqref{bound |F_eps-F|,F',|F''|},  $\vert F_{\epsilon}(0)\vert\le\vert F(0)\vert+C_{1}\epsilon\le C_{2}$ for some constants $C_{1},C_{2}>0$. It follows from Young's inequality that  \begin{align*}
			x F_{\epsilon}(x)\le&-K_{0}\vert x\vert^{2}+ C_{2} \vert x\vert 
			\le-K_{1}\vert x\vert^{2}+K_{2},
		\end{align*}
		for some $K_{1}>0$, $K_{2}\ge 0$.
	\end{proof}	
	We then introduce the mollified test function. Let $\chi(x)\coloneqq C_{\chi}\exp\left(\frac{1}{x^{2}-1}\right)\mathbf{1}_{\{\vert x\vert<1\}}$, where   $C_{\chi}>0$ satisfies $\int_{\mathbb{R}}\chi(x)\dd x= 1$. For $0<\varepsilon<1$, define the standard mollifier \begin{align}
		\label{def chi_epsilon}\chi_{\varepsilon}(x)\coloneqq \varepsilon^{-1}\chi(\varepsilon^{-1}x).
	\end{align}
	For $h\in{\rm Lip}_{1}$, $\varepsilon\in(0,1)$, let $h_{\varepsilon}\coloneqq h\ast\chi_{\varepsilon}$, then by properties of convolution and Taylor expansion, one has $h_{\varepsilon}\in \mathcal{C}^{2}$, 
	\begin{align}\label{bound |h_epsilon-h|}
		\Vert h_{\varepsilon}^{\prime}\Vert_{\infty}\lesssim1,\quad \Vert h_{\varepsilon}^{\prime\prime}\Vert_{\infty}\lesssim \varepsilon^{-1}, \quad \vert h_{\varepsilon}(x)-h(x)\vert\lesssim \varepsilon.
	\end{align} 
	 
	 By estimating gradient flows, we have the following estimates. The proof is given in Appendix \ref{Subsec ProofLem GradEstim}. 
	\begin{lemma}\label{Lem GradEstim}
		For any  $\epsilon\in(0,1)$ and $h \in \mathcal{C}_{\ast}^{2}$, $K_{0}$ defined as in Lemma \ref{Lem F_epsilon}, one has
		\begin{align*}
			\left\vert \frac{\dd}{\dd x}Q_{t}^{\epsilon} h(x)\right\vert\lesssim e^{-K_{0}t} \Vert h^{\prime} \Vert_{\infty},
		\end{align*}
		and 
		\begin{align*}
			\left\vert \frac{\dd^{2}}{\dd x^{2}}Q_{t}^{\epsilon}h(x)\right\vert
			\lesssim e^{-K_{0}t}\left(\epsilon^{-1} \Vert h^{\prime} \Vert_{\infty}+\Vert h^{\prime\prime} \Vert_{\infty} \right).
		\end{align*}
	\end{lemma}

	\subsection{Comparison of generators}\label{Subsec CompGene}
	\begin{lemma}\label{Lem generator X_n hat}
		For $\phi\in \mathcal{D}(\mathcal{A}_{n})$, $x\in\widehat{E}_{n}$, with $\widehat{F}_{n}(x)$ in \eqref{def hat F_n}, one has:\\
		$\bullet$ When $\alpha\in(0,1)$, \begin{align}\label{def generator hat X_n alp(0,1)}
			\mathcal{A}_{n} \phi(x)=-[\phi(x-n^{-1/\alpha})-\phi(x)]n^{1/\alpha}\widehat{F}_{n}(x)+C_{n,\alpha}\sum_{\hat{\ell}\in n^{-1/\alpha} \mathbb{S}_{\alpha,n}^{+}}n^{-1/\alpha}\Phi_{x}^{\alpha}(\hat{\ell}),
		\end{align}
		where $\Phi_{x}^{\alpha}$ is defined  in \eqref{def Phi_x}.\\
		$\bullet$ When $\alpha\in[1,2)$,  
		\begin{align}\label{def generator hat X_n alp[1,2)}
			\begin{split}
	\mathcal{A}_{n} \phi(x)= \phi^{\prime}(x)  \widehat{F}_{n}(x) +C_{n,\alpha}\sum_{\hat{\ell}\in n^{-1/\alpha} \mathbb{S}_{\alpha,n}^{+} }n^{-1/\alpha}\Psi_{x}^{\alpha}(\hat{\ell})  +\psi_{x}(-n^{-1/\alpha})[N_{\alpha}^{n}\mu_{n}- n^{1/\alpha}b_{n}(x)],
			\end{split}
		\end{align} 
		where $\Psi_{x}^{\alpha}(z)$ and $\psi_{x}(z)$ are defined in \eqref{def Psi, psi}.
	\end{lemma}
	
		\begin{proof} 
		By definition \eqref{def generator}, it is sufficient to calculate the conditional expectation. Denote $\mathbb{E}_{x}[\cdot]\coloneqq \mathbb{E}[\cdot\vert \widehat{X}_{n}(0)=x]$. For $\phi\in\mathcal{D}(\mathcal{A}_{n})$, the It\^{o}'s formula gives a.s.
		\begin{align}
			 \label{expand phi(hat X_n) alp(0,1)}
			\phi(\widehat{X}_{n}(t)) &=\phi(\widehat{X}_{n}(0))+\sum_{s\le t}[\phi(\widehat{X}_{n}(s))-\phi(\widehat{X}_{n}(s-))] \\
			\label{expand phi(hat X_n) alp[1,2)} &=\phi(\widehat{X}_{n}(0))+\sum_{s\le t}\phi^{\prime}(\widehat{X}_{n}(s-))\Delta\widehat{X}_{n}(s) \\
			\nonumber& \quad +\sum_{s\le t}[\phi(\widehat{X}_{n}(s))-\phi(\widehat{X}_{n}(s-))-\phi^{\prime}(\widehat{X}_{n}(s-))\Delta\widehat{X}_{n}(s)],
		\end{align}
		where $\Delta \widehat{X}_{n}(s)= \widehat{X}_{n}(s)- \widehat{X}_{n}(s-)$.
		
		For $\alpha\in(0,1)$,  L\'{e}vy's formula  \cite[\uppercase\expandafter{\romannumeral 1}.(2.1)]{Bre81} and \eqref{def beta} give that \begin{align*}
			\mathbb{E}_{x}\phi(\widehat{X}_{n}(t)) =& \phi(x)+\mathbb{E}_{x}\int_{0}^{t}\sum_{\ell\in\mathbb{S}_{\alpha,n}^{+}}\left[\phi(\widehat{X}_{n}(s)+n^{-1/\alpha}\ell)-\phi(\widehat{X}_{n}(s))\right]n\lambda_{n,\ell}\dd s\\  &+\mathbb{E}_{x}\int_{0}^{t} \left[\phi(\widehat{X}_{n}(s)-n^{-1/\alpha})-\phi(\widehat{X}_{n}(s))\right]\beta ^{n}(n^{1/\alpha}\widehat{X}_{n}(s)+N_{\alpha}^{n})\dd s.
		\end{align*}
		Noting $\hat{\ell}\coloneqq n^{-1/\alpha}\ell$, letting $t\downarrow0$ gives \eqref{def generator hat X_n alp(0,1)}. 
		
		For $\alpha\in[1,2)$, by L\'{e}vy's formula, the conditional expectation of the previous sum in \eqref{expand phi(hat X_n) alp[1,2)} can be written as 
		\begin{align*}
			&\mathbb{E}_{x}\sum_{s\le t}\phi^{\prime}(\widehat{X}_{n}(s-))\Delta\widehat{X}_{n}(s)\\
			 =& \mathbb{E}_{x}\int_{0}^{t}\left[\sum_{\ell\in\mathbb{S}_{\alpha,n}^{+}}\phi^{\prime}(\widehat{X}_{n}(s-))n^{1-1/\alpha}\ell \lambda_{n,\ell}-n^{-1/\alpha}\phi^{\prime}(\widehat{X}_{n}(s-))\beta_{n}(X_{n}(s-))\right]\dd s\\=&\mathbb{E}_{x}\int_{0}^{t}\phi^{\prime}(\widehat{X}_{n}(s))\widehat{F}_{n}(\widehat{X}_{n}(s)) \dd s,
		\end{align*}
		while that of the latter one becomes \begin{align*}
			&\mathbb{E}_{x}\sum_{s\le t}[\phi(\widehat{X}_{n}(s))-\phi(\widehat{X}_{n}(s-))-\phi^{\prime}(\widehat{X}_{n}(s-))\Delta\widehat{X}_{n}(s)] \\ 
			=&\mathbb{E}_{x}\int_{0}^{t}  \left[\sum_{\ell\in\mathbb{S}_{\alpha,n}^{+}}n\lambda_{n,\ell}\psi_{\widehat{X}_{n}(s-)}(n^{-1/\alpha}\ell)+\beta_{n}(X_{n}(s-))\psi_{\widehat{X}_{n}(s-)}(-n^{-1/\alpha})\right]\dd s\\
			=&\mathbb{E}_{x}\int_{0}^{t}\sum_{\ell\in\mathbb{S}_{\alpha,n}^{+}}\psi_{\widehat{X}_{n}(s)}(n^{-1/\alpha}\ell)n\lambda_{n,\ell}\dd s+\mathbb{E}_{x}\int_{0}^{t} \psi_{\widehat{X}_{n}(s)}(-n^{-1/\alpha})\beta_{n}(n^{1/\alpha}\widehat{X}_{n}(s)+N_{\alpha}^{n})\dd s,
		\end{align*}
		letting $t\downarrow0$ to get \eqref{def generator hat X_n alp[1,2)}.    
	\end{proof}

	For test function  $\phi\in\mathcal{C}_{\ast}^{2}$, $\alpha\in(0,2)$, the generators $\mathcal{A}$ and $\mathcal{A}_{\epsilon}$ are determined by 
	\begin{align}
		\label{def generator Y}
		\mathcal{A}\phi(x)=&\phi^{\prime}(x)F(x)+\mathcal{L}^{\alpha}\phi(x),\\
		\label{def generator Y_eps}
		\mathcal{A}_{\epsilon}\phi(x)=&\phi^{\prime}(x)F_{\epsilon}(x)+\mathcal{L}^{\alpha}\phi(x).
	\end{align}
	Write $\mathcal{A}_{0}\coloneqq\mathcal{A}$. Note by triangle inequality and \eqref{bound |h_epsilon-h|} that  \begin{align}
	 \begin{split}
	 	&\vert \mathbb{E}h(\widehat{X}_{n}^{x}(t))-\mathbb{E}h(Y^{x}(t))\vert  \\	\lesssim& \varepsilon+\vert \mathbb{E}h_{\varepsilon}(\widehat{X}_{n}^{x}(t))-\mathbb{E}h_{\varepsilon}(Y_{\epsilon}^{x}(t))\vert+\vert \mathbb{E}h_{\varepsilon}(Y_{\epsilon}^{x}(t))-\mathbb{E}h_{\varepsilon}(Y^{x}(t))\vert.
	 \end{split}\label{bound |E-E| by mollify h}
	\end{align}
	Motivated by \eqref{bound |E-E| by mollify h} and the Duhamel principle, we need to compare pairs of generators $(\mathcal{A},\mathcal{A}_{\epsilon})$ and $(\mathcal{A}_{n},\mathcal{A}_{\epsilon})$ respectively, and to derive moment estimates of $\widehat{X}_{n}$ and $Y$. In particular, the generators are acting on $\phi=Q_{s}^{\epsilon}h_{\varepsilon}$, which requires   second-order gradient estimates of the semigroup $\{Q_{s}^{\epsilon}\}_{s\ge0}$ we established in Lemma \ref{Lem GradEstim}. Then, we can get the following  comparison of generators.
	\begin{proposition}\label{Prop CompGenerator} 
		Let $\epsilon,\varepsilon\in(0,1)$. For $h\in{\rm Lip}_{1}$, let $h_{\varepsilon}\coloneqq h\ast\chi_{\varepsilon}$ be its mollification with $\chi_{\varepsilon}$ in \eqref{def chi_epsilon}. Then for $s\ge 0$, under the condition of Theorem \ref{Thm Rate}, taking 
		\begin{align}\label{optimal eps}
			\varepsilon=\epsilon=\left\{\begin{array}{ll}
				n^{-1/2\alpha},&\alpha\in(0,1),  \\
				(n^{-1}\log n)^{1/2},&\alpha=1,\\
				n^{1/2-1/\alpha},&\alpha\in(1,2),
			\end{array}\right.
		\end{align}
		one has 
		\begin{align}
			\label{bound (A-A_eps) Q_s^eps}	(\mathcal{A}-\mathcal{A}_{\epsilon})Q_{s}^{\epsilon}h_{\varepsilon}(x)\lesssim& e^{-K_{0}s}\epsilon,\\
			\label{bound (A_n-A_eps) Q_s^eps}
			(\mathcal{A}_{n}-\mathcal{A}_{\epsilon})Q_{s}^{\epsilon}h_{\varepsilon}(x)\lesssim& (1+\vert x\vert)e^{-K_{0}s}r_{\alpha}(n),
		\end{align}
		where 	\begin{align}   \label{def r_alpha n}
			r_{\alpha}(n)\coloneqq\left\{\begin{array}{ll}
				n^{ \max\{ -1,1-1/\alpha \} }+\omega_{n}^{\mu,\theta} ,&\alpha\in(0,1),  \\
				(n^{-1}\log n)^{1/2}+\omega_{n}^{\mu}\log n+\omega_{n}^{\mu,\theta},&\alpha=1,\\
				n^{1/2-1/\alpha}+\omega_{n}^{\mu}n^{1-1/\alpha}+\omega_{n}^{\mu,\theta} ,&\alpha\in(1,2),\gamma=\alpha^{-1},\\
				n^{1/2-1/\alpha}+n^{1-1/\alpha+\gamma(1-\alpha)} +\omega_{n}^{\mu}n^{1-1/\alpha}+\omega_{n}^{\mu,\theta} ,&\alpha\in(1,2),\gamma>\alpha^{-1},\\
			\end{array}\right. 
		\end{align} 
		and \begin{align}
			\label{def omega_n^mu}
			\omega_{n}^{\mu}\coloneqq 	\vert\mu_{n}-\mu\vert,\quad\omega_{n}^{\mu,\theta}\coloneqq\vert\mu_{n}-\mu\vert+\vert\theta_{n}-\theta\vert.
		\end{align}
	\end{proposition}
	 The comparison of generators itself is complicated, so we defer its proof in the subsequent Section \ref{Sec Proof CompGenerator}.  
 
	\subsection{Ergodicity and moment estimates}\label{Subsec Ergod}

	\begin{lemma}\label{Lem Ergod Y Y_epsilon}
		Let Assumption \ref{Asp Conv}  hold. Let $Y_{\epsilon}$, $\epsilon\in[0,1)$ be defined as  \eqref{def SDE mollified}. \\
		{\rm (i)} For any $x,y\in\mathcal{S}_{\alpha}^{\epsilon}$, $\epsilon\in[0,1)$, \begin{align}
			\label{W1 contraction}\mathbf{W}_{1}( \mathrm{Law} (Y_{\epsilon}^{x}(t)), \mathrm{Law} (Y_{\epsilon}^{y}(t)))\le e^{-K_{0}t}\vert x-y\vert.
		\end{align}
		{\rm (ii)} For each $\epsilon\in[0,1)$, the Markov process $Y_{\epsilon}$ admits a unique stationary distribution $\pi_{\epsilon}\in\mathcal{P}_{1}$. In particular, for $\epsilon=0$,  \begin{align}\label{bound EY(t)}
			\sup_{t\ge0}\mathbb{E}\vert Y^{x}(t)\vert\lesssim(1+\vert x\vert).
		\end{align}
	\end{lemma}
	 The key to proving Lemma \ref{Lem Ergod Y Y_epsilon} is the dissipativity of  $F_{\epsilon}(x)$, formulated by Lemma \ref{Lem F_epsilon}. 
	\begin{lemma}\label{Lem L1 cont}
		Let $Y_{\epsilon}^{x}$, $\epsilon\in[0,1)$ be the solution of SDE \eqref{def SDE mollified}. Then for all $t\ge0$, $x,y\in\mathcal{S}_{\alpha}^{\epsilon}$, \begin{align}\label{L1 contraction Y_epsilon^x}
			\mathbb{E}\vert Y_{\epsilon}^{x}(t)-Y_{\epsilon}^{y}(t)\vert\le e^{-K_{0}t}\vert x-y\vert.
		\end{align}
	\end{lemma}
	\begin{proof}
		By H\"{o}lder's inequality, we turn to bound the quadratic mean. For any $x,y\in \mathcal{S}_{\alpha}^{\epsilon}$, \eqref{disp F_eps} gives \begin{align*}
			\frac{\dd}{\dd t} \mathbb{E}\vert Y_{\epsilon}^{x}(t)-Y_{\epsilon}^{y}(t)\vert^{2}=& 2\mathbb{E}(  Y_{\epsilon}^{x}(t)-Y_{\epsilon}^{y}(t) )  (F_{\epsilon}(Y_{\epsilon}^{x}(t))-F_{\epsilon}(Y_{\epsilon}^{y}(t)) ) \\
			\le&-2K_{0}\mathbb{E}\vert Y_{\epsilon}^{x}(t)-Y_{\epsilon}^{y}(t)\vert^{2},
		\end{align*}
		which implies
		\begin{align*}
			 \mathbb{E}\vert Y_{\epsilon}^{x}(t)-Y_{\epsilon}^{y}(t)\vert^{2}\le e^{-2K_{0}t}\vert x-y\vert^{2}.
		\end{align*}
	\end{proof}
	\begin{proof}[Proof of Lemma  \ref{Lem Ergod Y Y_epsilon}]
		{\rm (i)} By Lemma \ref{Lem L1 cont}, for any $h\in{\rm Lip}_{1}$,\begin{align*}
			\mathbf{W}_{1}( \mathrm{Law} (Y_{\epsilon}^{x}(t)), \mathrm{Law} (Y_{\epsilon}^{y}(t)))\le&  \mathbb{E}\vert h(Y_{\epsilon}^{x}(t))-h(Y_{\epsilon}^{y}(t))\vert\\
			\le&\mathbb{E}\vert Y_{\epsilon}^{x}(t) - Y_{\epsilon}^{y}(t) \vert \le e^{-K_{0}t}\vert x-y\vert.
		\end{align*}
		{\rm (ii)} We first establish a Lyapunov condition associated with $\mathcal{A}_{\epsilon}$. Let $V(x)\coloneqq (1+\vert x\vert^{2})^{1/2}$ be the Lyapunov function, then $\Vert V^{\prime}\Vert_{\infty}+\Vert V^{\prime\prime}\Vert_{\infty}\lesssim1$.  Using Lemma \ref{Lem ker} with  $\phi=V$, it follows that\begin{align}\label{bound L^alpha V(x)}
			\mathcal{L}^{\alpha}V(x)\lesssim 1, \quad \alpha\in(0,2).
		\end{align}
		Combining \eqref{def generator Y_eps}, \eqref{disp F_eps one side}, and \eqref{bound L^alpha V(x)}, there are constants $c_{1},c_{2}>0$ independent of $\epsilon$, such that \begin{align}
			\label{Lyapunov condition A_eps}\mathcal{A}_{\epsilon}V(x)\le -c_{1}V(x)+c_{2},\quad \epsilon\in[0,1).
		\end{align}
		Using the Lyapunov condition \eqref{Lyapunov condition A_eps} and   Dynkin's formula, one has \begin{align*}
			\mathbb{E}V(Y_{\epsilon}^{y}(t))=V(y)+\mathbb{E}\int_{0}^{t}\mathcal{A}_{\epsilon}V(Y_{\epsilon}^{y}(s))\dd s\le V(y)+\int_{0}^{t}[-c_{1}\mathbb{E}V(Y_{\epsilon}^{y}(s))+c_{2}]\dd s,
		\end{align*}
		which implies \begin{align}
			\label{prior estim EV(Y_eps^y)}\mathbb{E}V(Y_{\epsilon}^{y}(t))\le e^{-c_{1}t}V(y)+(c_{2}/c_{1})[1-e^{-c_{1}t}], \quad \epsilon\in[0,1).
		\end{align}
		
		We then show the existence of $\pi_{\epsilon}$. For $\{y_{n}\}_{n=1}^{\infty}\subset\mathcal{S}_{\alpha}^{\epsilon}$ with $y_{n}\to y\in\mathcal{S}_{\alpha}^{\epsilon}$, $\epsilon\in[0,1)$, it follows from \eqref{L1 contraction Y_epsilon^x} and the dominated convergence theorem that for any $f\in\mathcal{C}_{b}$, \begin{align*}
			\lim_{n\to\infty}Q_{t}^{\epsilon}f(y_{n})=\lim_{n\to\infty}\mathbb{E}[f(Y_{\epsilon}^{y_{n}}(t))]=\mathbb{E}[f(Y^{y}_{\epsilon}(t))]=Q_{t}^{\epsilon}f(y),
		\end{align*}
		implying that the semigroup $\{Q_{t}^{\epsilon}\}_{t\ge0}$ is Feller. By Krylov--Bogolioubov theorem \cite[Theorem 1.10]{Hai10}, the existence of $\pi_{\epsilon}$ follows from tightness of the sequence of measures $\{\pi_{\epsilon,T}^{y}\}_{T>0}$ defined by \begin{align}
			\label{def pi_epsilon,T^y}\pi_{\epsilon,T}^{y}\coloneqq\frac{1}{T}\int_{0}^{T}(Q_{t}^{\epsilon})^{\ast}\delta_{y}\dd t,
		\end{align}
		where $\delta_{\cdot}$ stands for the Dirac $\delta$-measure. To show its tightness, we note by \eqref{prior estim EV(Y_eps^y)} that there exists some constant $C>0$ independent of $\epsilon$, such that \begin{align*}
			\pi_{\epsilon,T}^{y}(V)=\frac{1}{T}\int_{0}^{T}\mathbb{E}[V(Y_{\epsilon}^{y}(t))]\dd t\le C.
		\end{align*}  
		Since $V(x)\ge 1$, $V(x)\to\infty$ as $\vert x\vert\to\infty$, for any fixed constant $\eta>0$, there exists a compact set $D$ such that $V(x)>C\eta^{-1}$ for $x\in D^{c}$, implying that \begin{align*}
			\pi_{\epsilon,T}^{y}(D^{c})<C^{-1}\eta \pi_{\epsilon,T}^{y}(V)\le \eta, 
		\end{align*} 
		i.e., $\pi_{\epsilon,T}^{y}(D)>1-\eta$. The tightness follows, and hence the existence of $\pi_{\epsilon}$ follows. Further, the subsequence limit of $\{\pi_{\epsilon,T}^{y}\}_{T>0}$ offers the stationary distribution. 
		
		For stationary distributions $\pi_{\epsilon}$, $\epsilon\in[0,1)$, by stationary initialization, \eqref{prior estim EV(Y_eps^y)} gives \begin{align*}
			\pi_{\epsilon}(V)\le e^{-c_{1}t}\pi_{\epsilon}(V)+\frac{c_{2}}{c_{1}}[1-e^{-c_{1}t}],
		\end{align*}
		implying $\pi_{\epsilon}(V)\le C$ for some $C>0$ independent of $\epsilon$. That is, $\pi_{\epsilon}\in\mathcal{P}_{1}$.
		
		To show the uniqueness, let $\pi_{\epsilon}^{1},\pi_{\epsilon}^{2}\in\mathcal{P}_{1}$ be two stationary distributions. By \eqref{W1 contraction}, \begin{align*}
			\mathbf{W}_{1}(\pi_{\epsilon}^{1},\pi_{\epsilon}^{2})=&\sup_{h\in {\rm Lip}_{1}} \int_{\mathbb{R}\times \mathbb{R}}[\mathbb{E}h(Y_{\epsilon}^{x}(t))-\mathbb{E}h(Y_{\epsilon}^{y}(t))]\pi_{\epsilon}^{1}(\dd x)\pi_{\epsilon}^{2}(\dd y)\\
			\le&  \int_{\mathbb{R}\times \mathbb{R}}\sup_{h\in {\rm Lip}_{1}}[\mathbb{E}h(Y_{\epsilon}^{x}(t))-\mathbb{E}h(Y_{\epsilon}^{y}(t))]\pi_{\epsilon}^{1}(\dd x)\pi_{\epsilon}^{2}(\dd y)\\
			=&\int_{\mathbb{R}\times \mathbb{R}}\mathbf{W}_{1}(\mathrm{Law}(Y_{\epsilon}^{x}(t)),\mathrm{Law}(Y_{\epsilon}^{y}(t)))\pi_{\epsilon}^{1}(\dd x)\pi_{\epsilon}^{2}(\dd y)\\
			\le&e^{-K_{0}t}[\pi_{\epsilon}^{1}(\vert x\vert )+\pi_{\epsilon}^{2}(\vert y\vert)].
		\end{align*}
		Letting $t\to \infty$, the uniqueness follows.
	\end{proof} 
	\begin{lemma}\label{Lem Ergod hat X_n}
		Under Assumptions \ref{Asp g_alp(n)}, \ref{Asp Conv} and \ref{Asp HT (1,2)}, both $X_{n}$ and $\widehat{X}_{n}$ are ergodic. $\widehat{X}_{n}$ admits a unique stationary distribution $\widehat{\nu}_{n}\in\mathcal{P}_{1}$. Further,  
		\begin{align}\label{bound E hat X_n}
			\sup_{n\ge2}\sup_{t\ge0}\mathbb{E}\vert \widehat{X}_{n}^{x}(t)\vert
			\lesssim (1+\vert x\vert).
		\end{align}
	\end{lemma}
	
	\begin{proof}
		Note that $X_{n}$ and $\widehat{X}_{n}$ live on countable state spaces $E$ and $\widehat{E}_{n}$ respectively. It is well known that a positive recurrent and irreducible Markov chain on a countable state space is ergodic; see  \cite[Theorem 5.5.12]{Dur19} for example. We verify those two properties. 
		
		By  \eqref{def beta}, it is easy to see that $X_{n}$ is non-explosive. Further, the transition matrix $Q^{n}\coloneqq(q^{n}(x,y))$ of the Markov chain $X_{n}$ can be written   as \begin{align*}
			q^{n}(x,y)=\left\{\begin{array}{ll}
				n\lambda_{n,\ell},&y=x+\ell,\ \ell\in \mathbb{S}_{\alpha,n}^{+}\\
				\beta_{n}(x),&y=x-1,x\ge 1,\\
				-(n+\mathbf{1}_{\{x\ge 1\}}\beta_{n}(x)),&y=x.
			\end{array}\right.
		\end{align*}
		This shows that $X_{n}$ is aperiodic and irreducible, and so is $\widehat{X}_{n}$. Further, the positive recurrence of $X_{n}$ can be directly verified.
		
		We then derive a Lyapunov condition. Note that  for any $x\in \widehat{E}_{n}$, one has 
		\begin{align*}
			\mathcal{A}_{n}V(x)=\mathcal{A}V(x)+[\mathcal{A}_{n}-\mathcal{A}]V(x).
		\end{align*}
		Combining \eqref{Lyapunov condition A_eps}, Lemma \ref{Lem CompGen} with $\epsilon<1$ and Young's inequality, one  gets \begin{align*}
			\mathcal{A}_{n}V(x)\le -C_{1}V(x)+C_{2}
		\end{align*}
		for some   $C_{1},C_{2}>0$ independent of $n,\epsilon$. Now, the Dynkin's formula gives\begin{align*}
			\mathbb{E}V(\widehat{X}_{n}^{x}(t))=V(x)+\mathbb{E}\int_{0}^{t}\mathcal{A}_{n}V(\widehat{X}_{n}^{x}(s))\dd s.
		\end{align*}
		Combining the Lyapunov condition, one has \begin{align*}
			\frac{\dd}{\dd t}\mathbb{E}V(\widehat{X}_{n}^{x}(t))\le -C_{1}\mathbb{E}V(\widehat{X}_{n}(t))+C_{2}
		\end{align*}
		for some $C_{1},C_{2}>0$. Integrating yields \eqref{bound E hat X_n}.
	\end{proof} 
 
	\subsection{Proof of Theorem \ref{Thm Rate}}
	Our Duhamel-principle-based framework allows us to obtain the following bound in finite time horizon as a byproduct.
	\begin{proposition}\label{Prop Fix-time bound}
		Under the assumptions of Theorem \ref{Thm Rate}, for any $t\ge0$, one has  
			\begin{align}
				\label{bound W1 at x}\mathbf{W}_{1}(\mathrm{Law}(\widehat{X}_{n}^{x}(t)),\mathrm{Law}(Y^{x}(t)))\lesssim(1+\vert x\vert)\cdot r_{\alpha}(n),
			\end{align}  
			where $r_{\alpha}(n)$ is defined as in \eqref{def r_alpha n}.
	\end{proposition}
	\begin{proof}
		We mollify both the drift and the test function. For $h\in{\rm Lip}_{1}$, $\varepsilon\in(0,1)$, let $\chi_{\varepsilon}$ be the standard mollifier defined in \eqref{def chi_epsilon}, $h_{\varepsilon}\coloneqq h\ast \chi_{\varepsilon}$, then by \eqref{bound |E-E| by mollify h} and the Duhamel principle, one has \begin{align*}
			&\vert \mathbb{E}h(\widehat{X}_{n}^{x}(t))-\mathbb{E}h(Y^{x}(t))\vert\\ 	\lesssim&\varepsilon+\int_{0}^{t}\left\vert P^{n}_{t-s}(\mathcal{A}_{n}-\mathcal{A}_{\epsilon})Q_{s}^{\epsilon}h_{\varepsilon}(x)\right\vert\dd s+\int_{0}^{t}\left\vert Q_{t-s}(\mathcal{A}-\mathcal{A}_{\epsilon})Q_{s}^{\epsilon}h_{\varepsilon}(x)\right\vert\dd s.
		\end{align*}
		Note by \eqref{bound EY(t)}, \eqref{bound E hat X_n} and 
		Proposition \ref{Prop CompGenerator}  that 
		\begin{align*}
			\left\vert Q_{t-s}(\mathcal{A}-\mathcal{A}_{\epsilon})Q_{s}^{\epsilon}h_{\varepsilon}(x)\right\vert\lesssim&e^{-K_{0}s}\epsilon\Vert h_{\varepsilon}^{\prime}\Vert_{\infty},\\
			\left\vert P^{n}_{t-s}(\mathcal{A}_{n}-\mathcal{A}_{\epsilon})Q_{s}^{\epsilon}h_{\varepsilon}(x)\right\vert\lesssim& (1+\vert x\vert )e^{-K_{0}s}r_{\alpha}(n),
		\end{align*}	 
		where $r_{\alpha}(n)$ is defined as in \eqref{def r_alpha n}. By taking $\epsilon=\varepsilon$ as in Proposition \ref{Prop CompGenerator}, the all above gives that
		\begin{align*}
			\mathbf{W}_{1}(\mathrm{Law}(\widehat{X}_{n}^{x}(t)),\mathrm{Law}(Y^{x}(t)))\lesssim(1+\vert x\vert)\cdot r_{\alpha}(n).
		\end{align*} 
	\end{proof}
	\begin{proof}[Proof of Theorem \ref{Thm Rate}]
		Begin with the bound \eqref{bound W1 at x} in finite time horizon $t$. By stationary initialization and \eqref{W1 contraction}, one has for $h\in{\rm Lip}_{1}$,
		\begin{align*}
			\vert \widehat{\nu}_{n}(h)-\pi(h)\vert\le& \vert \mathbb{E}h(\widehat{X}_{n}^{\widehat{\nu}_{n}}(t))-\mathbb{E}h(Y^{\widehat{\nu}_{n}}(t))\vert+
			\vert \mathbb{E}h(Y^{\widehat{\nu}_{n}}(t))-\pi(h)\vert  \\
			\le&\int \mathbf{W}_{1}(\mathrm{Law}(\widehat{X}_{n}^{x}(t)),\mathrm{Law}(Y^{x}(t)))\widehat{\nu}_{n}(\dd x)+   e^{-K_{0}t}  [\widehat{\nu}_{n}(\vert x\vert)+\pi(\vert x\vert)], 
		\end{align*}
		where the last inequality follows from Lemmas \ref{Lem Ergod Y Y_epsilon} and \ref{Lem Ergod hat X_n}:
		\begin{align*}
			\vert \mathbb{E}h(Y^{\widehat{\nu}_{n}}(t))-\pi(h)\vert
			\leq& \int_{\mathbb{R}\times\mathbb{R}} \mathbf{W}_{1}(\mathrm{Law}(Y^{x}(t)),\mathrm{Law}(Y^{y}(t))) {\nu}_{n}(\dd x) \pi(\dd y) \\
			\leq &  e^{-K_{0} t}   [\widehat{\nu}_{n}(\vert x\vert )+\pi(\vert x\vert )].
		\end{align*}
		Letting $t\to\infty$ and 
		using \eqref{bound W1 at x}, we arrive at \begin{align}
			\mathbf{W}_{1}(\widehat{\nu}_{n},\pi)
			\lesssim \int(1+\vert x\vert)\widehat{\nu}_{n}(\dd x) \cdot r_{\alpha}(n).
		\end{align} 
	\end{proof}  
	\section{Comparisons of Generators: Proof of Proposition \ref{Prop CompGenerator} } \label{Sec Proof CompGenerator} 
	\subsection{Form of generators}
	  Recall the definitions \eqref{def generator Y} and \eqref{def generator Y_eps}. Recall the notations $\widehat{F}_{n}(x)$, $\Phi_{x}^{\alpha}(z)$, $\psi_{x}(z)$,   $\Psi_{x}^{\alpha}(z)$ defined in \eqref{def hat F_n}, \eqref{def Phi_x} and \eqref{def Psi, psi}. For $\phi\in\mathcal{C}_{\ast}^{2}$ and $\alpha\in (0,2)$, direct computation yields \begin{align}
		\label{decompose (A_n-A_eps)}(\mathcal{A}_{n}-\mathcal{A}_{\epsilon})\phi(x)=&R_{D}^{\phi,\alpha}(x)+R_{N}^{\phi,\alpha}(x)+R_{O}^{\phi,\alpha}(x),\\
		(\mathcal{A}-\mathcal{A}_{\epsilon})\phi(x)=&R_{M}^{\phi,\alpha}(x),\label{decompose (A-A_eps)}
	\end{align} 
	where
	\begin{align*} 
		R_{D}^{\phi,\alpha}(x)\coloneqq&\left\{\begin{array}{ll}
			-[\phi(x-n^{-1/\alpha})-\phi(x)]n^{1/\alpha}\widehat{F}_{n}(x)-\phi^{\prime}(x)F_{\epsilon}(x),&\alpha\in(0,1),\\
			\phi^{\prime}(x)\left[\widehat{F}_{n}(x)-F_{\epsilon}(x)\right],&\alpha\in[1,2),
		\end{array}\right. \\
		R_{N}^{\phi,\alpha}(x)\coloneqq&\left\{\begin{array}{ll}
			C_{n,\alpha}\sum_{\hat{\ell}\in n^{-1/\alpha}\mathbb{S}^+_{\alpha,n}}n^{-1/\alpha}\Phi_{x}^{\alpha}(\hat{\ell})-\mathcal{L}^{\alpha}\phi(x),&\alpha\in(0,1),\\
			C_{n,\alpha}\sum_{\hat{\ell}\in n^{-1/\alpha}\mathbb{S}^+_{\alpha,n}}n^{-1/\alpha}\Psi_{x}^{\alpha}(\hat{\ell})-\mathcal{L}^{\alpha}\phi(x),&\alpha\in[1,2),
		\end{array}\right.	 \\
		R_{O}^{\phi,\alpha}(x)\coloneqq&\psi_{x}(-n^{-1/\alpha})[N_{\alpha}^{n}\mu_{n}-n^{1/\alpha}b_{n}(x)],\quad \alpha\in[1,2),\\
	R_{M}^{\phi,\alpha}(x)\coloneqq&\phi^{\prime}(x)[F(x)-F_{\epsilon}(x)], 
	\end{align*}
	stand for the errors comeing from the drift, the noise, the remaining terms and the mollification, respectively. 
	\subsection{Auxiliary numerical estimates}
	To compare generators, we  establish the following estimates which are frequently used. See Appendix \ref{Sec Proof NumLem} for their proofs.
	\begin{lemma}\label{Lem ker}
		Let  $\Phi_{x}^{\alpha}(z)$, $\psi_{x}(z)$, and $\Psi_{x}^{\alpha}(z)$ be defined  as in \eqref{def Phi_x} and \eqref{def Psi, psi}. Assume $\phi\in \mathcal{C}^{2}_{\ast}$. Then the following hold:\begin{itemize}[leftmargin=*]
			\item  \begin{align}
				\label{bound psi_x(z)}\vert \psi_{x}(z)\vert&\lesssim   \Vert\phi^{\prime}\Vert_{\infty}  z ,\ \ \  z\ge 0,\quad \text{ and } &  \vert \psi_{x}(z)\vert&\lesssim  \Vert\phi^{\prime\prime}\Vert_{\infty}z^{2}, \ \ \ z\in\mathbb{R}. 
			\end{align}
			\item For $\alpha\in(0,1)$, $z>0$,  \begin{align}
				\label{bound Phi_x(z) 0th order}\vert\Phi_{x}^{\alpha}(z)\vert\lesssim&\Vert\phi^{\prime}\Vert_{\infty}z^{-\alpha},\\
				\label{bound Phi_x(z) 1st order}\vert(\Phi_{x}^{\alpha})^{\prime}(z)\vert\lesssim&\Vert\phi^{\prime}\Vert_{\infty}z^{-(1+\alpha)}.
			\end{align}
			\item For $\alpha\in[1,2)$, $z>0$,
			\begin{align} 
				\label{bound Psi_x(z) 0th order}\vert \Psi_{x}^{\alpha}(z)\vert&\lesssim  \Vert\phi^{\prime}\Vert_{\infty}z^{-\alpha},&\quad \vert \Psi_{x}^{\alpha}(z)\vert&\lesssim  \Vert\phi^{\prime\prime}\Vert_{\infty}z^{1-\alpha},\\
				\label{bound Psi_x(z) 1st order}\vert( \Psi_{x}^{\alpha})^{\prime}(z)\vert&\lesssim  \Vert\phi^{\prime}\Vert_{\infty}z^{-(1+\alpha)},&\quad \vert (\Psi_{x}^{\alpha})^{\prime}(z)\vert&\lesssim  \Vert\phi^{\prime\prime}\Vert_{\infty}z^{-\alpha}.
			\end{align} 
		\end{itemize} 
	\end{lemma}
	We next revisit our queueing model and establish some non-asymptotic bounds. Recall the batch size variables $K_{i}^{n}$ have  distribution  $\{\lambda_{n,\ell}\}_{\ell \in \mathbb{S}_{\alpha,n}^{+}}$ with normalization constant $C_{n,\alpha}$, which is power-law heavy-tailed  (asymptotically as $n\to\infty$). 
     
	According to the forms of generators, we need the following quantitative convergence rate.
	\begin{lemma}\label{Lem RateNum}
		Under Assumption \ref{Asp g_alp(n)}, for $\alpha\in(0,2)$,
		\begin{align}
			\label{bound |C_infty,alpha-C_n,alpha|}\left\vert C_{n,\alpha}-C_{\infty,\alpha}\right\vert\lesssim&n^{-\alpha\gamma}.
		\end{align}
	\end{lemma}	 
 
	Recall the notation $\mathcal{R}_{n,\alpha}$ in \eqref{def R_n,alp}. We have the following specification of heavy-tailed condition Assumption \ref{Asp HT (1,2)} with quantitative convergence rate.
	 
	\begin{lemma}\label{Lem R_n,aph-R_alp}
		Under Assumptions \ref{Asp g_alp(n)} and \ref{Asp Conv}, for $\mathcal{R}_{n,\alpha}$  defined in \eqref{def R_n,alp}, one has
		\begin{align}\label{bound |R_n,alpha-R_alpha|}
		 	\vert \mathcal{R}_{n,\alpha}\mu_{n}-\mathcal{R}_{\alpha}\mu\vert
			\lesssim& \left\{\begin{array}{ll}
				n^{-1/\alpha}+\omega_{n}^{\mu},&\alpha\in(0,1),\\
				n^{-1}\log n+\omega_{n}^{\mu}\log n,&\alpha=1,\\
				n^{-1/\alpha}+\omega_{n}^{\mu}n^{1-1/\alpha},&\gamma=1/\alpha, \alpha\in (1,2),\\
				n^{1-1/\alpha+\gamma(1-\alpha)}+\omega_{n}^{\mu}n^{1-1/\alpha},&\gamma>1/\alpha,\alpha \in (1,2),
			\end{array}\right.
		\end{align}
		 where $\omega_{n}^{\mu}$ is defined in \eqref{def omega_n^mu}, and 
		 \begin{align}
		 		\mathcal{R}_{\alpha} = \left\{\begin{array}{ll}
		 		-1 ,&\alpha\in(0,1),\\
		 		\gamma_{\rm E},&\alpha=1,\\
		 		-\mathbf{1}_{\{\gamma=1/\alpha\}}/\zeta(\alpha)(\alpha-1),&\alpha\in(1,2),
		 	\end{array}\right.
		 \end{align}
		 where $\gamma_{\rm E}$ stands for Euler constant.
	\end{lemma}	 
 
	\subsection{Error bounds}

	\begin{lemma}\label{Lem CompGen}
		Under conditions of Theorem \ref{Thm Rate}, for $\phi\in\mathcal{C}_{\ast}^{2}$ and  $x\in\widehat{E}_{n}$, one has  
		\begin{align}
			\label{bound R_D}\vert R_{D}^{\phi,\alpha}(x)\vert\lesssim& (1+\vert x\vert)   \left\{\begin{array}{l}
				\Vert\phi^{\prime}\Vert_{\infty}[n^{-1/\alpha}+\omega_{n}^{\mu,\theta}+\epsilon]+\Vert\phi^{\prime\prime}\Vert_{\infty}n^{-1/\alpha},\  \alpha\in(0,1),\\
				\Vert\phi^{\prime}\Vert_{\infty}\left[n^{-1}\log n +\omega_{n}^{\mu}\log n+\omega_{n}^{\mu,\theta}+\epsilon\right],\ \alpha=1,\\
				\Vert\phi^{\prime}\Vert_{\infty}[n^{-1/\alpha}+\omega_{n}^{\mu}n^{1-1/\alpha}+\omega_{n}^{\mu,\theta}+\epsilon],   \alpha\in(1,2), \gamma=\alpha^{-1}, \\
				\Vert\phi^{\prime}\Vert_{\infty}[n^{1-1/\alpha +\gamma(1-\alpha)}+\omega_{n}^{\mu}n^{1-1/\alpha}+\omega_{n}^{\mu,\theta}+\epsilon],  \alpha\in(1,2),\gamma>\alpha^{-1},
			\end{array}\right. 
		\end{align}
		\begin{align} 
			\label{bound R_N}\vert R_{N}^{\phi,\alpha}(x)\vert\lesssim&\left\{\begin{array}{ll}
				\Vert\phi^{\prime}\Vert_{\infty} n^{ \max\{-1, 1-1/\alpha \}},&\alpha\in(0,1),\\
				\Vert\phi^{\prime\prime}\Vert_{\infty}n^{-1}\log n,&\alpha=1,\\
				\Vert\phi^{\prime\prime}\Vert_{\infty} n^{1-2/\alpha},&\alpha\in(1,2), \gamma=\alpha^{-1}, \\
				\Vert\phi^{\prime}\Vert_{\infty}n^{1-1/\alpha+\gamma(1-\alpha)}+\Vert\phi^{\prime\prime}\Vert_{\infty} n^{1-2/\alpha}&\alpha\in(1,2), \gamma>\alpha^{-1},
			\end{array}\right.\\ 
			\label{bound R_O}\vert R_{O}^{\phi,\alpha}(x)\vert\lesssim&(1+\vert x\vert) \Vert\phi^{\prime\prime}\Vert_{\infty} \cdot \left\{\begin{array}{ll} 
				n^{-1}\log n,&\alpha=1,\\
				n^{1-2/\alpha},&\alpha\in(1,2),
			\end{array}\right.\\ 
			\label{bound R_M}\vert R_{M}^{\phi,\alpha}(x)\vert\lesssim& \Vert\phi^{\prime}\Vert_{\infty}\epsilon,\quad \alpha \in (0,2),
		\end{align}
		where  $\omega_{n}^{\mu,\theta}$ is defined in \eqref{def omega_n^mu}.
	\end{lemma}	
 
	\begin{proof}
    We derive the bounds respectively.  
		 Note that under Assumption \ref{Asp Conv}, one has $\vert b_{n}(x)\vert+\vert b(x)\vert\lesssim\vert x\vert$, which implies\begin{align*}
		 	\vert\widehat{F}_{n}(x)\vert+\vert \widehat{F}(x)\vert\lesssim&(1+\vert x\vert ),\\
		 	\vert\widehat{F}_n(x)-F(x)\vert\lesssim&\vert\mathcal{R}_{n,\alpha}\mu_{n}-\mathcal{R}_{\alpha}\mu\vert+ \omega_{n}^{\mu,\theta} \vert x\vert.
		 \end{align*}  
		
		 \underline{(i) Proof of \eqref{bound R_D}}: Recall the definitions \eqref{def hat F_n}, \eqref{def F(x)}, and \eqref{def F_epsilon}. For $\alpha\in(0,1)$, note that 
         \begin{align*}
             \left\vert [\phi(x-n^{-1/\alpha})-\phi(x)]n^{1/\alpha}+\phi^{\prime}(x)\right\vert\lesssim\Vert\phi^{\prime\prime}\Vert_{\infty} n^{-1/\alpha},
         \end{align*}
          by \eqref{bound |R_n,alpha-R_alpha|} and \eqref{bound |F_eps-F|,F',|F''|} one has 
		\begin{align*}
			\vert R_{D}^{\phi,\alpha}(x)\vert \lesssim& \Vert\phi^{\prime\prime}\Vert_{\infty}\vert\widehat{F}_{n}(x)\vert n^{-1/\alpha}+\Vert\phi^{\prime}\Vert_{\infty}\left(\vert\widehat{F}_n(x)-F(x)\vert +\left\vert F(x)-F_{\epsilon}(x)\right\vert\right)\\
			\lesssim&(1+\vert x\vert)\Vert\phi^{\prime\prime}\Vert_{\infty}n^{-1/\alpha}+(1+\vert x\vert)\Vert\phi^{\prime}\Vert_{\infty}[\vert\mathcal{R}_{n,\alpha}\mu_{n}-\mathcal{R}_{\alpha}\mu\vert+\omega_{n}^{\mu,\theta}+\epsilon].
		\end{align*}
		For $\alpha\in[1,2)$, one has \begin{align*}
			\vert R_{D}^{\phi,\alpha}(x)\vert
			&\le  \left\Vert \phi^{\prime} \right\Vert_{\infty} (\vert\widehat{F}_n(x)-F(x)\vert+\vert F(x)-F_{\epsilon}(x)\vert) \\
			&\lesssim \left\Vert \phi^{\prime} \right\Vert_{\infty}[\vert \mathcal{R}_{n,\alpha}\mu_{n}-\mathcal{R}_{\alpha}\mu\vert+\omega_{n}^{\mu,\theta}\vert x \vert + \epsilon].
		\end{align*}
		Then use \eqref{bound |R_n,alpha-R_alpha|}.
		
		 \underline{(ii) Proof of \eqref{bound R_O}}: By \eqref{bound psi_x(z)} and Assumption \ref{Asp Conv}, for all $\alpha\in[1,2)$, one has \begin{align*} 
			\vert R_{O}^{\phi,\alpha}(x)\vert=&\left\vert\psi_{x}(-n^{-1/\alpha})[N_{\alpha}^{n}\mu_{n}-n^{1/\alpha}b_{n}(x)]\right\vert\\
			\le&\Vert\phi^{\prime\prime}\Vert_{\infty} n^{-2/\alpha} 
			(N_{\alpha}^{n}+n^{1/\alpha}\vert x \vert),
		\end{align*}  
		Then use definition \eqref{def f_alpha(n)}.
	  
	  	\underline{(iii) Proof of \eqref{bound R_M}}: Use \eqref{bound |F_eps-F|,F',|F''|}.
	  	
		\underline{(iv) Proof of \eqref{bound R_N}}: By adding an intermediate integral whose upper bound matches the sum, one can write
		\begin{align*}
			R_{N}^{\phi,\alpha}(x)\eqqcolon I_{\alpha,n}^{(1)}+I_{\alpha,n}^{(2)},
		\end{align*}
		with
		\begin{align} 
			I_{\alpha,n}^{(1)}\coloneqq&C_{n,\alpha}\sum_{k=0}^{g_{\alpha}(n)-1}\int_{kn^{-1/\alpha}}^{(k+1)n^{-1/\alpha}}\mathcal{K}_{x,k}^{\alpha}(z)\dd z,\\
			I_{\alpha,n}^{(2)}\coloneqq&\left\{\begin{array}{ll}
				C_{n,\alpha}\int_{0}^{u_{n}^{\alpha}(1/\alpha)}\Phi_{x}^{\alpha}(z)\dd z-\mathcal{L}^{\alpha}\phi(x),&\alpha\in(0,1),\\
				C_{n,\alpha}\int_{0}^{u_{n}^{\alpha}(\gamma)}\Psi_{x}^{\alpha}(z)\dd z-\mathcal{L}^{\alpha}\phi(x),&\alpha\in[1,2),
			\end{array}\right.
		\end{align}
		where  $\mathcal{K}_{x,k}^{\alpha}(z)$ is defined as\begin{align*}
			\mathcal{K}_{x,k}^{\alpha}(z)\coloneqq\left\{\begin{array}{ll}
				\Phi_{x}^{\alpha}((k+1)n^{-1/\alpha})-\Phi_{x}^{\alpha}(z),&\alpha\in(0,1),\\
				\Psi_{x}^{\alpha}((k+1)n^{-1/\alpha})-\Psi_{x}^{\alpha}(z),&\alpha\in[1,2),
			\end{array}\right.
		\end{align*} 
		where $u_{n}^{\alpha}(\gamma)$ is defined in \eqref{def u_n^alpha gamma}, $\gamma=1/\alpha$ for $\alpha\in(0,1]$ and $\gamma\ge1/\alpha$ for $\alpha\in(1,2)$. 
		
		We estimate $\mathcal{K}_{x,k}^{\alpha}(z)$ first. For $k=0$, by \eqref{bound Phi_x(z) 0th order} and \eqref{bound Psi_x(z) 0th order},  
		\begin{align*}
			\left\vert\int_{0}^{n^{-1/\alpha}}\mathcal{K}_{x,k}^{\alpha}(z)\dd z\right\vert\lesssim\left\{\begin{array}{ll}
				\Vert\phi^{\prime}\Vert_{\infty}n^{1-1/\alpha},&\alpha\in(0,1),\\ 
				\Vert\phi^{\prime\prime}\Vert_{\infty}n^{1-2/\alpha},&\alpha\in[1,2).
			\end{array}\right.
		\end{align*}
		For $k\ge 1$ and $z\in[kn^{-1/\alpha},(k+1)n^{-1/\alpha}]$, by the mean value theorem, one has\begin{align*}
			\vert \mathcal{K}_{x,k}^{\alpha}(z)\vert\lesssim&n^{-1/\alpha}\cdot\left\{\begin{array}{ll}
				\sup_{r\in[kn^{-1/\alpha},(k+1)n^{-1/\alpha}]}\vert(\Phi_{x}^{\alpha})^{\prime}(r)\vert,&\alpha\in(0,1),\\
				\sup_{r\in[kn^{-1/\alpha},(k+1)n^{-1/\alpha}]}\vert(\Psi_{x}^{\alpha})^{\prime}(r)\vert,&\alpha\in[1,2),
			\end{array}\right. 
		\end{align*}
        which, combining \eqref{bound Phi_x(z) 1st order} and \eqref{bound Psi_x(z) 1st order}, implies that 
        \begin{align*}
            \vert \mathcal{K}_{x,k}^{\alpha}(z)\vert\lesssim\left\{\begin{array}{ll}
				\Vert\phi^{\prime}\Vert_{\infty}nk^{-(1+\alpha)},&\alpha\in(0,1),\\
				\Vert\phi^{\prime\prime}\Vert_{\infty}n^{1-1/\alpha}k^{-\alpha},&\alpha\in[1,2).
			\end{array}\right.
        \end{align*}
        
		Since $\{k^{-(1+\alpha)}\}_{k\ge 1}$ for $\alpha\in(0,1)$ and $\{k^{-\alpha}\}_{k\ge 1}$ for $\alpha\in(1,2)$ are summable, $\sum_{k=1}^{n-1}k^{-1}\le1+\log(n-1)$. For $k\ge 1$, we obtain\begin{align*}
			\left\vert \sum_{k=1}^{g_{\alpha}(n)-1}\int_{kn^{-1/\alpha}}^{(k+1)n^{-1/\alpha}}\mathcal{K}_{x,k}^{\alpha}(z)\dd z\right\vert\lesssim\left\{\begin{array}{ll}
				n^{1-1/\alpha}\Vert\phi^{\prime}\Vert_{\infty},&\alpha\in(0,1),\\
				n^{-1}\log n\Vert\phi^{\prime\prime}\Vert_{\infty}&\alpha=1,\\
				n^{1-2/\alpha}\Vert\phi^{\prime\prime}\Vert_{\infty},&\alpha\in(1,2),
			\end{array}\right. 
		\end{align*}
		which implies\begin{align}\label{bound I_alp^1(n)}
			\vert I_{\alpha,n}^{(1)}\vert\lesssim\left\{\begin{array}{ll}
				n^{1-1/\alpha}\Vert\phi^{\prime}\Vert_{\infty},&\alpha\in(0,1),\\
				n^{-1}\log n\Vert\phi^{\prime\prime}\Vert_{\infty},&\alpha=1,\\
				n^{1-2/\alpha}\Vert\phi^{\prime\prime}\Vert_{\infty},&\alpha\in(1,2).
			\end{array}\right. 
		\end{align}
		
		For bounding $I_{\alpha,n}^{(2)}$, we discuss by the values of $\alpha$ and $\gamma$. 

        For $\alpha\in(0,1)$, by \eqref{bound |C_infty,alpha-C_n,alpha|}, \eqref{bound Phi_x(z) 0th order}, and  \eqref{bound 1-(u_n 1/alpha)^t} with $\iota=1-\alpha$
        \begin{align*}
            \vert I _{\alpha,n}^{(2)} \vert\lesssim&\vert C_{n,\alpha}-C_{\infty,\alpha}\vert\left\vert\int_{0}^{u_{n}^{\alpha}(1/\alpha)}\Phi_{x}^{\alpha}(z)\dd z\right\vert+\left\vert\int_{u_{n}^{\alpha}(1/\alpha)}^{1}\Phi_{x}^{\alpha}(z)\dd z\right\vert\\
            \lesssim&\Vert\phi^{\prime}\Vert_{\infty}n^{-1}+\Vert\phi^{\prime}\Vert_{\infty}n^{-1/\alpha}\lesssim\Vert \phi^{\prime}\Vert_{\infty}n^{-1}.
        \end{align*}
        
        For $\alpha=1$, \eqref{bound Psi_x(z) 0th order} and \eqref{bound |C_infty,alpha-C_n,alpha|} give \begin{align*}
			\vert I_{1,n}^{(2)}\vert=\left\vert [C_{n,1}-C_{\infty,1}]\int_{0}^{1}\Psi_{x}^{1}(z)\dd z \right\vert\lesssim n^{-1}\Vert\phi^{\prime\prime}\Vert_{\infty}.
		\end{align*}
        
        For $\alpha\in(1,2)$ with $\gamma=1/\alpha$, by \eqref{bound Psi_x(z) 0th order}, \eqref{bound |C_infty,alpha-C_n,alpha|}, and \eqref{bound 1-(u_n 1/alpha)^t} with $\iota=2-\alpha$,
        \begin{align*}
            \vert I _{\alpha,n}^{(2)} \vert\lesssim&\vert C_{n,\alpha}-C_{\infty,\alpha}\vert\left\vert\int_{0}^{u_{n}^{\alpha}(1/\alpha)}\Psi_{x}^{\alpha}(z)\dd z\right\vert+\left\vert\int_{u_{n}^{\alpha}(1/\alpha)}^{1}\Psi_{x}^{\alpha}(z)\dd z\right\vert\\
            \lesssim&\Vert\phi^{\prime\prime}\Vert_{\infty}n^{-1}(u_{n}^{\alpha}(1/\alpha))^{2-\alpha}+\Vert\phi^{\prime\prime}\Vert_{\infty}[1-(u_{n}^{\alpha}(1/\alpha))^{2-\alpha}]\lesssim\Vert\phi^{\prime\prime}\Vert_{\infty}  n^{-1/\alpha}.
        \end{align*}
        
         For $\alpha\in(1,2)$ with $\gamma>1/\alpha$, by  \eqref{bound Psi_x(z) 1st order},  \eqref{bound Psi_x(z) 0th order}, and \eqref{bound |C_infty,alpha-C_n,alpha|}, one has \begin{align*}
			\vert I _{\alpha,n}^{(2)} \vert \lesssim& \left\vert C_{n,\alpha}-C_{\infty,\alpha}\right\vert\left[\Vert\phi^{\prime\prime}\Vert_{\infty}\int_{0}^{1}z^{1-\alpha}\dd z+\Vert\phi^{\prime}\Vert_{\infty}\int_{1}^{\infty}z^{-\alpha}\dd z\right]+\Vert\phi^{\prime}\Vert_{\infty}\int_{u_{n}^{\alpha}(\gamma)}^{\infty}z^{-\alpha}\dd z\\
			\lesssim&(\Vert\phi^{\prime\prime}\Vert_{\infty}+\Vert\phi^{\prime}\Vert_{\infty})n^{-\alpha\gamma}+\Vert\phi^{\prime}\Vert_{\infty}n^{1-1/\alpha+\gamma(1-\alpha)}.
		\end{align*}
         
		We arrive at \begin{align}
			\label{bound I_alp^2(n)}
			\vert I_{\alpha,n}^{(2)}\vert\lesssim\left\{\begin{array}{ll}
				n^{-1}\Vert\phi^{\prime}\Vert_{\infty},&\alpha\in(0,1),\\
				n^{-1}\Vert\phi^{\prime\prime}\Vert_{\infty},&\alpha=1,\\
				n^{-1/\alpha}\Vert\phi^{\prime\prime}\Vert_{\infty},&\alpha\in(1,2),\gamma=1/\alpha,\\
				(\Vert\phi^{\prime\prime}\Vert_{\infty}+\Vert\phi^{\prime}\Vert_{\infty})n^{-\alpha\gamma}+\Vert\phi^{\prime}\Vert_{\infty}n^{1-1/\alpha+\gamma(1-\alpha)},&\alpha\in(1,2),\gamma>1/\alpha.
			\end{array}\right. 
		\end{align}
		Combining \eqref{bound I_alp^1(n)} and \eqref{bound I_alp^2(n)}, one arrives at \eqref{bound R_N}. 
	\end{proof} 
	\subsection{Proof of Proposition \ref{Prop CompGenerator}}
	
		\begin{proof}[Proof of Proposition \ref{Prop CompGenerator}]
		\eqref{bound (A-A_eps) Q_s^eps} follows immediately from \eqref{decompose (A-A_eps)} and \eqref{bound |F_eps-F|,F',|F''|}. For \eqref{bound (A_n-A_eps) Q_s^eps}, note by \eqref{decompose (A_n-A_eps)} that\begin{align*}
			(\mathcal{A}_{n}-\mathcal{A}_{\epsilon})Q_{s}^{\epsilon}h_{\varepsilon}(x)=R_{D}^{Q_{s}^{\epsilon}h_{\varepsilon},\alpha}(x)+R_{N}^{Q_{s}^{\epsilon}h_{\varepsilon},\alpha}(x)+R_{O}^{Q_{s}^{\epsilon}h_{\varepsilon},\alpha}(x),
		\end{align*}
		which can be bounded by Lemma \ref{Lem CompGen}. 
				
		Lemma \ref{Lem CompGen} gives that \begin{align*}
			\vert R_{O}^{Q_{s}^{\epsilon}h_{\varepsilon}}(x)\vert\le (1+\vert x\vert )\left\Vert\frac{\dd^{2}}{\dd x^{2}}Q_{s}^{\epsilon}h_{\varepsilon}\right\Vert_{\infty}\cdot\left\{\begin{array}{ll} 
				n^{-1}\log n,&\alpha=1,\\
				n^{1-2/\alpha},&\alpha\in(1,2).
			\end{array}\right.
		\end{align*}
		By Lemma \ref{Lem GradEstim}, one has \begin{align*}
			\vert R_{O}^{Q_{s}^{\epsilon}h_{\varepsilon}}(x)\vert\lesssim&e^{-K_{0}s}(1+\vert x\vert)[\epsilon^{-1}\Vert h_{\varepsilon}^{\prime}\Vert_{\infty}+\Vert h_{\varepsilon}^{\prime\prime}\Vert_{\infty} ]\cdot \left\{\begin{array}{ll} 
				n^{-1}\log n,&\alpha=1,\\
				n^{1-2/\alpha},&\alpha\in(1,2).
			\end{array}\right.
		\end{align*}
		Bounding $\vert R_{D}^{Q_{s}^{\epsilon}h_{\varepsilon}}(x)\vert$ and   $\vert R_{N}^{Q_{s}^{\epsilon}h_{\varepsilon}}(x)\vert$ by the same argument, using \eqref{bound |h_epsilon-h|} one arrives at \begin{align*}
			(\mathcal{A}_{n}-\mathcal{A}_{\epsilon})Q_{s}^{\epsilon}h_{\varepsilon}(x)\lesssim (1+\vert x\vert )e^{-K_{0}s}r_{\alpha,n}^{\epsilon,\varepsilon} ,
		\end{align*}
		where
		\begin{align*}
			r_{\alpha,n}^{\epsilon,\varepsilon}=\left\{\begin{array}{ll}
				\epsilon+[\epsilon^{-1}+\varepsilon^{-1}]n^{-1/\alpha}+n^{\max\{-1,1-1/\alpha\}}+n^{-1/\alpha}+\omega_{n}^{\mu,\theta},&\alpha\in(0,1),\\
				\epsilon+[\epsilon^{-1}+\varepsilon^{-1}]n^{-1}\log n+n^{-1}\log n+\omega_{n}^{\mu}\log n+\omega_{n}^{\mu,\theta},&\alpha=1,\\
				\epsilon+[\epsilon^{-1}+\varepsilon^{-1}]n^{1-2/\alpha}+n^{-1/\alpha}+\omega_{n}^{\mu}n^{1-1/\alpha}+\omega_{n}^{\mu,\theta},&\alpha\in(1,2),\gamma=\alpha^{-1},\\
				\epsilon+[\epsilon^{-1}+\varepsilon^{-1}]n^{1-2/\alpha}+n^{1-1/\alpha+\gamma(1-\alpha)}+\omega_{n}^{\mu}n^{1-1/\alpha}+\omega_{n}^{\mu,\theta},&\alpha\in(1,2),\gamma>\alpha^{-1}.
			\end{array}\right.
		\end{align*}
		
		To get the optimal rate,  it is sufficient to balance $\epsilon$ and $\epsilon^{-1}$. Taking $\varepsilon=\epsilon$ as in \eqref{optimal eps}, the optimal rate \eqref{def r_alpha n} attains and the estimate \eqref{bound (A_n-A_eps) Q_s^eps} follows.
	\end{proof}

\section{Concluding remarks} 
We have introduced a new way to model heavy-tailed arrivals in large-scale parallel-server queues whose queueing dynamics is a Markov process. We have developed novel methods to establish the finite-horizon and steady-state approximations of the queue-length process in the modified Halfin--Whitt regime. Both the modeling and analytical approaches can be further developed for various extensions. 

From the modeling perspective, we have focused on exponential service and patience times, it will be interesting to consider non-exponential distributions for service and abandonment. The present work considers only the first-come first-served discipline and the Halfin--Whitt regime; it will be interesting to study large-scale parallel-server queues under other service disciplines such as joining the shortest queue with the heavy-tailed batch arrivals, and/or under other many-server asymptotic regimes (such as efficiency-driven regime and non-degenerate slow-down regime). This work focuses on heavy-tailed phenomenon in the arrival processes; however, service times may also be heavy-tailed, so it will be worth investigating the asymptotic behaviors for multi-server queues with both heavy-tailed batch arrivals and heavy-tailed service times. 

From the technical perspective, the approach using the Duhamel principle turns out to be particularly useful for Markov processes, even with heavy-tailed characteristics. However, as already mentioned, the analysis in this paper does not give us the steady-state approximations in the case without reneging. This is merely due to  technical limitations, for which we believe  that the technique could be further developed to resolve the difficulties. 
On the other hand, other methods might be required in order to establish the asymptotic steady-state approximations in the various extensions discussed above, particularly, the non-Markovian models and heavy-tailed service times.   

Finally, we have applied our model and results to a meaningful practical problem in Google cloud computing. It will be worth investigating how the model and its extensions could be useful in other applications such as AI/ML training models, large-scale cloud-based service systems, and healthcare  operations management.   
     
	\appendix
	\section{Continuity of dynamics: Proof of Lemma \ref{Lem Continuity} }\label{Sec Proof Lem Cont} 
	Here we prove Lemma \ref{Lem Continuity}. Recall that $\vert \mathcal{R}_{n,\alpha}\mu_{n}-\mathcal{R}_{\alpha}\mu\vert\to 0$ as $n\to\infty$, and that Lemma \ref{Lem R_n,aph-R_alp} offers quantitative bounds.
	 
	\begin{proof}[Proof of Lemma \ref{Lem Continuity}]
		Here we only prove $x_{n}\to x$ in $(D[0,T],J_{1})$, and $y_{n}\to y$ can  be proved similarly. Since $w_{n}\to w$ in $(D[0,T],J_{1})$, there exists an increasing absolutely continuous  homeomorphism $\varrho_{n}$  on $[0,T]$,  such that \begin{align}\label{lim rho_n'to 1}
			\Vert\varrho_{n}-\varrho\Vert_{T}\to 0,\quad \Vert w_{n}-w\circ\varrho_{n}\Vert_{T}\to 0,\quad\Vert\varrho_{n}^{\prime}-1\Vert_{T}\to 0,
		\end{align}
		where $\Vert x\Vert_{T}=\sup_{t\le T}\vert x(t)\vert$ denotes the uniform norm on $[0,T]$    and $\varrho$ is the identity function in $D$; see \cite[Page 122-129]{Bil99} for more details. It follows from \eqref{def IntEquPrelim} and \eqref{def IntEqu} that     	
		\begin{align*}
			&\vert 	x(\varrho_{n}(t))-	x_{n}(t)\vert\\
			\le&\vert\xi_{n}-\xi\vert+\vert w_{n}(t)-w(\varrho_{n}(t))\vert+\left\vert\int_{0}^{t}\widehat{F}_{n}(x_{n}(s))\dd s-\int_{0}^{\varrho_{n}(t)}F(x(s))\dd s\right\vert\\
			=&\vert\xi_{n}-\xi\vert+\vert w_{n}(t)-w(\varrho_{n}(t))\vert+\left\vert\int_{0}^{t}\widehat{F}_{n}(x_{n}(s))\dd s-\int_{0}^{t}F(x(\varrho_{n}(s)))\varrho_{n}^{\prime}(s)\dd s\right\vert,
		\end{align*}
		where \begin{align*}
			&\left\vert\int_{0}^{t}\widehat{F}_{n}(x_{n}(s))\dd s-\int_{0}^{t}F(x(\varrho_{n}(s)))\varrho_{n}^{\prime}(s)\dd s\right\vert\\
			\le&\left\vert\int_{0}^{t}[\widehat{F}_{n}(x_{n}(s))-F(x(\varrho_{n}(s)))]\dd s\right\vert+\left\vert\int_{0}^{t}F(x(\varrho_{n}(s)))[\varrho_{n}^{\prime}(s)-1]\dd s\right\vert.
		\end{align*} 
		
		The estimate
		\begin{align*}
			&\left\vert\int_{0}^{t}[\widehat{F}_{n}(x_{n}(s))-F(x(\varrho_{n}(s)))]\dd s\right\vert\\
			\le&\left\vert\int_{0}^{t}[\widehat{F}_{n}(x_{n}(s))-F(x_{n}(s))]\dd s\right\vert+\left\vert\int_{0}^{t}[F(x_{n}(s))-F(x(\varrho_{n}(s)))]\dd s\right\vert\\
			\le&  T\vert \mathcal{R}_{n,\alpha}\mu_{n}- \mathcal{R}_{\alpha}\mu\vert  +\omega_{n}^{\mu,\theta}T \Vert x_{n}\Vert_{T}+L_{b}\int_{0}^{t}\vert x(\varrho_{n}(s))-x_{n}(s)\vert\dd s,
		\end{align*}
		motivates us to bound $\Vert x_{n}\Vert_{T}$. To this end, note that \begin{align*}
			\vert x_{n}(t)\vert\le& \vert\xi_{n}\vert+\vert w_{n}(t)\vert+\left\vert\int_{0}^{t}\widehat{F}_{n}(x_{n}(s))\dd s\right\vert\\
			\le&\sup_{n\ge2}\vert\xi_{n}\vert+\sup_{n\ge2}\Vert w_{n}\Vert_{T}+\int_{0}^{t}L(1+\vert x_{n}(s)\vert)\dd s
		\end{align*} 
		for some $L>0$ independent of $n$, where $\sup_{n\ge2}\vert\xi_{n}\vert+\sup_{n\ge2}\Vert w_{n}\Vert_{T}<\infty$ by convergence, so Gr\"{o}nwall inequality gives 
		\begin{align*}
			\Vert x_{n} \Vert_{T}\le (\sup_{n\ge2}\vert\xi_{n}\vert+\sup_{n\ge2}\Vert w_{n}\Vert_{T}+LT)e^{LT}\eqqcolon M,
		\end{align*}
		yielding that \begin{align*}
			\sup_{n\ge2}\Vert x_{n}\Vert_{T}\le M<\infty.
		\end{align*}
		Similarly, one has $\Vert x\Vert_{T}\eqqcolon M<\infty$ and  \begin{align*}
			\left\vert\int_{0}^{t}F(x(\varrho_{n}(s)))[\varrho_{n}^{\prime}(s)-1]\dd s\right\vert\le L(1+\Vert x\Vert_{T})\Vert \varrho_{n}^{\prime}-1\Vert_{T}.
		\end{align*}
		By Assumption \ref{Asp Conv}, \eqref{lim R_n,alp to R_alp} and \eqref{lim rho_n'to 1}, one may choose $n_{0}$ large enough and $n\ge n_{0}$, such that $\Vert \varrho_{n}^{\prime}-1\Vert_{T}<\delta/3$, $T(\vert \mathcal{R}_{n,\alpha}\mu_{n}- \mathcal{R}_{\alpha}\mu\vert+\omega_{n}^{\mu,\theta}M)<\delta/3$,  $\vert\xi_{n}-\xi\vert+\sup_{t\le T}\vert w_{n}(t)-w(\varrho_{n}(t))\vert<\delta/3$, one has 
		\begin{align*}
			\vert 	x(\varrho_{n}(t))-	x_{n}(t)\vert\le \delta+L_{b}\int_{0}^{t}\vert 	x(\varrho_{n}(s))-	x_{n}(s)\vert\dd s.
		\end{align*}
		 Gr\"{o}nwall's inequality gives that \begin{align*}
			\vert 	x(\varrho_{n}(t))-	x_{n}(t)\vert\le\delta e^{L_{b}t},\quad\forall t\in[0,T].
		\end{align*}
		For arbitrarily $\varepsilon_{1}>0$, one can choose $\delta<\varepsilon_{1} e^{-L_{b}T}$ to get \begin{align*}
			\Vert x\circ\varrho_{n}-x_{n}\Vert_{T}\le \varepsilon_{1},\quad n\ge n_{0}.
		\end{align*}
	\end{proof}  
	\section{Mollification and gradient estimates}\label{Sec Proof Lem GradEstim} 
	\subsection{An example of mollification}\label{SubsecMollif}
	 It is easy to verify that all the conditions in \eqref{conditions kappa_eps} are satisfied by the following example of $\kappa_{\epsilon}$:\begin{align*}
		\kappa_{\epsilon}(x)\coloneqq\left\{\begin{array}{ll}
			0,&x<-\epsilon,\\
			\frac{3}{16}\epsilon-\frac{x^{4}}{16\epsilon^{3}}+\frac{3x^{2}}{8\epsilon}+\frac{x}{2},&-\epsilon\le x\le \epsilon,\\
			x,&x>\epsilon.
		\end{array}\right.
	\end{align*}  
 	\subsection{Gradient estimates via gradient flows}\label{Subsec ProofLem GradEstim}
	We introduce the gradient flows for $Y_{\epsilon}^{x}$ determined by SDE \eqref{def SDE mollified}, whose drift $F_{\epsilon}\in\mathcal{C}^{2}$. The gradient flows for $Y_{\epsilon}^{x}$ are defined as\begin{align*}
		\frac{\dd}{\dd x}Y_{\epsilon}^{x}(t)\coloneqq\lim_{\delta\downarrow0}\delta^{-1}[Y_{\epsilon}^{x+\delta}-Y_{\epsilon}^{x}(t)],
	\end{align*} which can be characterized by the following linear equation:  \begin{align}\label{def grad flow dynamic 1st order}
		\frac{\dd}{\dd t}\left(\frac{\dd}{\dd x}Y_{\epsilon}^{x}(t)\right)=F_{\epsilon}^{\prime}(Y_{\epsilon}^{x}(t))\left(\frac{\dd}{\dd x}Y_{\epsilon}^{x}(t)\right),\quad  \frac{\dd}{\dd x}Y_{\epsilon}^{x}(0)=1.
	\end{align} 
	Let \begin{align*}
		J_{s,t}^{\epsilon}(x)\coloneqq\exp\left(\int_{s}^{t}F_{\epsilon}^{\prime}(Y_{\epsilon}^{x}(r))\dd r\right).
	\end{align*}
	The solution of \eqref{def grad flow dynamic 1st order} can be written as \begin{align}\label{def grad flow via J notation}
		\frac{\dd}{\dd x}Y_{\epsilon}^{x}(t)=J_{0,t}^{\epsilon}(x).
	\end{align}
	For its second-order counterpart, note that the product rule gives\begin{align*} 
		\frac{\dd}{\dd t}\left(\frac{\dd^{2}}{\dd x^{2}}Y_{\epsilon}^{x}(t)\right)=F_{\epsilon}^{\prime\prime}(Y_{\epsilon}^{x}(t))\left(\frac{\dd}{\dd x}Y_{\epsilon}^{x}(t)\right)^{2}+F_{\epsilon}^{\prime}(Y_{\epsilon}^{x}(t))\left(\frac{\dd^{2}}{\dd x^{2}}Y_{\epsilon}^{x}(t)\right), \frac{\dd^2}{\dd x^2}Y_{\epsilon}^{x}(0)=0,
	\end{align*}
	whose solution is \begin{align}\label{def grad flow 2nd order solution}
		\frac{\dd^{2}}{\dd x^{2}}Y_{\epsilon}^{x}(t)=J^{\epsilon}_{0,t}(x)\int_{0}^{t}F_{\epsilon}^{\prime\prime}(Y_{\epsilon}^{x}(s))J^{\epsilon}_{0,s}(x)\dd s.
	\end{align} 
	
	\begin{lemma}\label{Lem DetermEstim}
		Let $Y_{\epsilon}^{x}$, $\epsilon\in(0,1)$ solve the SDEs \eqref{def SDE mollified}. Under   Assumption \ref{Asp Conv}, one has
		\begin{align*}
			\left\vert \frac{\dd}{\dd x}Y_{\epsilon}^{x}(t)\right\vert\le e^{-K_{0}t},\quad \left\vert \frac{\dd^{2}}{\dd x^{2}}Y_{\epsilon}^{x}(t)\right\vert\leq \frac{ \mu+\theta}{K_{0} \epsilon}e^{-K_{0}t},
		\end{align*}
        where $K_{0}$ is defined as in Lemma \ref{Lem F_epsilon}.
	\end{lemma} 
	
	\begin{proof}
		It follows from \eqref{def grad flow via J notation} and \eqref{bound |F_eps-F|,F',|F''|} that 
		\begin{align*}
			\left\vert \frac{\dd}{\dd x}Y_{\epsilon}^{x}(t) \right\vert =\left\vert J_{0,t}^{\epsilon}(x) \right\vert
			= \exp\left(\int_{0}^{t}F_{\epsilon}^{\prime}(Y_{\epsilon}^{x}(s))\dd s\right)  
			\le  e^{-K_{0}t}.
		\end{align*}
		By \eqref{def grad flow 2nd order solution}, it follows that
		\begin{align*}
			\left\vert \frac{\dd^{2}}{\dd x^{2}}Y_{\epsilon}^{x}(t) \right\vert =\left\vert J^{\epsilon}_{0,t}(x)\int_{0}^{t}F_{\epsilon}^{\prime\prime}(Y_{\epsilon}^{x}(s))J^{\epsilon}_{0,s}(x)\dd s \right\vert
			\le \frac{ \mu+\theta}{K_{0} \epsilon}e^{-K_{0}t}.
		\end{align*}  
	\end{proof}
	\begin{proof}[Proof of Lemma \ref{Lem GradEstim}]
		It follows from Lemma \ref{Lem DetermEstim} that 
		\begin{align*}
			\left\vert \frac{\dd}{\dd x}Q_{t}^{\epsilon} h (x)\right\vert
			=\left\vert \frac{\dd}{\dd x} \mathbb{E}  h (Y_{\epsilon}^{x}(t)) \right\vert
			=\left\vert  \mathbb{E}\left[ h ^{\prime}(Y_{\epsilon}^{x}(t)) \frac{\dd}{\dd x} Y_{\epsilon}^{x}(t)  \right] \right\vert
			\le 
			e^{-K_{0}t}\Vert h ^{\prime}\Vert_{\infty},
		\end{align*}
		and 
		\begin{align*}
			\left\vert \frac{\dd^{2}}{\dd x^{2}}Q_{t}^{\epsilon}h (x)\right\vert
			=& \left\vert  \mathbb{E}\left[   h ^{\prime\prime}(Y_{\epsilon}^{x}(t)) \left(\frac{\dd}{\dd x} Y_{\epsilon}^{x}(t)\right)^{2} 
			+h ^{\prime}(Y_{\epsilon}^{x}(t)) \frac{\dd^{2}}{\dd x^{2}} Y_{\epsilon}^{x}(t) \right]\right\vert  \\
			\le& e^{-K_{0}t}\left[\Vert  h ^{\prime\prime}\Vert_{\infty}+\frac{\mu+\theta}{K\epsilon}\Vert h ^{\prime}\Vert_{\infty}\right].
		\end{align*} 
	\end{proof}  
	\section{Proof of Lemmas in Section \ref{Sec Proof CompGenerator}}\label{Sec Proof NumLem}
	\subsection{Proof of Lemma \ref{Lem ker}}
	\begin{proof}[Proof of Lemma \ref{Lem ker}]
		Taylor's expansion gives\begin{align*}
			\psi_{x}(z)= \int_{0}^{1}\phi^{\prime}(x+rz)z\dd r-\int_{0}^{1}\phi^{\prime}(x)z\dd r=z^{2}\int_{0}^{1}\int_{0}^{1}\phi^{\prime\prime}(x+rsz)r\dd r\dd s,
		\end{align*}
		so \eqref{bound psi_x(z)} follows. The other bounds are obtained similarly.
	\end{proof}
		\subsection{Proof of Lemma \ref{Lem RateNum}}
	\begin{proof}[Proof of Lemma \ref{Lem RateNum}]
		Direct computation gives
		\begin{align*}
			\vert  C_{n,\alpha}-C_{\infty,\alpha}\vert \le&C_{n,\alpha}C_{\infty,\alpha} \left[\sum_{\ell=1}^{\infty}\frac{1}{\ell^{1+\alpha}} - \sum_{\ell=1}^{\lfloor n^{\gamma}\rfloor}\frac{1}{\ell^{1+\alpha}}\right]\le \sum_{\ell=\lfloor n^{\gamma}\rfloor+1}^{\infty}\frac{1}{\ell^{1+\alpha}}\\
			\le&\int_{\lfloor n^{\gamma}\rfloor}^{\infty}\frac{\dd x}{x^{1+\alpha}}=\frac{\lfloor n^{\gamma}\rfloor^{-\alpha}}{\alpha}\lesssim n^{-\alpha\gamma}.
		\end{align*} 
	\end{proof}
	\subsection{Proof of Lemma \ref{Lem R_n,aph-R_alp}}
	 \begin{proof}[Proof of Lemma \ref{Lem R_n,aph-R_alp}]
	 	By definition, \begin{align*}
	 		 \mathcal{R}_{n,\alpha}\mu_{n}-\mathcal{R}_{\alpha}\mu=\left\{\begin{array}{ll}
	 			\mu-u_{n}^{\alpha}(1/\alpha) \mu_{n}&\alpha\in(0,1),\\
	 			n^{-1/\alpha}\lfloor n\log n\rfloor(\rho_{n}-1)\mu_{n}-C_{\infty,1}\gamma_{\rm E},&\alpha=1,\\
	 			n^{1-1/\alpha}(\rho_{n}-1)\mu_{n}+\mathbf{1}_{\{\gamma=1/\alpha\}}C_{\infty,\alpha}/(\alpha-1),&\alpha\in(1,2).\\
	 		\end{array}\right.
	 	\end{align*}We discuss by the cases in $\alpha$. 
	 	
	 	\underline{The case $\alpha \in (0,1)$:} It follows from \eqref{bound 1-(u_n 1/alpha)^t} and Assumption \ref{Asp Conv} that
	 	\begin{align*}
	 		\vert\mathcal{R}_{n,\alpha}\mu_{n}-\mathcal{R}_{\alpha}\mu\vert\le& \vert u_{n}^{\alpha}(1/\alpha)-1\vert\mu+u_{n}^{\alpha}(1/\alpha)\omega_{n}^{\mu}\lesssim n^{-1/\alpha}+\omega_{n}^{\mu}.
	 	\end{align*}

	 	\underline{The case $\alpha=1$:} Note that $\left\vert \sum_{\ell=1}^{n} \ell^{-1}-\log n-\gamma_{\rm E}\right\vert\le n^{-1}$. Using \eqref{bound |C_infty,alpha-C_n,alpha|},  one has\begin{align*}
	 		&\vert\mathcal{R}_{n,\alpha}\mu_{n}-\mathcal{R}_{\alpha}\mu\vert=\left\vert C_{n,1}\sum_{\ell=1}^{n}\frac{1}{\ell}-\mu_{n}\frac{\lfloor n\log n\rfloor}{n}-C_{\infty,1}\gamma_{\rm E}\right\vert\\
	 		\le&C_{\infty,1}\left\vert \sum_{\ell=1}^{n}\frac{1}{\ell}-\log n-\gamma_{\rm E}\right\vert+\vert C_{n,1}-C_{\infty,1}\vert\sum_{\ell=1}^{n}\frac{1}{\ell}+\mu n^{-1}+ \omega_{n}^{\mu}\log n\\
	 		\lesssim& n^{-1}\log n+\omega_{n}^{\mu}\log n.
	 	\end{align*}

	 	\underline{The case $\alpha \in (1,2)$ with $\gamma=1/\alpha$:} Recall the definition of $\zeta(\alpha)$. Using integral bounds, one has \begin{align*}
	 		\frac{\left(\lfloor n^{1/\alpha}\rfloor+1\right)^{1-\alpha}}{\alpha-1}\le \sum_{\ell=\lfloor n^{1/\alpha}\rfloor+1}^{\infty}\frac{1}{\ell^{\alpha}}\le \frac{\left(\lfloor n^{1/\alpha}\rfloor\right)^{1-\alpha}}{\alpha-1}.
	 	\end{align*} 
	 	Multiplying $n^{1-1/\alpha}=(n^{1/\alpha})^{\alpha-1}$  yields \begin{align*}
	 		 \frac{1}{\alpha-1}\left(\frac{n^{1/\alpha}}{\lfloor n^{1/\alpha}\rfloor+1}\right)^{\alpha-1}\le n^{1-1/\alpha}\sum_{\ell=\lfloor n^{1/\alpha}\rfloor+1}^{\infty}\frac{1}{\ell^{\alpha}}\le \frac{1}{\alpha-1}\left(\frac{n^{1/\alpha}}{ \lfloor n^{1/\alpha}\rfloor}\right)^{\alpha-1}.
	 	\end{align*}
	 	Note by $\lfloor n^{1/\alpha}\rfloor\le n^{1/\alpha}\le \lfloor n^{1/\alpha}\rfloor +1$ that $n^{1/\alpha}/(\lfloor n^{1/\alpha}\rfloor +1)\le 1\le n^{1/\alpha}/\lfloor n^{1/\alpha}\rfloor$.  
        One has \begin{align*}
	 		&\left\vert n^{1-1/\alpha}\left(\zeta(\alpha)-\sum_{\ell=1}^{\lfloor n^{1/\alpha}\rfloor}\frac{1}{\ell^{\alpha}}\right)-\frac{1}{\alpha-1}\right\vert\\
	 		\le&\frac{1}{\alpha-1}\max\left\{1-\left(\frac{n^{1/\alpha}}{\lfloor n^{1/\alpha}\rfloor+1}\right)^{\alpha-1},\left(\frac{n^{1/\alpha}}{\lfloor n^{1/\alpha}\rfloor}\right)^{\alpha-1}-1\right\}\\
	 		\le&\frac{1}{\alpha-1}\max\left\{1-\left(1-\frac{1}{\lfloor n^{1/\alpha}\rfloor+1}\right)^{\alpha-1},\left(1+\frac{1}{\lfloor n^{1/\alpha}\rfloor}\right)^{\alpha-1}-1\right\}\\
	 		\le&\frac{1}{\alpha-1}\max\left\{(\lfloor n^{1/\alpha}\rfloor+1)^{-1},(\lfloor n^{1/\alpha}\rfloor)^{-1}\right\}\lesssim n^{-1/\alpha},
	 	\end{align*}
	 	where the third inequality follows from the Bernoulli inequality \cite[9.25 (b)]{SS18}: $(1+x)^{p}<1+px$ for non-zero $x>-1$ and $p\in(0,1)$, and the inequality $y^{p}\ge y$ for $y,p\in(0,1)$  with $x=(\lfloor n^{1/\alpha}\rfloor)^{-1}$, $y=1-1/(\lfloor n^{1/\alpha}\rfloor+1)$, and $p=\alpha-1$. Then, it follows from \eqref{bound |C_infty,alpha-C_n,alpha|} that 
	 	\begin{align*}
	 		\vert\mathcal{R}_{n,\alpha}\mu_{n}-\mathcal{R}_{\alpha}\mu\vert \le&\vert C_{n,\alpha}-C_{\infty,\alpha}\vert n^{1-1/\alpha} \sum_{\ell=1}^{\lfloor n^{\gamma}\rfloor}\frac{1}{\ell^{\alpha}} +n^{1-1/\alpha} \omega_{n}^{\mu}  \\
	 		&+ C_{\infty,\alpha}\left\vert n^{1-1/\alpha}\left(\zeta(\alpha)-\sum_{\ell=1}^{\lfloor n^{1/\alpha}\rfloor}\frac{1}{\ell^{\alpha}}\right)-\frac{1}{\alpha-1}\right\vert\\
	 		\lesssim& n^{-1/\alpha}+n^{1-1/\alpha}\omega_{n}^{\mu}.
	 	\end{align*}

	 	\underline{The case $\alpha \in (1,2)$ with $\gamma>1/\alpha$:}  The integral bound reads as
	 	\begin{align*}
	 		n^{1-1/\alpha}\sum_{\ell=\lfloor n^{\gamma}\rfloor+1}^{\infty}\frac{1}{\ell^{\alpha}} \le n^{1-1/\alpha}\int_{\lfloor n^{\gamma}\rfloor}^{\infty}\frac{\dd x}{x^{\alpha}}\lesssim n^{1-1/\alpha+\gamma(1-\alpha)},
	 	\end{align*}
	 	which implies that 
	 	\begin{align*}
	 		\vert \mathcal{R}_{n,\alpha}\mu_{n}\vert \le& n^{1-1/\alpha}\omega_{n}^{\mu}+n^{1-1/\alpha}\vert C_{n,\alpha}-C_{\infty,\alpha}\vert\sum_{\ell=1}^{\lfloor n^{\gamma}\rfloor}\frac{1}{\ell^{\alpha}}+C_{\infty,\alpha}n^{1-1/\alpha} \sum_{\ell=\lfloor n^{\gamma}\rfloor+1}^{\infty}\frac{1}{\ell^{\alpha}}  \\
	 		\lesssim&n^{1-1/\alpha+\gamma(1-\alpha)}+n^{1-1/\alpha}\omega_{n}^{\mu}.
	 	\end{align*}
	 \end{proof}

 	\subsection*{Claim}
 	The real-world example in Section \ref{Subsec Example} was found and organized with the help of generative AI tools.
 	
	\bibliographystyle{plain}
	\bibliography{ref}
\end{document}